\documentclass[11pt]{amsart}
\usepackage[letterpaper,margin=1.0in]{geometry}
\usepackage{amsmath,amssymb,mathtools,amsthm}
\usepackage[T1]{fontenc}
\usepackage{lmodern,microtype}
\usepackage{tikz}
\usetikzlibrary{arrows.meta}
\usepackage{placeins}
\usepackage{hyperref}
\hypersetup{hidelinks,pdftitle={Essential normality and Schatten estimates for polynomial submodules of the Drury-Arveson shift},pdfauthor={Lijia Ding, Xiang Fang, Xiang Tang},pdfsubject={Boundary rescaling, affine Gaussian division and Arveson's ungraded Conjecture B}}
\newtheorem{theorem}{Theorem}[section]
\newtheorem{proposition}[theorem]{Proposition}
\newtheorem{lemma}[theorem]{Lemma}
\newtheorem{corollary}[theorem]{Corollary}
\theoremstyle{definition}
\newtheorem{example}[theorem]{Example}
\newtheorem{remark}[theorem]{Remark}
\numberwithin{equation}{section}
\newcommand{\C}{\mathbb C}
\newcommand{\Hcal}{\mathcal H}
\newcommand{\Ocal}{\mathcal O}
\newcommand{\Scal}{\mathcal S}
\newcommand{\Kcal}{\mathcal K}
\newcommand{\norm}[1]{\lVert #1\rVert}
\DeclareMathOperator{\Ann}{Ann}
\title[Polynomial submodules of the Drury--Arveson shift]{Essential normality and Schatten estimates for polynomial submodules of the Drury--Arveson shift}
\date{December 3, 2026.}
\author{Lijia Ding}
\address{School of Mathematics and Statistics, Zhengzhou University, 450001, Zhengzhou, P.R.China}
\email{ljding@zzu.edu.cn}
\author{Xiang Fang}
\address{Department of Applied Mathematics, National Yang Ming Chiao Tung University, Hsinchu, Taiwan}
\email{xfang@nycu.edu.tw}
\author{Xiang Tang}
\address{Department of Mathematics, Washington University, St. Louis, MO, 63130, U.S.A.}
\email{xtang@math.wustl.edu}


\begin{document}
\begin{abstract}
We prove Arveson's ungraded Conjecture B and dimension-dependent Schatten estimates for polynomial submodules of the finite-multiplicity Drury-Arveson shift, without a homogeneity assumption on the generators. If the algebraic quotient has positive support dimension $\kappa$, its coordinate commutators belong to $\mathcal{S}_p$ for every $p>\kappa$; the commutators of the submodule projection with the coordinates belong to $\mathcal{S}_{2p}$. The restriction commutators belong to $\mathcal{S}_p$ for $p>d$, where $d$ is the number of variables. The conclusions also hold on weighted Bergman spaces on balls at every fixed radius. In the scalar problem we use two boundary rescalings to obtain a limiting scheme and a holomorphic profile that would witness failure of compactness. Fourier localization reduces the profile problem to the affine Gaussian uniqueness criterion of Bruce and Dor-On, for which we give a proof using the division estimates and sampled coefficient metrics of Ding, Fang and Tang. Quantitative holomorphic approximation and filtered dimension bounds extend this argument to singular-value counting. An exact auxiliary-variable realization preserves the vector norm and the algebraic support dimension. For an explicit three-generator family in four variables we also obtain the weak Schatten endpoint of exponent two and show that the strong endpoint fails.
\end{abstract}
\maketitle
\setcounter{tocdepth}{1}
\tableofcontents

\section{Introduction}\label{sec:intro}
\subsection{Polynomial submodules and the main conclusions}\label{sec:main-results}
A finite tuple of commuting operators may be obtained by compressing the coordinate multipliers on a space of holomorphic functions to the orthogonal complement of an invariant subspace. The polynomial relations defining the subspace constrain the compressed tuple, but they do not ordinarily make it normal. The question of essential normality asks whether the failures of normality and of commutation with adjoints disappear modulo compact operators. In the Drury--Arveson space, this question connects the algebra of polynomial relations to the operator theory of the multivariable shift and to index theory \cite{Arveson1998,ArvesonDirac,DouglasIndex}.

Arveson's conjecture comes in two forms \cite[Section~5]{ArvesonSummable}. The homogeneous version concerns submodules generated by homogeneous vector polynomials. For such a submodule, the orthogonal projection preserves the decomposition by total degree, and one can study the operators on finite-dimensional homogeneous pieces. The ungraded version allows arbitrary vector polynomials. For example, a relation of the form $z_1-z_2^2$ mixes two degrees. Its polynomial multiples need not have their homogeneous components in the ideal. The orthogonal projection then need not preserve the degree decomposition. The problem in this paper is to obtain essential normality and quantitative estimates without that decomposition of the submodule.

Let $d,r\geq1$ be finite, $R_d=\C[z_1,\ldots,z_d]$, and $M\subset R_d^r$ a polynomial submodule. Since $R_d$ is Noetherian, $M$ is finitely generated; no condition on the degrees of its generators is imposed. Write $H_d^2$ for the Drury--Arveson space on the unit ball $\mathbb B_d\subset\C^d$, with reproducing kernel $(1-\langle z,w\rangle)^{-1}$. More generally, for $\sigma\geq1$ let $\Hcal_d(\sigma)$ have kernel $(1-\langle z,w\rangle)^{-\sigma}$. In $H=\Hcal_d(\sigma)\otimes\C^r$ put
\[
 E=\overline M^H,\qquad Q=E^\perp,\qquad Z_j=M_{z_j}\otimes I_r,
 \qquad V_j=Z_j|_E,\qquad S_j=P_Q Z_j|_Q.
\]
The inner product is linear in the first variable. We use $[A,B]=AB-BA$ and denote the compact operators by $\Kcal$.

\begin{theorem}[Essential normality]\label{thm:essential-normality}
For every finite $d,r\geq1$ and every polynomial submodule $M\subset R_d^r$, the orthogonal projection onto its closure in $H=H_d^2\otimes\C^r$ satisfies
\[
 [P_E,Z_j]\in\Kcal(H)\qquad(1\leq j\leq d).
\]
The quotient commutators $[S_i^*,S_j]$ and the restriction commutators $[V_i^*,V_j]$ are compact for all $i,j$. The same assertions hold in $\Hcal_d(\sigma)\otimes\C^r$ for every $\sigma\geq1$, in particular in $A^2_\beta(\mathbb B_d)\otimes\C^r$ for every real $\beta>-1$, where $A^2_\beta$ uses weight $(1-|z|^2)^\beta$.
\end{theorem}

The Drury--Arveson assertion about $[P_E,Z_j]$ is exactly Conjecture B in Arveson's 2005 paper \cite[p.~116]{ArvesonSummable}. Indeed, the invariant subspace generated by a collection of vector polynomials is the norm closure of the polynomial submodule they generate. This is distinct from Conjecture A in the same paper, which concerns homogeneous generators. The qualitative conclusion follows from our quantitative result below, but we give the qualitative argument first: it identifies the obstruction that must be excluded again, on a different scale, for the quantitative estimates.

For a nonzero algebraic quotient $B_M=R_d^r/M$, let
\[
 \kappa=\dim(R_d/\Ann_{R_d}B_M),
 \qquad \Ann_{R_d}B_M=\{a\in R_d:aR_d^r\subset M\}.
\]
Here dimension means Krull dimension, equivalently the complex dimension of the affine support of $B_M$. For a scalar ideal it is the dimension of its affine zero variety. This is an algebraic dimension; we do not assume that the quotient is represented by functions on the reduced zero variety. Douglas's dimension-sensitive refinement of the homogeneous conjecture \cite{DouglasIndex} motivates the following quantitative result. Write $\Scal_p$ for the Schatten class of compact operators whose singular values have summable $p$th powers.

\begin{theorem}[Strict Schatten estimates]\label{thm:strict-schatten}
Let $d,r\geq1$ be finite and let $M\subset R_d^r$ be any polynomial submodule. Use the notation above on $H=H_d^2\otimes\C^r$, and put $T_j=P_E Z_j|_Q$. If $B_M\ne0$ and $\kappa>0$, then, for every $p>\kappa$,
\[
 [P_E,Z_j]\in\Scal_{2p},\qquad
 T_j^*=P_Q Z_j^*|_E\in\Scal_{2p},\qquad
 [S_i^*,S_j]\in\Scal_p\qquad(1\leq i,j\leq d).
\]
Equivalently $T_j\in\Scal_{2p}$ for each $j$. The full commutator matrix $([S_i^*,S_j])_{i,j=1}^d$ on $Q^d$ and its negative part belong to $\Scal_p$. If $B_M\ne0$ and $\kappa=0$, then $Q$ is finite dimensional; if $M=R_d^r$, then $Q=0$. For every $M$, the restriction commutators $[V_i^*,V_j]$ belong to $\Scal_p$ for every $p>d$.

All these assertions hold in $\Hcal_d(\sigma)\otimes\C^r$ for $\sigma\geq1$ and at every fixed ball radius $R_0>0$, using the kernel $(1-\langle z,w\rangle/R_0^2)^{-\sigma}$. In particular they hold in the weighted Bergman spaces with weight exponent $\beta>-1$.
\end{theorem}

The quotient and restriction estimates have different ranges. The smaller dimension $\kappa$ governs the quotient estimate, whereas $d$ governs the asserted restriction estimate. The constants need not be uniform over different ideals or radii. Nor does the strict estimate give the general weak endpoint $\Scal_{\kappa,\infty}$, where $s_n(A)=O(n^{-1/\kappa})$. We do prove an endpoint result by a separate calculation in Section~\ref{sec:endpoints}: for each $a\in\C[x,y]$, the scalar Drury--Arveson quotient in four variables defined by
\[
 J_a=(u^2,uv,v^2-a(x,y)u)
\]
has all its coordinate commutators in $\Scal_{2,\infty}$, and the self-commutator for $x$ is not in $\Scal_2$ (Theorem~\ref{thm:family-endpoint}). Neither this calculation nor any first-contact endpoint hypothesis is used in the two main theorems.

\subsection{Earlier work and the division input}\label{sec:earlier}
Arveson's construction of the multivariable shift and its Toeplitz algebra \cite{Arveson1998} gives the ambient model. His work on summable commutators for homogeneous monomial submodules \cite{ArvesonSummable} illustrates the role of the grading. His earlier Dirac-operator paper \cite{ArvesonDirac} formulates the summability problem for graded finite-rank pure $d$-contractions. Douglas \cite{DouglasIndex} relates these problems to $K$-homology and proposes a summability threshold depending on the dimension of the algebraic variety rather than the number of variables.

Several approaches have been developed to estimate the off-diagonal part of a coordinate multiplier. Guo and  Wang \cite{GuoKaiWang} establish, among other results, the homogeneous principal-ideal case in arbitrary dimension and results for homogeneous scalar ideals in two and three variables. Shalit \cite{ShalitStable} introduces stable polynomial division and uses it to deduce essential normality and dimension-dependent summability for graded submodules satisfying the stable division condition. Biswas and Shalit \cite{BiswasShalit} extend the approximate stable division criterion to nonhomogeneous ideals and prove stable division for quasi-homogeneous ideals in two variables. These results explain the usefulness of estimates on coefficients in polynomial decompositions.

A second approach uses geometric information near the sphere. Engli\v{s} and Eschmeier \cite{EnglisEschmeier} use generalized Toeplitz operators for the vanishing submodules of homogeneous varieties smooth away from the origin. Douglas and  Wang \cite{DouglasKaiWang} obtain $p$-essential normality for $p>d$ for principal polynomial submodules of the unweighted Bergman module, including nonhomogeneous polynomials. Douglas and Wang \cite{DouglasYiWang} use holomorphic extension from analytic subsets that are smooth and transverse at the sphere. Ding \cite{DingSobolev} establishes dimension-sensitive summability for holomorphic Sobolev quotients under boundary smoothness and transversality assumptions on the analytic subset. In Drury--Arveson space, Fang and Xia \cite{FangXia} obtain summability for all principal polynomial submodules in two variables and for a class of principal polynomial submodules in three variables. In contrast, the statements here concern closures of the polynomial modules themselves, including nonradical ideals, with no smoothness or transversality hypothesis at the sphere.

Two recent preprints establish the dimension-dependent homogeneous theorem in finite coefficient multiplicity. Bruce and Dor-On \cite[Theorem~A]{BruceDorOn} prove a degreewise commutator estimate of order $(n+1)^{-1}$, yielding singular-value decay of order $k^{-1/\kappa}$. Ding, Fang and Tang \cite{DingFangTang} prove a degreewise bound for the positive defect square and derive the dimension-dependent weak Schatten estimate for homogeneous submodules. Both conclusions are stronger at the homogeneous endpoint than the strict estimate in Theorem~\ref{thm:strict-schatten} alone. Our arguments address the different issue of polynomial relations that need not preserve the standard grading.

The relationship is also one of methods. Bruce and Dor-On \cite[Lemmas~3.3--3.6]{BruceDorOn} study the passage of ideal membership and differential annihilation to limits and the emergence of translation symmetry for translated ideals. Their Proposition~4.2 proves the affine Gaussian uniqueness criterion under polynomial growth of the Gaussian-weighted absolute value. In Section~\ref{sec:gaussian} we give an alternative proof of that criterion through a lifting estimate 
uniform in the scale \(R\ge1\) for each fixed exponent \(K>0\), and derive a weighted coercivity inequality. To obtain the Gaussian lifting we use the complete presentations, the compact-family two-ball division theorem, and sampled coefficient metrics developed by Ding, Fang and Tang \cite[Proposition~4.3, Theorem~C, Sections~6--8]{DingFangTang}. The verification for centers anywhere in affine space and the subsequent weighted Gaussian estimates are included in Section~\ref{sec:gaussian}. The boundary rescalings and the Fourier reduction explain how this affine uniqueness statement enters the nonhomogeneous problem.

The auxiliary-variable realization has a further antecedent in Shalit's reduction from vector to scalar homogeneous modules \cite[Section~5, (5.1)]{ShalitStable}. We use the square-zero ideal construction of Ding, Fang and Tang \cite[Section~9.2, Lemmas~9.2--9.3]{DingFangTang}; for an ungraded module, the logarithmic kernel in Section~\ref{sec:vector-realization} gives an exact realization across all original degrees, rather than a separately normalized realization on each degree. Adjoining the actual annihilator of the vector quotient to that ideal preserves the support dimension without changing the auxiliary degree-one relations. This last point is needed because the scalar count is dimension-sensitive.

\subsection{Proof overview and dependency map}\label{sec:overview}
The basic operator in both proofs is the coordinate corner $T_j=P_E Z_j|_Q$. The two compression identities in Section~\ref{sec:operator-reduction} express the quotient and restriction commutators in terms of products of these corners and the corresponding compressions of the ambient commutators. We first solve the scalar compactness problem in a family of kernel spaces. The weighted integral model in Section~\ref{sec:operator-reduction} gives an integral norm for selecting boundary centers. In this model the transported subspace need not be invariant under ordinary multiplication, but the transported projection still has the required polynomial invariance modulo compact operators.

The rescaling argument separates two tasks. At a center of depth $\delta=1-|x|^2$, the functions are observed at tangential scale $\sqrt\delta$ and complex normal scale $\delta$. The ideal is first observed at the same tangential scale and the wider normal scale $\delta^{3/4}$. Outside a horizontal exceptional set the latter limit has translation symmetry in the normal variable. The projective Hilbert polynomial is fixed under this limit. The limiting ideal sheaf on the chosen chart determines the affine limiting ideal. The wider normal scale also allows us to differentiate local projections onto the row images of varying ideal presentations without requiring a rate of convergence of the Hilbert points.

Failure of compactness gives a normalized nonzero holomorphic profile on a limiting Siegel domain. Sections~\ref{sec:rescaled-ideals}--\ref{sec:profile-conditions} arrange that this profile has polynomial growth along depth slabs, decays on a sequence of points deeper in the domain, and satisfies two conditions for one limiting ideal: local ideal membership after taking a normal derivative, and differential equations obtained from orthogonality. In the central Fourier variable the zero-frequency case is excluded by deep decay. Away from frequency zero, localization makes derivative membership sufficient for ideal membership of the localized function. After recentering and passing to a limit, a negative frequency is excluded by Gaussian decay, while a positive frequency gives an entire function satisfying the Gaussian uniqueness criterion of Section~\ref{sec:gaussian}. The Fourier argument thus rules out the nonzero normalized profile. Rudin's peak-interpolation theorem \cite[Theorem~3.1]{RudinPeak} removes the exceptional set in Section~\ref{sec:scalar-compactness}. This completes scalar compactness. Section~\ref{sec:vector-realization} then proves Theorem~\ref{thm:essential-normality} by the exact vector realization and prepares its support-preserving refinement.

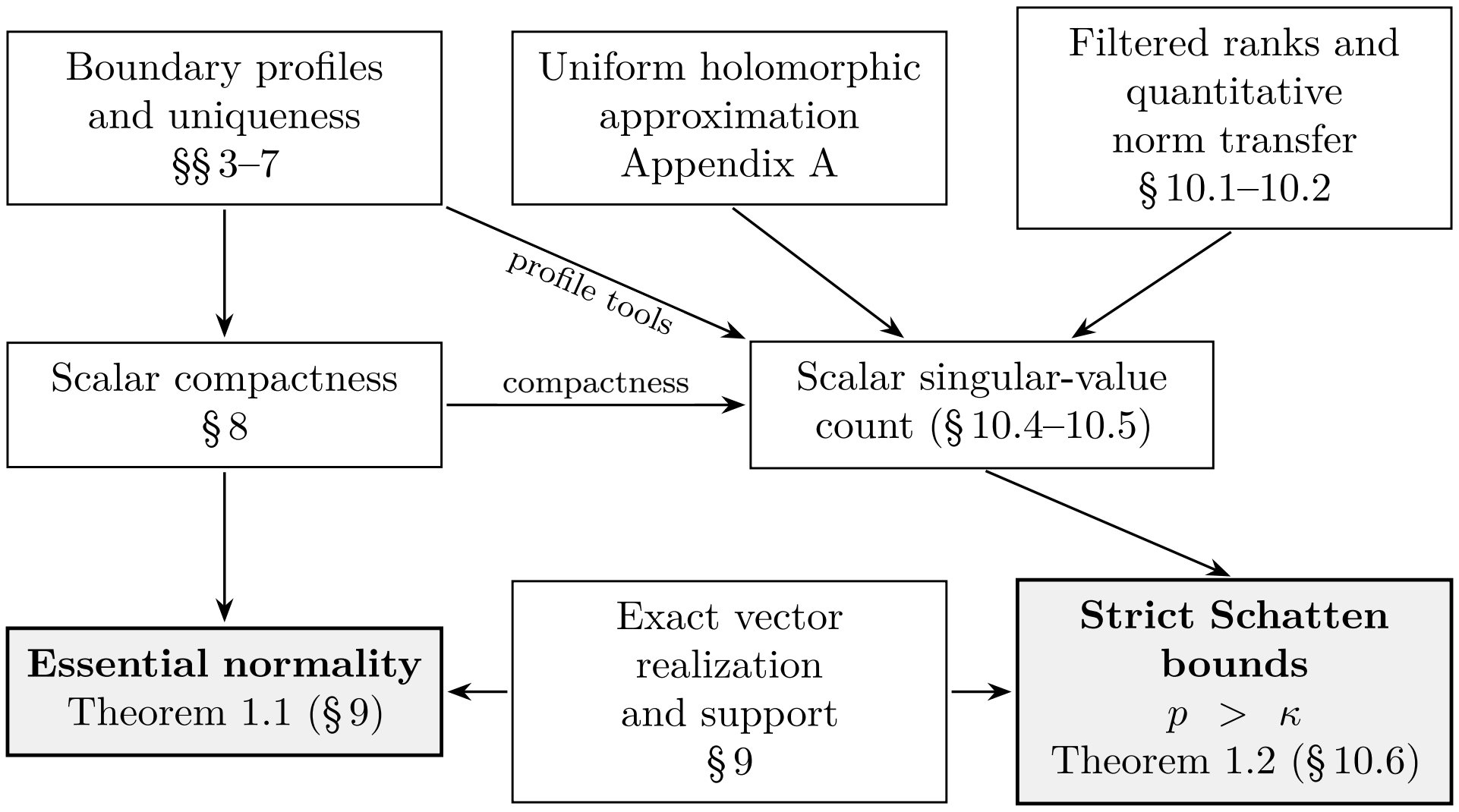
\begin{figure}[!htbp]
\centering
\begin{tikzpicture}[
  x=1cm,y=1cm,
  box/.style={draw=black,line width=0.55pt,align=center,
    text width=3.5cm,inner xsep=4pt,inner ysep=5pt,
    font=\fontsize{10}{12}\selectfont},
  result/.style={box,draw=black,line width=0.9pt,fill=black!6},
  input/.style={box},
  arrow/.style={-{Stealth[length=2.1mm,width=1.55mm]},
    line width=0.65pt,shorten >=1pt,shorten <=1pt},
  edgelabel/.style={font=\fontsize{8}{10}\selectfont,
    fill=white,inner sep=1.2pt}
]
\node[input] (profile) at (-4.4,0)
  {Boundary profiles\\and uniqueness\\\S\S\,\ref{sec:rescaled-ideals}\textendash\ref{sec:fourier}};
\node[input] (approx) at (0,0)
  {Uniform holomorphic\\approximation\\Appendix~\ref{app:uniform-approximation}};
\node[input] (rank) at (4.4,0)
  {Filtered ranks and\\quantitative\\norm transfer\\\S\,\ref{sec:count-preparation}\textendash\ref{sec:quantitative-norm}};

\node[box] (compact) at (-4.4,-2.5)
  {Scalar compactness\\\S\,\ref{sec:scalar-compactness}};
\node[box,text width=3.75cm] (count) at (2.2,-2.5)
  {Scalar singular-value\\count (\S\,\ref{sec:spectral-band}\textendash\ref{sec:count-proof})};

\node[result] (qualitative) at (-4.4,-5)
  {\textbf{Essential normality}\\Theorem~\ref{thm:essential-normality} (\S\,\ref{sec:vector-realization})};
\node[input] (vector) at (0,-5)
  {Exact vector\\realization and support\\\S\,\ref{sec:vector-realization}};
\node[result] (quantitative) at (4.4,-5)
  {\textbf{Strict Schatten}\\\textbf{bounds}\\$p>\kappa$\\Theorem~\ref{thm:strict-schatten} (\S\,\ref{sec:strict-completion})};

\draw[arrow] (profile.south) -- (compact.north);
\draw[arrow] (profile.south east) --
  node[edgelabel,below,sloped,pos=0.51] {profile tools} (count.north west);
\draw[arrow] (compact.east) --
  node[edgelabel,above] {compactness} (count.west);
\draw[arrow] (approx.south) -- ([xshift=-6.5mm]count.north);
\draw[arrow] (rank.south) -- ([xshift=7.5mm]count.north);
\draw[arrow] (compact.south) -- (qualitative.north);
\draw[arrow] (count.south) -- (quantitative.north);
\draw[arrow] (vector.west) -- (qualitative.east);
\draw[arrow] (vector.east) -- (quantitative.west);
\end{tikzpicture}
\caption{Selected dependencies in the proofs of Theorems~\ref{thm:essential-normality} and~\ref{thm:strict-schatten}.
An arrow indicates an ingredient used in the receiving argument; not every preliminary estimate is shown. The scalar count uses both the profile analysis of Sections~\ref{sec:rescaled-ideals}--\ref{sec:fourier} and scalar compactness. The exact vector realization gives the two transfers at the bottom; preserving the support dimension is additionally needed for the strict Schatten estimate. The separate endpoint theorem in Section~\ref{sec:endpoints} is not used in these proofs.}
\label{fig:principal-proof-map}
\end{figure}

For the Schatten theorem we need a rate, not merely the vanishing of a limiting profile. Section~\ref{sec:quantitative} uses a filtered Hilbert function to bound the cost of imposing low-degree constraints on vectors in a spectral band. The change of norm must now preserve a singular-value estimate. Appendix~\ref{app:uniform-approximation} gives uniform holomorphic approximations to a conjugate coordinate at centers with a large normal-translation field. Together with the weighted estimates of Section~\ref{sec:approximation}, these approximations force the retained centers into the regime where the limiting ideal is again independent of the normal variable. The resulting common normalized profile satisfies the earlier uniqueness hypotheses, with a modified derivative order. This bounds the number of singular values above a threshold $t$ by $C_a t^{-a\kappa}$ for every fixed $a>2$. The exact realization with support dimension $\kappa$ then gives the strict range $p>\kappa$. Figure~\ref{fig:principal-proof-map} summarizes the main dependencies. The independent endpoint calculation and further examples follow in Sections~\ref{sec:endpoints} and~\ref{sec:examples}.

\FloatBarrier
\section{Hilbert kernels and the operator reduction}\label{sec:operator-reduction}
\subsection{Coordinate corners and compression identities}\label{sec:corners}
We first identify the part of the coordinate multipliers that must be estimated. The same operators will govern both essential normality and the Schatten estimates.

Write $R_d=\C[z_1,\ldots,z_d]$. Let $H$ be the original Hilbert space of the module, initially $H_d^2\otimes\C^r$, where $H_d^2$ is the Drury--Arveson space. The identities below also hold in the other kernel spaces used in this paper. For a polynomial submodule $M\subset R_d^r$, put
\[
 E=\overline{M}^{H},\qquad Q=E^\perp,\qquad Z_j=M_{z_j}\otimes I_r.
\]
We use the Hermitian product linear in the first variable. The coordinate multipliers are bounded on the spaces in question, so $E$ is invariant under each $Z_j$. With $P_E$ and $P_Q$ denoting the orthogonal projections, define
\begin{equation}\label{eq:coordinate-corners}
 V_j=Z_j|_E,\qquad S_j=P_QZ_j|_Q,\qquad T_j=P_EZ_j|_Q.
\end{equation}
Thus $T_j:Q\to E$ measures the part of the coordinate shift from the quotient space into the submodule. Its adjoint is $T_j^*=P_Q Z_j^*|_E$. Relative to $E\oplus Q$ we have, with $[A,B]=AB-BA$,
\[
 Z_j=\begin{pmatrix}V_j&T_j\\0&S_j\end{pmatrix},\qquad
 [P_E,Z_j]=\begin{pmatrix}0&T_j\\0&0\end{pmatrix}.
\]
Multiplying these block matrices gives the two identities
\begin{align}
 [S_i^*,S_j]&=P_Q[Z_i^*,Z_j]|_Q-T_i^*T_j,\label{eq:quotient-compression}\\
 [V_i^*,V_j]&=P_E[Z_i^*,Z_j]|_E+T_jT_i^*.\label{eq:restriction-compression}
\end{align}

The block formula shows that $[P_E,Z_j]$ is compact exactly when $T_j$ is compact. The ambient coordinate commutators are compact, as we verify in Subsection~\ref{sec:calkin}; the two compressed tuples are therefore essentially normal if all the corners are compact. The same identities explain the Schatten exponents. If $T_j\in\Scal_{2p}$ for all $j$, then $T_i^*T_j$ and $T_jT_i^*$ belong to $\Scal_p$ by Schatten H\"older. It remains to control the ambient terms in the appropriate Schatten classes. In Section~\ref{sec:quantitative}, the dimension of the algebraic quotient will be used for the compressed ambient term on $Q$, while the restriction estimate uses the ambient dimension $d$.

The identities \eqref{eq:quotient-compression}--\eqref{eq:restriction-compression} use the invariance of $E$ and are asserted here in the original Hilbert norm. We will first study the scalar problem and then recover finite coefficient multiplicity in Section~\ref{sec:vector-realization}.

\subsection{Logarithmic and power kernels; a weighted integral model}\label{sec:kernels}
We need an integral norm on the ball to select boundary profiles. We also need a logarithmic kernel, which will realize the Drury--Arveson norm exactly in the linear auxiliary-variable sector in Section~\ref{sec:vector-realization}.

For $\sigma>0$ let $\Hcal_d(\sigma)$ be the Hilbert space on $\mathbb B_d$ with reproducing kernel $(1-\langle z,w\rangle)^{-\sigma}$. In addition, define $\Hcal_d(0)$ by the positive kernel
\[
 K_0(z,w)=1+\log\frac{1}{1-\langle z,w\rangle}
 =1+\sum_{m\geq1}\frac{\langle z,w\rangle^m}{m}.
\]
This is a separate definition at $\sigma=0$, not the power kernel evaluated at zero. As a function of $t=\langle z,w\rangle$, it has derivative $(1-t)^{-1}$, as needed for the Drury--Arveson realization. In every case the monomials form an orthogonal basis. For $m=|\alpha|\geq1$, their squared norms are
\begin{equation}\label{eq:monomial-norms}
 \norm{z^\alpha}_\sigma^2=\frac{\alpha!}{(\sigma)_m}\quad(\sigma>0),\qquad
 \norm{z^\alpha}_0^2=\frac{\alpha!}{(m-1)!}.
\end{equation}
Here $(b)_j=b(b+1)\cdots(b+j-1)$ and $(b)_0=1$, and the constant has norm one. These formulas follow by expanding the kernels and using the multinomial theorem. In particular $\Hcal_d(1)=H_d^2$. The ratios of successive monomial norms show that the coordinate multipliers are bounded, also in the logarithmic case. Indeed, the squared shift weight on degree $m$ is $(\alpha_j+1)/(m+\sigma)$ for $\sigma>0$, and $(\alpha_j+1)/m$ for $\sigma=0$ and $m\geq1$; the shift weight on the constant in the logarithmic case is one.

\begin{proposition}[Scalar assertion]\label{prop:scalar-compactness}
For every $d\geq1$, every $\sigma\geq0$ with the above convention, and every ideal $I\subset R_d$, the orthogonal projection onto $\overline{I}^{\Hcal_d(\sigma)}$ commutes modulo compact operators with each coordinate multiplier.
\end{proposition}

The proof is completed in Section~\ref{sec:scalar-compactness}. We use the assertion for all $\sigma>0$ to include the weighted Bergman spaces, and for $\sigma=0$ in the exact vector realization of the Drury--Arveson space. To prove it, we change the norm in a way that gives an integral model and preserves commutators modulo compact operators. The differential operator used for this purpose need not send a polynomial ideal to another ideal.

Let $N=\sum_{j=1}^d z_j\partial_{z_j}$ be the degree operator. Choose an integer $k\geq\max(1,d,\lceil2\sigma\rceil)$ and set
\begin{equation}\label{eq:integral-model-parameters}
 \lambda=\sigma+2k,\qquad \beta=\lambda-d-1,\qquad D=(1+N)^k.
\end{equation}
Then $\beta>-1$. Let $B_\beta=A^2_\beta(\mathbb B_d)$ be the weighted Bergman space for the measure
\[
 d\mu(z)=c_{d,\beta}(1-|z|^2)^\beta\,dV(z),
\]
where $c_{d,\beta}$ is chosen so that $\mu(\mathbb B_d)=1$. Denote by $\Pi$ the orthogonal projection from $L^2(\mu)$ onto its holomorphic subspace. Integration in polar coordinates gives
\begin{equation}\label{eq:bergman-monomial-norms}
 \norm{z^\alpha}_{B_\beta}^2
 =\frac{\alpha!\Gamma(d+\beta+1)}{\Gamma(d+\beta+1+|\alpha|)}
 =\frac{\alpha!}{(\lambda)_{|\alpha|}}.
\end{equation}
Indeed the sphere integral of $|z^\alpha|^2$ with probability surface measure is $(d-1)!\alpha!/(m+d-1)!$, as follows from the standard complex Gaussian moment in polar coordinates. The radial beta integral gives \eqref{eq:bergman-monomial-norms}. Thus $B_\beta=\Hcal_d(\lambda)$ as Hilbert spaces of functions.

The next lemma compares the differential operator $D$ with a unitary map. The differential operator keeps track of the original polynomial relations, while the unitary transports orthogonal projections exactly.

\begin{lemma}\label{lem:weighted-integral-model}
There is a unitary $U:\Hcal_d(\sigma)\to B_\beta$ such that $DU^{-1}=c\mathbf 1+K$ with $c>0$, $K$ compact and $DU^{-1}$ invertible. The transported coordinate shifts are compact perturbations of the Bergman coordinate shifts. In the norm of $\Hcal_d(\sigma)$ point evaluation at $z$ is bounded by $(1-|z|^2)^{-\gamma}$, where
\[
 \gamma=\sigma/2\quad(\sigma>0),\qquad \gamma=1/2\quad(\sigma=0).
\]
\end{lemma}
\begin{proof}
On homogeneous degree $m$, let $U$ multiply by $u_m>0$, where $u_0=1$ and
\begin{align*}
 u_m^2&=\frac{(\sigma+2k)_m}{(\sigma)_m}
       =\frac{(m+\sigma)_{2k}}{(\sigma)_{2k}}\quad(\sigma>0),\\
 u_m^2&=\frac{(2k)_m}{(m-1)!}\quad(\sigma=0,\ m\geq1).
\end{align*}
These are the squared norm ratios from \eqref{eq:monomial-norms} and \eqref{eq:bergman-monomial-norms}, so $U$ extends to a unitary. In both cases the positive sequence $(m+1)^k/u_m$ tends to a positive finite limit; in the logarithmic case use $u_m^2=(m)_{2k}/(2k-1)!$ for $m\geq1$. Since each degree space is finite dimensional, the diagonal operator $DU^{-1}$ on $B_\beta$ is invertible and differs from a positive scalar by a compact operator. This also gives the bounded extension of $D$ from the source space to $B_\beta$.

The transported coordinate shift $UZ_jU^{-1}$ acts on degree $m$ by $u_{m+1}/u_m$ times the Bergman coordinate shift. The ratio tends to one. Truncation in degree therefore proves that the difference of these shifts is compact.

Point evaluation is bounded by the square root of the diagonal kernel. In the logarithmic case use $1+\log(1/t)\leq t^{-1}$ for $0<t\leq1$, with $t=1-|z|^2$.
\end{proof}

We must also compare the subspaces in the two norms. In the original scalar space put $E=\overline{I}^{\Hcal_d(\sigma)}$ and, in $B_\beta$, put
\begin{equation}\label{eq:transported-subspace}
 \mathcal M=\overline{DI}^{B_\beta},\qquad P=P_{\mathcal M},\qquad Q=\mathcal M^\perp.
\end{equation}
Throughout the scalar compactness proof, $Q$ denotes the complement in the Bergman space, not $E^\perp$. Since $D$ is a bounded isomorphism, $\mathcal M=DE$. We claim that $P-P_{UE}$ is compact.

For an isometric inclusion $\iota:UE\hookrightarrow B_\beta$ and an invertible operator $L$ on $B_\beta$, the projection onto $L(UE)$ is
\[
 L\iota(\iota^*L^*L\iota)^{-1}\iota^*L^*.
\]
Apply this projection formula with $L=DU^{-1}$. By the lemma, $L=c\mathbf 1+K$, and $\iota^*L^*L\iota=c^2\mathbf 1_{UE}$ modulo compact operators. Its inverse differs from $c^{-2}\mathbf 1_{UE}$ by a compact operator as well. Substitution in the formula gives $P-P_{UE}\in\Kcal(B_\beta)$, since $P_{UE}=\iota\iota^*=UP_EU^{-1}$.

Although the original $E$ is invariant under the coordinate multipliers, $\mathcal M=DE$ need not be invariant under the ordinary Bergman coordinate multipliers. What the preceding comparison preserves is polynomial invariance modulo compact operators. We now express that property in terms of continuous symbols on the boundary.

\subsection{Continuous symbols and the Calkin reduction}\label{sec:calkin}
In the integral model we can replace coordinate polynomials by continuous functions on the sphere, provided we work modulo compact operators. This allows the later boundary argument to localize away from an exceptional set.

For $b\in C(\overline{\mathbb B_d})$ define the Toeplitz and Hankel operators on $B_\beta$ by
\[
 T_b=\Pi M_b|_{B_\beta},\qquad H_b=(1-\Pi)M_b|_{B_\beta},
\]
Here $M_b$ is multiplication on $L^2(\mu)$, and $T_b$ is a Toeplitz operator rather than the corner in \eqref{eq:coordinate-corners}. On the normalized monomial $e_\alpha=z^\alpha/\norm{z^\alpha}_{B_\beta}$, \eqref{eq:bergman-monomial-norms} gives
\[
 M_{z_j}e_\alpha=\sqrt{\frac{\alpha_j+1}{\lambda+|\alpha|}}\,e_{\alpha+e_j}.
\]
In the monomial index $\alpha+e_j$, $e_j$ denotes the $j$th coordinate multiindex. The adjoint kills constants and, for $|\alpha|=m\geq1$, is given by
\[
 M_{z_j}^*z^\alpha=\frac{\alpha_j}{m+\lambda-1}z^{\alpha-e_j},
\]
with value zero when $\alpha_j=0$. Equivalently, $M_{z_j}^*=(N+\lambda)^{-1}\partial_{z_j}$ on polynomials. For $m\geq1$ the diagonal entry of $[M_{z_j}^*,M_{z_j}]$ on $e_\alpha$ is
\[
 \frac{\alpha_j+1}{m+\lambda}-\frac{\alpha_j}{m+\lambda-1},
\]
which is $O((m+1)^{-1})$ uniformly in $\alpha$. The constant sector is finite dimensional. Thus the self-commutators are compact. The identity
\[
 H_{\overline{z_j}}^*H_{\overline{z_j}}=[M_{z_j}^*,M_{z_j}]
\]
now gives compactness of $H_{\overline{z_j}}$, while $H_{z_j}=0$. The product rule
\[
 H_{ab}=H_a T_b+(1-\Pi)M_a H_b
\]
and uniform approximation by polynomials in the coordinates and their conjugates give compactness of $H_b$ for every continuous symbol. It follows from $T_{ab}-T_aT_b=\Pi M_a H_b$ that $T_{ab}-T_aT_b$ is compact; also $T_{\bar b}=T_b^*$.

A bounded weakly null sequence of Bergman functions tends uniformly to zero on compact subsets, by bounded point evaluations and Montel's theorem. If $b$ has compact support in the open ball, multiplication by $b$ therefore sends such a sequence to zero in $L^2(\mu)$, so $T_b$ is compact. Uniform approximation by interior cutoffs gives the same conclusion for all continuous symbols vanishing on $S=\partial\mathbb B_d$.

We obtain a unital $*$-homomorphism
\[
 \pi:C(S)\longrightarrow\mathcal B(B_\beta)/\Kcal(B_\beta),
\]
by sending a boundary function to the Calkin class of the Toeplitz operator of any continuous extension to the closed ball. The preceding facts show that the definition is independent of the extension. In particular the images of the coordinate multipliers commute with the images of their adjoints. Hence all mixed ambient coordinate commutators on $B_\beta$ are compact, and Lemma~\ref{lem:weighted-integral-model} transfers this assertion to $\Hcal_d(\sigma)$. Tensoring with the identity on a finite-dimensional coefficient space preserves compactness, as needed in Subsection~\ref{sec:corners}.

Let $e$ be the class of $P$ in the Calkin algebra. The relevant off-diagonal part of a boundary symbol is the bounded linear map
\begin{equation}\label{eq:calkin-corner}
 \Gamma(b)=(1-e)\pi(b)e,\qquad b\in C(S).
\end{equation}
Every holomorphic polynomial $p$ belongs to the kernel of $\Gamma$. In fact $p(Z)$ preserves $E$, so $(1-P_{UE})Up(Z)U^{-1}P_{UE}=0$. The operators $Up(Z)U^{-1}-M_p$ and $P_{UE}-P$ are compact by the preceding comparisons. Thus $(1-P)M_pP$ is compact. This is the required invariance modulo compact operators, not invariance of $\mathcal M$ itself.

If $\Gamma$ vanishes on all of $C(S)$, then $e$ commutes with $\pi(C(S))$, since the other off-diagonal part vanishes by taking adjoints. The unitary and projection comparisons then give the asserted commutation in Proposition~\ref{prop:scalar-compactness}. For $I=0$ or $R_d$ this commutation is immediate. If $d=1$ and $I\ne0$, its polynomial quotient is finite dimensional and maps onto a dense subspace of $E^\perp$ by orthogonal projection of polynomials. Thus $E^\perp$ is finite dimensional as well, and $[P_E,Z_j]$ has finite rank.

It remains to prove that $\Gamma=0$ for $d\geq2$ and a nonzero proper ideal. We begin in Section~\ref{sec:rescaled-ideals} by studying rescaled polynomial ideals and the normal-translation symmetry that will determine the exceptional set.

\section{Limits of the rescaled ideals}\label{sec:rescaled-ideals}
\subsection{Why the two normal scales differ}\label{sec:scales}
We will examine a failure of compactness near the sphere. At a point $x=re$ of depth $\delta=1-r^2$, with $|e|=1$, there are two scales on which we need to examine the ideal and the functions. In the complex tangential directions both scales are $\sqrt{\delta}$. In the complex normal direction, however, the scales are different. The functions are observed at scale $\delta$, so that the rescaled ball has a nondegenerate limiting domain. We first rescale the polynomial relations at the wider normal scale $\delta^{3/4}$. Outside the exceptional set described below this produces an ideal independent of the normal variable. The difference between the two scales will also allow us to differentiate a local presentation of the varying ideal, without needing a rate of convergence of the ideal itself.

Write $w=(y,b)\in\C^{d-1}\times\C$. For an invertible complex $d$ by $d$ matrix $G$, a complex number $h\ne0$ and $x\in\C^d$, set
\begin{equation}\label{eq:wide-chart}
 L_h=\operatorname{diag}(h^2,\ldots,h^2,h^3),\qquad
 \Xi_{x,h,G}(w)=x+GL_hw.
\end{equation}
When $h=\delta^{1/4}$ and the last column of the unitary matrix $G$ is $e$, this is the wider rescaling just described. All the affine maps in this subsection extend to projective automorphisms by homogenization.

We need to retain the polynomial relations with their multiplicities, not merely the rescaled zero sets. Let $X\subset\mathbb P^d$ be the scheme-theoretic closure of $\operatorname{Spec}(R_d/I)$ in the standard chart. Equivalently, take the projective ideal sheaf obtained by homogenizing the elements of the entire ideal $I$. Its dehomogenized ideal on this chart is exactly $I$. Homogenizing only a chosen list of generators can introduce components at infinity, so we use this fixed scheme $X$ throughout. The point
\[
 \theta(x,h,G)=[\Xi_{x,h,G}^{-1}X]
\]
belongs to the Hilbert scheme of subschemes of $\mathbb P^d$ with the Hilbert polynomial of $X$. The projectivity of this scheme gives subsequential limits \cite{GrothendieckHilbert}. For a limiting projective scheme we restrict its ideal sheaf to the original affine chart and take the resulting affine ideal. This ideal may be the unit ideal.

\subsection{Translation invariance away from the exceptional set}\label{sec:translation}
For $\zeta\in S$, put $H_\zeta=\{v\in\C^d:\langle v,\zeta\rangle=0\}$. A real $C^1$ submanifold of $S$ is called horizontal if its real tangent space lies in $H_\zeta$ at each point $\zeta$. We will show that the failure of normal-translation invariance in a limit can occur only on a set covered by horizontal patches. This description will also be used when we remove the exceptional set in Section~\ref{sec:scalar-compactness}.

\begin{theorem}\label{thm:translation}
There exists a closed semialgebraic subset $F$ of $S$ covered by countably many compact subsets of horizontal $C^1$ coordinate patches with the following property. Suppose $x_\nu\to\zeta\in S\setminus F$, $h_\nu\to0$, $h_\nu\ne0$, and $G_\nu\to G$ with $G$ unitary and last column $\zeta$. The affine ideal of every limit of $\theta(x_\nu,h_\nu,G_\nu)$ is of the form $J\C[y,b]$ for an ideal $J$ in $\C[y]$.
\end{theorem}
\begin{proof}
Form the reduced closure of the graph of the regular map $(x,h,G)\mapsto\theta(x,h,G)$ on $h\ne0$ in $\C^d\times\C\times\operatorname{GL}_d(\C)\times\operatorname{Hilb}$. The open graph is smooth. Embed the last factor in a projective space, or in a Grassmannian using a sufficiently high twist, to compare ordinary tangent planes in smooth local ambient coordinates. We take the reduced graph closure only to compare tangent spaces of parameters. The subschemes represented by the Hilbert points retain their full scheme structures.

Take a complex algebraic Whitney stratification compatible with the open graph and its exceptional part $h=0$. Whitney condition (a) says that a limiting tangent plane to an incident stratum contains the tangent to the smaller stratum at the limit point. In particular, every limiting full tangent of the open graph contains the appropriate tangent to the exceptional stratum. If the open graph has been subdivided, pass to a subsequence in one of its finitely many strata and use the inclusion of tangent planes.

Refine the exceptional strata into pieces $A$ and partition the base $\C^d_x$ into smooth complex algebraic strata $T$ so that each map $A\to T$ is a submersion. One can first work over the dense smooth open subset of each base component. Remove the closures of the images of pieces not dominant on it and the closures of the critical values of dominant smooth pieces. Generic smoothness in characteristic zero, or the algebraic rank theorem and constructibility, makes these removed subsets proper. Subdivide the inverse images of the closed remainder into smooth pieces inside the old strata and repeat on smaller-dimensional bases. This procedure is finite. Shrinking the tangent space of an exceptional stratum preserves the inclusion in every limiting full graph tangent. These uses of compatible algebraic stratification are also described in \cite{HelmerNanda}.

Fix a limit $(\zeta,0,G,\theta_0)$ on a refined stratum. For $v\in T_\zeta T$ choose a lift in its tangent space. Along a subsequence the full graph tangents converge in an ambient Grassmannian. The preceding inclusion shows that the lift is the limit of tangent vectors $(v_\nu,\dot h_\nu,\dot G_\nu,\dot\theta_\nu)$ to the open graph, all bounded in the ambient chart. The infinitesimal change of coordinates in the pullback scheme is the negative of the infinitesimal affine map with translation and linear parts
\begin{equation}\label{eq:infinitesimal-affine}
 L_{h_\nu}^{-1}G_\nu^{-1}v_\nu,\qquad
 L_{h_\nu}^{-1}G_\nu^{-1}\dot G_\nu L_{h_\nu}
       +L_{h_\nu}^{-1}\dot L_{h_\nu}.
\end{equation}
Indeed, differentiating $\Xi^{-1}\Xi_t$ at $t=0$ gives these two parts, and the new inverse image is $(\Xi^{-1}\Xi_t)^{-1}$ applied to the old scheme. The linear part has norm $O(|h_\nu|^{-1})$: in the first summand the largest ratio of the diagonal scales is $|h_\nu|^{-1}$, and in the second the diagonal entries are multiples of $\dot h_\nu/h_\nu$.

The crucial point is that after multiplication by $h_\nu^3$ only the last translation component can survive. The linear part tends to zero and the translation tends to $(0,(G^{-1}v)_d)$, while $h_\nu^3\dot\theta_\nu\to0$. Continuity of the infinitesimal group action in the Lie algebra element and the Hilbert point shows that this last translation has zero fundamental vector at $\theta_0$. In the equivariant Grassmannian embedding, the infinitesimal operator therefore preserves the representing subspace. Exponentiation shows that its one-parameter group fixes $\theta_0$.

When $T_\zeta T$ is not contained in $H_\zeta$, some $v$ has $(G^{-1}v)_d=\langle v,\zeta\rangle\ne0$. Hence every translation $b\mapsto b+t$, $t\in\C$, preserves the limiting affine scheme. Let $J'$ be its affine ideal. If $p\in J'$, interpolation of the polynomial $t\mapsto p(y,b+t)$ at finitely many values shows that all of its coefficients, in particular its $b$ derivatives, belong to $J'$. If $p$ has $b$-degree $l$, its highest coefficient is $(1/l!)\partial_b^l p\in J'\cap\C[y]$. Subtract this coefficient times $b^l$ and repeat. Thus $J'=(J'\cap\C[y])\C[y,b]$. This is an assertion about the ideal itself, including its nonreduced structure.

Let $F$ be the closure in $S$ of the finite union of the contact loci
\[
 \{\zeta\in S\cap T:T_\zeta T\subset H_\zeta\}.
\]
These are real semialgebraic sets. Take a real semialgebraic Whitney stratification of their closure compatible with each locus \cite{BochnakCosteRoy}. Every stratum in the union is horizontal, since it lies in its base stratum $T$. At a frontier point a limiting tangent of a horizontal stratum is contained in $H_\zeta$ by continuity. Whitney (a) then gives the same inclusion for the tangent of the frontier stratum. Each stratum is second countable and its coordinate neighborhoods admit countable exhaustions by compact subsets. This gives the required covering, including any zero-dimensional pieces.
\end{proof}

\subsection{Polynomial presentations and closed local images}\label{sec:local-presentation}
The limiting scheme gives algebraic information, but the proof also needs to pass holomorphic functions and differential equations to the limit. We will use convergence of Hilbert points in two directions. First, a polynomial in the limiting ideal can be approximated by polynomials of bounded degree in the nearby ideals. Second, a locally uniform limit of holomorphic functions belonging to those ideals still belongs to the limiting analytic ideal. The first statement will give the differential equations in Section~5; the second will help recover ideal membership there and in the Fourier argument.

\begin{lemma}\label{lem:polynomial-rows}
Fix a Hilbert point $\theta_0$ of $\mathbb P^l$. In a parameter neighborhood one may choose polynomial matrices $A_\theta$ and $C_\theta$ on the affine chart, varying holomorphically in the parameter, for which $A_\theta$ is a generating row of the affine ideal and $\operatorname{im}C_\theta=\ker A_\theta$ over $\C[y_1,\ldots,y_l]$. Their degrees are bounded on that neighborhood. In particular, if $\theta_\nu\to\theta_0$, then every polynomial $p$ in the limiting affine ideal is a coefficientwise limit of polynomials $p_\nu$ of bounded degree in the respective ideals.
\end{lemma}
\begin{proof}
On projective space times the parameter space take the universal exact sequence $0\to\mathcal I\to\Ocal\to\mathcal F\to0$. The quotient and the middle term are flat over the parameter. The long exact Tor sequence gives flatness of $\mathcal I$ and exactness of the sequence after restriction to any fiber. For a sufficiently high twist, relative generation, Serre vanishing and cohomology and base change give a locally free direct image of the twisted ideal commuting with restriction to fibers. A local basis and the evaluation map give a surjection from a sum of negatively twisted line bundles onto the ideal. Its kernel is again flat over the base by the same Tor argument. Repeat this construction on the kernel. In a local parameter frame the maps between sums of line bundles are homogeneous polynomial matrices. Dehomogenizing gives the required matrices, and exactness of sections of quasicoherent sheaves on an affine scheme gives exactness of the polynomial presentation \cite{GrothendieckHilbert,HartshorneAG}. For the last assertion write $p=A_{\theta_0}u$ with a fixed polynomial column $u$, and take $p_\nu=A_{\theta_\nu}u$.
\end{proof}

To use this presentation for converging holomorphic functions, we need its image to be closed on small neighborhoods, with a bound stable under perturbation. The next lemma gives such neighborhoods and projections.

\begin{lemma}\label{lem:privileged-division}
Let $A_0$ be a polynomial row and $C_0$ a matrix generating its polynomial relations. Every point in the affine chart has arbitrarily small compact polycylinder neighborhoods $K$, in holomorphic coordinates, with the following property. Write $B(K)$ for the Banach algebra of continuous functions on $K$ holomorphic on its interior, with the supremum norm. For matrices $A,C$ sufficiently close to $A_0,C_0$ over $B(K)$ and satisfying $AC=0$, there is a projection $L(A,C)$ on $B(K)$ with kernel the image of $A$ and range a fixed closed complement $W$. The projection is uniformly bounded and depends holomorphically on the perturbation.
\end{lemma}
\begin{proof}
Analytification of the polynomial presentation is exact. Complete it to a finite local free resolution of $\Ocal/\operatorname{im}A_0$ at the chosen point and shrink the coordinate neighborhood so that the resolution is exact there. This uses coherence and regularity of the local analytic ring. Douady's privileged-neighborhood theorem for the coherent quotient gives arbitrarily small $K$ on which this free resolution is direct exact after taking the $B(K)$ complex \cite[\S7, no.~1, Proposition~2, p.~55, and no.~4, Theorem~1, pp.~62--63]{Douady}. Here direct exactness in Banach spaces includes closed complemented images and split kernels. Choose closed complements $E'_0$ of $\ker A_0$ in the source, $E'_1$ of $\ker C_0$ in its source, and $W$ of $\operatorname{im}A_0$ in the target. At $A_0,C_0$ the two maps
\begin{align*}
 E'_0\oplus E'_1&\longrightarrow\text{source of }A,\quad (u,v)\longmapsto u+Cv,\\
 E'_0\oplus W&\longrightarrow B(K),\quad (u,w)\longmapsto Au+w
\end{align*}
are invertible. Both remain invertible in operator norm on a small neighborhood by the Neumann series. Since $AC=0$, the first isomorphism gives $\operatorname{im}A=AE'_0$. The $W$ component of the inverse of the second map, viewed in $B(K)$, is the desired projection. Its norm bound and holomorphic dependence follow from the same Neumann series.
\end{proof}

\begin{corollary}\label{cor:limit-membership}
If the projective ideals converge as in Lemma~\ref{lem:polynomial-rows}, and holomorphic functions in their respective analytic ideal sheaves converge locally uniformly on an open affine set, their limit belongs to the limiting analytic ideal sheaf. For ideals pulled back from the affine factor of a product with a disk, the same conclusion holds on each slice obtained by fixing the disk coordinate, with locally uniform convergence on that slice. For an ideal independent of the disk variable, slice membership of a jointly holomorphic function implies joint local ideal membership.
\end{corollary}
\begin{proof}
Take a privileged $K$ with a slightly larger Stein coordinate neighborhood contained in the open set. A holomorphic datum locally in the ideal lifts through its generating row on that larger Stein neighborhood by Cartan's theorem B applied to the relation sheaf \cite{GunningRossi}. Its restriction to $K$ is therefore in the Banach image of the row. The projections from Lemma~\ref{lem:privileged-division} converge in operator norm. Apply them to the converging functions to see that the limit on $K$ belongs to the limiting row image.

For a pulled-back ideal the row and its relation matrix are independent of the disk variable, so the preceding argument applies on each fixed slice. For a row depending on the disk variable, the same projection argument applies if the specialized matrices converge and the limiting specialized relation matrix generates the kernel of the limiting specialized row. Proposition~\ref{prop:derivative-membership} verifies this exactness in the application below.

For the joint membership assertion take a smaller product of $K$ with a disk. A holomorphic function on a neighborhood of this product is holomorphic in the disk variable with values in $B(K)$. If every slice belongs to the image, the inverse on the fixed complement $E'_0$ gives coefficients holomorphic in the disk variable with values in $B(K)$. Evaluation in the interior and separate holomorphy give joint holomorphy.
\end{proof}

We now know the form of the limiting ideal away from the exceptional set and how to pass relations to the limit. It remains to obtain a nonzero holomorphic function on the rescaled domain from a failure of compactness.

\section{Choosing a boundary profile}\label{sec:profile}
\subsection{Singular pairs from a noncompact corner}\label{sec:singular-pairs}
We first work away from the exceptional set $F$ of Theorem~\ref{thm:translation}. Suppose $\Gamma(b)\ne0$ for a continuous boundary symbol supported on a compact subset of $S\setminus F$. Extend $b$ to the closed ball with support in a radial collar over a compact subset of $S\setminus F$. In the weighted Bergman space of Section~2 put $T=(1-P)T_b|_{\mathcal M}$. This corner from $\mathcal M$ to $Q$ is noncompact. Its domain and range are those of the transported projection, not the corner $T_j$ in the original invariant-subspace decomposition.

There exist unit vectors $f_\nu\in\mathcal M$, $q_\nu\in Q$, weakly converging to zero, and $t>0$ such that
\[
 \norm{Tf_\nu-tq_\nu}+\norm{T^*q_\nu-tf_\nu}\longrightarrow0.
\]
Indeed, the essential spectrum of $|T|$ contains a positive point $t$, since $T$ is noncompact. Every interval about $t$ has infinite-dimensional spectral projection. Choose orthonormal $f_\nu$ in successively smaller intervals contained in $(t/2,2t)$ and take $q_\nu=Vf_\nu$ for the partial isometry in $T=V|T|$. These vectors are orthonormal since the spectral subspaces are in the initial space of $V$, and both errors are bounded by $\norm{(|T|-t)f_\nu}$.

By norm approximation in $\mathcal M$ we may replace $f_\nu$ by $Du_\nu$ for polynomials $u_\nu\in I$, with $\norm{u_\nu}_{\Hcal_d(\sigma)}\le C$ by Lemma~\ref{lem:weighted-integral-model}. The replacement errors tend to zero in norm, so the singular-pair relations persist and $\norm{f_\nu}\to1$. Define $q'_\nu=(1-P)T_{\bar b}q_\nu\in Q$. These form another bounded weakly null sequence. Compactness of $H_{\bar b}$ and the second singular-pair relation give
\begin{equation}\label{eq:profile-residual}
 R_\nu=\bar b q_\nu-t f_\nu-q'_\nu,\qquad \norm{R_\nu}_{L^2(\mu)}\longrightarrow0.
\end{equation}
Here $P T_{\bar b}q_\nu=T^*q_\nu$, and the difference between $\bar b q_\nu$ and $T_{\bar b}q_\nu$ tends to zero. We also have $\norm{bf_\nu}_{L^2(\mu)}\ge t-o(1)$.

The estimate on $bf_\nu$ locates a definite part of the squared norm of $f_\nu$ near the support of $b$. By a finite cover of that support in the collar, and after passing to a subsequence, a fixed small angular coordinate patch with compact closure in $S\setminus F$ carries mass at least $2c>0$ of $|f_\nu|^2d\mu$. Since $f_\nu\to0$ locally uniformly, for every fixed sufficiently small $\epsilon>0$ that mass, up to $o(1)$, is in $0<1-|x|^2<\epsilon$. The part of this collar where $|f_\nu(x)|<1$ has arbitrarily small mass by choosing the collar thin. We can therefore prescribe successively smaller collar widths, take an increasing subsequence, and retain mass at least $c$ on the set where $|f_\nu(x)|\ge1$. We will choose the centers from these sets, so dividing by the value at the center will not enlarge the original point-evaluation bound.

\subsection{Boundary charts and the change of variables}\label{sec:charts}
Set $n=d-1$. On a slightly larger angular patch fix a smooth unitary frame $G(e)=(G'(e),e)$, with $G'$ its first $n$ columns. For $x=re$ and $\delta=1-r^2$ define the thinner, exponential chart
\begin{equation}\label{eq:thin-chart}
 \Phi_x(y,s)=e^{\delta s}(x+\sqrt{\delta}\,G'(e)y).
\end{equation}
Its limiting domain and depth function are
\begin{equation}\label{eq:limiting-domain}
 \Omega=\{(y,s)\in\C^n\times\C:\ell(y,s)>0\},\qquad
 \ell(y,s)=1-|y|^2-2\Re s.
\end{equation}
In fact $\delta^{-1}(1-|\Phi_x|^2)\to\ell$ locally uniformly, and $\partial_s(a\circ\Phi_x)=\delta(Na)\circ\Phi_x$ for holomorphic $a$. The depth is the rescaled distance variable; the exponential form also turns radial differentiation into differentiation in $s$.

The holomorphic maps
\begin{equation}\label{eq:depth-translations}
 T_{a,v}(y,s)=(y+a,s-\langle y,a\rangle-|a|^2/2+iv),\quad
 a\in\C^n,\ v\in\mathbb R,
\end{equation}
preserve $\ell$ because $|y+a|^2=|y|^2+2\Re\langle y,a\rangle+|a|^2$. Their complex Jacobian determinant is one. They commute with imaginary translation in $s$ and act transitively on each depth level: a point of depth $\ell_0$ is $T_{a,v}(0,(1-\ell_0)/2)$ for unique $(a,v)$. They will allow us to control the rescaled functions along an entire depth slab, rather than just near the origin.

For a compact $K\subset\Omega$ and each fixed $w=(y,s)\in K$, the map $x\mapsto\Phi_x(w)$ satisfies the estimate
\begin{equation}\label{eq:chart-integral}
 \int |a(\Phi_x(w))|^2\,d\mu(x)
 \le C\ell(w)^{-(\beta+1)}\norm{a}_{L^2(\mu)}^2.
\end{equation}
The integral on the left is over the chosen angular patch and the collar $0<\delta<\epsilon_K$. The constant $C$ is independent of $K$ once the collar width is chosen for $K$. To see this, the depth of the image in ball coordinates is
\[
 \delta'=1-e^{2\delta\Re s}(1-\delta+\delta|y|^2).
\]
Uniformly on $K$, both $\delta'/\delta$ and $d\delta'/d\delta$ tend to $\ell(w)$. At fixed $\delta$ the angular map is
\[
 e\longmapsto e^{i\delta\Im s}
  \frac{re+\sqrt{\delta}\,G'(e)y}{(r^2+\delta|y|^2)^{1/2}}.
\]
It is a $C^1$-small perturbation of the identity on the patch for sufficiently small $\epsilon_K$. Choose the original patch inside a convex coordinate chart with compact closure in a larger chart. In these coordinates the small derivative perturbation makes the angular map injective on that patch with Jacobian bounded below by a fixed positive constant. Since $d\mu$ is a constant times $\delta^\beta(1-\delta)^{d-1}d\delta\,dS(e)$, change of variables proves \eqref{eq:chart-integral} for every measurable $a$.

\subsection{One profile with normalization, growth, and deep decay}\label{sec:profile-selection}
Local convergence alone will not suffice for the Fourier argument. We need growth bounds along depth slabs so that the central Fourier transforms are tempered distributions, and decay along a sequence going deeper into the domain so that a zero-frequency polynomial cannot survive. The next lemma obtains these conditions for the same normalized profile, together with the relation coming from the singular pair.

\begin{lemma}\label{lem:profile}
There are a subsequence and centers $x_\nu\to\zeta$ in the chosen closed angular patch, with $\delta_\nu\to0$, $c_\nu=f_\nu(x_\nu)$ and $|c_\nu|\ge1$, such that
\[
 (f_\nu,q_\nu,q'_\nu)\circ\Phi_{x_\nu}/c_\nu\longrightarrow(f,q,q')
\]
uniformly on compact subsets of $\Omega$. The three limits are holomorphic, $f(0,0)=1$, and
\begin{equation}\label{eq:profile-relation}
 \overline{b(\zeta)}q-tf-q'=0.
\end{equation}
On each slab $1/j\le\ell\le j$, $j\ge2$, they have polynomial growth in $|y|+|\Im s|$, with an exponent independent of $j$. Moreover,
\begin{equation}\label{eq:deep-decay}
 f(0,(1-2^j)/2)\longrightarrow0\qquad(j\to\infty).
\end{equation}
\end{lemma}
\begin{proof}
The choice of centers uses \eqref{eq:chart-integral} at a finite, increasing collection of boxes and evaluation points. For each $j\ge2$ take a compact box $K_j^-$ and a slightly larger compact set $K_j^+\subset\Omega$ whose interior contains $K_j^-$. The translates of $K_j^-$ by \eqref{eq:depth-translations}, with $a\in(\mathbb Z+i\mathbb Z)^n$ and $v\in\mathbb Z$, cover the slab $1/j\le\ell\le j$. For example take $K_j^-$ with $|\Re y_i|,|\Im y_i|,|\Im s|\le2$ and $\ell\in[1/j,j]$, and $K_j^+$ with the corresponding bounds $3$ and $\ell\in[1/(2j),2j]$. To find a translate, round $y$ first, then round the imaginary part after accounting for the term $\Im\langle y-a,a\rangle$ in the translation. The parameters satisfy $|a|+|v|\le C(1+|y|+|\Im s|)^2$. The rounded coordinates lie strictly within the transverse bounds. For any compact subset of $\Omega$, a larger $j$ puts its entire depth range strictly between the endpoints. For each fixed \(j\), the lattice translates of \(K_j^-\) are locally finite, and the bounded range of the rounded parameters on compact sets gives the neighborhoods needed for normal convergence.

Write $K^+_{j,a,v}=T_{a,v}K^+_j$. Its volume and depth range do not depend on $(a,v)$. For the $\nu$th selection take a finite initial list of these translated sets and a finite initial list of the points $w_j=(0,(1-2^j)/2)$, exhausting the two countable lists. Prescribe a collar so that \eqref{eq:chart-integral} holds on all these sets and points with the same $C$. Choose an input sequence index sufficiently large for the retained mass assertion and for $\norm{R_\nu}\to0$. Sample $x$ from the retained set with probability density $|f_\nu(x)|^2d\mu(x)$ divided by its mass. Because the mass is at least $c$, the normalization by $f_\nu(x)$ cancels the sampling density and gives
\[
 \mathbb E\left|\frac{a(\Phi_x(w))}{f_\nu(x)}\right|^2
 \le (C/c)\ell(w)^{-(\beta+1)}\norm{a}_{L^2(\mu)}^2.
\]
This applies to the three holomorphic functions and also to the residual $R_\nu$.

Choose $L>2n+2$ and positive weights $\omega_{j,a,v}=\eta_j(1+|a|+|v|)^{-L}$. We choose $\eta_j$ so small that
\[
 \sum_{j,a,v}\omega_{j,a,v}\int_{K^+_{j,a,v}}\ell(w)^{-(\beta+1)}dV(w)<\infty.
\]
This is possible by depth invariance, the unit Jacobian of the translations, and summability over the lattice. The expected weighted sum of squared $L^2(K^+_{j,a,v})$ norms of all three normalized holomorphic functions on the finite list is uniformly bounded. Add the same sum for the normalized residual with an extra factor $\epsilon_\nu^{-1}$, where $\epsilon_\nu=\norm{R_\nu}_{L^2(\mu)}+\nu^{-1}$. Its expectation is bounded by a constant times $\norm{R_\nu}_{L^2(\mu)}^2/\epsilon_\nu$. If the total is bounded by $C_0$, the squared normalized residual on a fixed box is at most $C_0\epsilon_\nu/\omega_{j,a,v}$ and tends to zero once that box has entered the list.

Finally, include the evaluation terms
\[
 \sum_{j\ \text{included}}2^{j(\beta+1)/2}
 \left|\frac{f_\nu(\Phi_x(w_j))}{f_\nu(x)}\right|^2.
\]
Their expected sum is uniformly bounded by \eqref{eq:chart-integral} since $\ell(w_j)=2^j$ and $\beta>-1$. All sums at each selection are finite. Choose a center where the total is at most twice a fixed common expectation bound. Taking the collar widths less than $1/\nu$ ensures $\delta_\nu\to0$.

On each fixed translated smaller box the holomorphic triples have locally bounded suprema, by the interior mean-value inequality on $K_j^-$ applied after composition with $T_{a,v}$. The larger translated sets provide neighborhoods of all compacta. Montel's theorem and a diagonal subsequence yield the three limits. The estimate on a translated smaller box is at most $C_j(1+|a|+|v|)^{L/2}$; the rounding bound then gives polynomial growth with a common exponent independent of the slab. For each fixed $j$ the evaluation term gives $|f(0,(1-2^j)/2)|^2\le C_0 2^{-j(\beta+1)/2}$, proving \eqref{eq:deep-decay}. After another subsequence we have $x_\nu\to\zeta$, so $b\circ\Phi_{x_\nu}\to b(\zeta)$ on compacta. The local $L^2$ convergence to zero of the normalized residual proves \eqref{eq:profile-relation}. Finally $f(0,0)=1$ by the normalization at every chosen center.
\end{proof}

\section{Ideal membership and differential equations}\label{sec:profile-conditions}
\subsection{The profile and its two algebraic conditions}\label{sec:profile-statement}
The boundary profile is nonzero by construction. The singular pair gives us two ways to constrain it. The original ideal-side vectors come from $DI$, so membership in a limiting ideal will be recovered after taking a normal derivative. The quotient-side vectors are orthogonal to $DI$, and their limits satisfy differential equations coming from that orthogonality. Relation \eqref{eq:profile-relation} will give the same equations for $f$ itself.

For $p(y)=\sum_\alpha p_\alpha y^\alpha$ and an integer $a\ge\deg p$, put
\begin{equation}\label{eq:cleared-differential}
 \mathcal D_a(p)=\sum_\alpha\overline{p_\alpha}\,\partial_y^\alpha\partial_s^{a-|\alpha|}.
\end{equation}
The conjugated coefficients arise from the adjoint of polynomial multiplication in the orthogonality relation.

\begin{theorem}\label{thm:profile-conditions}
If $\Gamma(b)\ne0$ for a continuous symbol compactly supported in $S\setminus F$, there exist an affine ideal $J\subset\C[y_1,\ldots,y_{d-1}]$ and a holomorphic function $f$ on $\Omega$ with $f(0,0)=1$, the slab growth of Lemma~\ref{lem:profile}, and the depth decay \eqref{eq:deep-decay}. For $m=5k+4$, $\partial_s^m f$ belongs locally to $J\Ocal$. For every $p\in J$ one has $\mathcal D_a(p)f=0$ for some integer $a\ge\deg p$.
\end{theorem}

\subsection{Membership after a normal derivative}\label{sec:membership}
Use the centers of Lemma~\ref{lem:profile} and set $h=\delta^{1/4}$ and $G=G(e)$ in \eqref{eq:wide-chart}, suppressing the index $\nu$ on $x,r,e,\delta$. By compactness pass to a subsequence along which the Hilbert points converge. Theorem~\ref{thm:translation} gives a limiting affine ideal $J\C[y,b]$. We use this subsequence and this ideal for both membership and the differential equations below.

Expressing the thinner exponential chart \eqref{eq:thin-chart} in the wider affine coordinates of \eqref{eq:wide-chart} gives
\begin{equation}\label{eq:chart-comparison}
 \begin{split}
 B_\nu(s)&=r\frac{e^{\delta s}-1}{\delta^{3/4}},\\
 y_{\rm wide}&=e^{\delta s}y=(1+\delta^{3/4}B_\nu(s)/r)y,\qquad
 b_{\rm wide}=B_\nu(s).
 \end{split}
\end{equation}
On bounded $s$ disks this normal coordinate tends to zero. More importantly, the parameter $B_\nu(s)$ stays in a fixed small disk even on $s$ disks of radius comparable to $\delta^{-1/4}$. This is the second use of the wider scale: it gives derivative estimates for the local projections, independently of the rate at which the Hilbert points converge.

\begin{proposition}\label{prop:derivative-membership}
For $m=5k+4$, every $s$-slice of $\partial_s^m f$ belongs locally in the $y$ variable to the analytic ideal $J\Ocal$ on $\Omega$. This applies on an arbitrarily small fixed neighborhood in $y$, uniformly for $s$ in a small disk.
\end{proposition}
\begin{proof}
Take the matrices $A_\theta,C_\theta$ of Lemma~\ref{lem:polynomial-rows}. Their limiting matrices restricted to $b=0$ form a presentation of $J$ with exact relations. Indeed $\C[y,b]/J\C[y,b]$ is free over $\C[b]$ (possibly of infinite rank). Tensoring a free resolution with $\C[y,b]/(b)$ has no higher homology. More explicitly,
\[
 \operatorname{Tor}_i^{\C[y,b]}(\C[y,b]/(b),\C[y,b]/J\C[y,b])=0\qquad(i\ge1),
\]
by the two-term resolution of the specialization and injectivity of multiplication by $b$ on the second module. Thus specialization of the first syzygy matrix still generates the row's relations. This is where invariance of the scheme under complex normal translation is needed.

Fix $(y_0,s_0)\in\Omega$. Take a small privileged neighborhood $K$ in $y$ from Lemma~\ref{lem:privileged-division} and a disk about $s_0$, with the compact product contained in $\Omega$. For a complex parameter $B$, evaluate the fiber matrices at $((1+\delta^{3/4}B/r)y,B)$. If $|B|<\eta$ for a sufficiently small fixed $\eta>0$, these are small perturbations of the limiting matrices at $b=0$, uniformly on $K$ for all sufficiently large $\nu$. They compose to zero. Lemma~\ref{lem:privileged-division} gives bounded holomorphic projections $L_\nu(B)$ whose kernels are the images of the specialized rows and whose ranges are a fixed complement $W$. On compact $s$ disks, $L_\nu(B_\nu(s))\to L_0$ in norm, where $L_0$ is the projection for the limiting matrices at $b=0$. In addition, on each bounded disk in $s$ and for every $j\ge0$,
\begin{equation}\label{eq:projection-derivatives}
 \norm{\partial_s^j L_\nu(B_\nu(s))}\le C_j\delta^{j/4}.
\end{equation}
Indeed \eqref{eq:chart-comparison} keeps $|B_\nu(s')|<\eta$ on $|s'-s|\le c_0\delta^{-1/4}$ for sufficiently small fixed $c_0$, by $|e^t-1|\le|t|e^{|t|}$. Cauchy's estimate on this large disk gives \eqref{eq:projection-derivatives}. Only the presentation matrices and their projections need to be defined on the large disk; the physical functions will be used only on the original product inside $\Omega$.

As a $B(K)$-valued function on the small physical disk put
\[
 H_\nu(y,s)=\frac{e^{\delta s}}{\delta^k c_\nu}u_\nu(\Phi_{x_\nu}(y,s)).
\]
For each such $s$, it lies in $\ker L_\nu(B_\nu(s))$: the polynomial $u_\nu\circ\Xi_{x,h,G}$ belongs to the wide ideal and its polynomial row representation specializes as in \eqref{eq:chart-comparison}. The scalar factor does not affect membership. Lemma~\ref{lem:weighted-integral-model} and the choice of normalization give
\begin{equation}\label{eq:profile-primitive}
 \norm{H_\nu(\cdot,s)}_{B(K)}\le C\delta^{-k-\gamma},\qquad
 \partial_s^k H_\nu=\frac{e^{\delta s}}{c_\nu} f_\nu\circ\Phi_{x_\nu}\longrightarrow f.
\end{equation}
For the bound use $1-|\Phi_x|^2\ge c_K\delta$, $|c_\nu|\ge1$, and the uniform bound on $\norm{u_\nu}_{\Hcal_d(\sigma)}$. The identity follows by iterating $\partial_s(e^{\delta s}u\circ\Phi_x)=\delta e^{\delta s}((1+N)u)\circ\Phi_x$.

Although the $k$th derivatives converge, the lower Taylor coefficients of $H_\nu$ need not stay bounded. Subtract its Taylor polynomial $P_\nu(s)$ in $s-s_0$ of degree $k-1$. Its coefficients are $O(\delta^{-k-\gamma})$ in $B(K)$ by Cauchy's estimate on a fixed disk. The remainders $H_\nu-P_\nu$ converge on smaller disks to the $k$-fold primitive of $f$ with zero initial derivatives of orders $0,\ldots,k-1$, by \eqref{eq:profile-primitive}. Write $L_\nu(s)$ temporarily for the composition in \eqref{eq:projection-derivatives}. Differentiate the identity
\[
 L_\nu(s)(H_\nu-P_\nu)=-L_\nu(s)P_\nu
\]
a total of $M=6k+4$ times. Since at most $k-1$ derivatives can hit the polynomial, the differentiated right-hand side is bounded on smaller disks by a constant times
\[
 \delta^{(M-k+1)/4-k-\gamma}.
\]
The exponent is $(k+5)/4-\gamma>0$ by our choice of $k$. In the Drury--Arveson and logarithmic spaces it is $(k+3)/4$. This controls the differentiated Taylor contribution without any convergence rate for the Hilbert points. Uniform convergence and holomorphy on the left give $L_0\partial_s^{M-k}f=0$. The kernel of $L_0$ is the row image on $K$. This proves the assertion with $m=M-k=5k+4$, independent of the center, ideal multiplicities and choice of $K$. Since the limiting ideal is independent of $s$, joint local membership follows from Corollary~\ref{cor:limit-membership}.
\end{proof}

\subsection{Clearing the Bergman adjoints}\label{sec:adjoints}
We next derive the equations from the quotient-side vectors on the same subsequence. It is important to use adjoints in the weighted Bergman space where those vectors are orthogonal to $DI$. The bounded-degree approximations of Lemma~\ref{lem:polynomial-rows} let us turn this orthogonality into equations for the limiting polynomials, even though the ideal varies with the centers.

\begin{proposition}\label{prop:profile-equations}
For every $p\in J$ there is an integer $a\ge\deg p$ such that $\mathcal D_a(p)q=\mathcal D_a(p)q'=\mathcal D_a(p)f=0$ on $\Omega$.
\end{proposition}
\begin{proof}
For any $v\in Q$, the formal Bergman adjoint identity is
\begin{equation}\label{eq:formal-adjoint}
 P_1(M_z)^*Dv=0\qquad(P_1\in I).
\end{equation}
For a polynomial $l$, the coefficientwise Bergman pairing of the left side with $l$ equals that of $Dv$ with $P_1l$. Only finitely many coefficients enter. Since $D$ is a real degree multiplier, this equals $\langle v,D(P_1l)\rangle_{B_\beta}=0$. Testing all monomials proves the identity coefficient by coefficient. Here $Dv$ is holomorphic, and its pairing with polynomials is valid even if it has infinite Bergman norm.

The formula $M_{z_i}^*=(N+\lambda)^{-1}\partial_{z_i}$ from Section~2, and its finite products in \eqref{eq:formal-adjoint}, act on convergent Taylor series. Write $L_j=(N+\lambda)_j$ for the rising factorial of the degree operator. For a scalar $c$,
\begin{equation}\label{eq:clearing-step}
 L_j(M_{z_i}^*-c)=\bigl(\partial_{z_i}-c(N+\lambda+j-1)\bigr)L_{j-1}
 \qquad(j\ge1),
\end{equation}
since $\partial_{z_i}\phi(N)=\phi(N+1)\partial_{z_i}$. This identity clears one denominator at a time and leaves a differential operator of bounded order after clearing a polynomial of bounded degree.

For $p\in J$ choose polynomials in the wide affine ideals converging coefficientwise to $p(y)$, with degrees bounded by an integer $H\ge\deg p$, by Lemma~\ref{lem:polynomial-rows}. Substituting $b=\delta^{1/4}s$ gives polynomials $p_\nu(y,s)$ of degree at most $H$ tending to $p(y)$. Use the thin affine coordinates
\[
 z=G(e)(\sqrt{\delta}\,y,r+\delta s).
\]
Their inverse composed with the exponential chart sends $(y,s)$ to $(e^{\delta s}y,r(e^{\delta s}-1)/\delta)$ and tends to the identity, with holomorphic inverses on compact subsets of $\Omega$. Thus $v_\nu/c_\nu$ in affine coordinates has the same local limit $v$ as in Lemma~\ref{lem:profile}, where $v_\nu=q_\nu$ or $q'_\nu$. The physical polynomial before rotation is
\[
 P_{1,\nu}(z)=p_\nu\left(\frac{(G(e)^*z)'}{\sqrt{\delta}},
                     \frac{(G(e)^*z)_d-r}{\delta}\right)\in I.
\]
Indeed undoing the wide substitution gives the normal argument $((G(e)^*z)_d-r)/\delta^{3/4}$ of the polynomial in the wide ideal. A unitary change of frame is allowed because the norms and $N$ are unitarily invariant. Work in the rotated physical coordinates, denoted by $z$ again. There
\[
 N=N_y+(r/\delta+s)\partial_s,\qquad N_y=\sum_{i=1}^n y_i\partial_{y_i}.
\]
Consequently $\delta^k Dv_\nu/c_\nu$ in these coordinates tends locally uniformly with all derivatives to $\partial_s^k v$.

Apply $\delta^H L_H$ to \eqref{eq:formal-adjoint} for $P_{1,\nu}$ acting on $\delta^k Dv_\nu/c_\nu$. On each monomial, use \eqref{eq:clearing-step} successively, assigning a factor $\delta$ to each of the $H$ positions. A tangential factor has denominator $\sqrt{\delta}$ and gives $\delta\partial_{z_i}/\sqrt{\delta}=\partial_{y_i}$. A centered normal factor has denominator $\delta$ and gives, for a bounded nonnegative integer $j$,
\[
 \partial_{z_d}-r(N+\lambda+j)=(1-rs)\partial_s-r(N_y+\lambda+j).
\]
Here $\partial_{z_d}=\delta^{-1}\partial_s$ and $(1-r^2)/\delta=1$. Each unused factor contributes $\delta(N+\lambda+j)\to\partial_s$. For a monomial of total length $l$ the $l$ successive commutations leave exactly $H-l$ unused factors on the right. These products act in the order supplied by \eqref{eq:clearing-step}. All the differential operators have uniformly bounded order and convergent coefficients on compact sets. The coefficients of the monomials involving $s$ tend to zero, and the operators corresponding to those monomials remain bounded on compacta when applied to the locally convergent holomorphic sequence. A surviving monomial $y^\alpha$ therefore gives $\partial_y^\alpha\partial_s^{H-|\alpha|+k}v$, with the conjugated coefficient of $p$ from the adjoint. Summing proves the equations with $a=H+k$ for both $q$ and $q'$. Their scalar relation \eqref{eq:profile-relation} gives the same equation for $f$, since $t>0$.
\end{proof}

\begin{proof}[Proof of Theorem~\ref{thm:profile-conditions}]
Use Lemma~\ref{lem:profile} and the same subsequence and limiting Hilbert point in Propositions~\ref{prop:derivative-membership} and \ref{prop:profile-equations}. For each fixed $p$, its bounded-degree approximants in Lemma~\ref{lem:polynomial-rows} exist along this sequence itself. No new subsequence depending on $p$ is needed. Hence $f$ and $J$ satisfy the stated conditions simultaneously for all $p\in J$.
\end{proof}

\begin{remark}[The direct Bergman calculation]\label{rem:direct-bergman}
In an original weighted Bergman space one can also take $D=1$ and use the original integral norm throughout. Then $f_\nu=u_\nu\in I$. On the fixed small physical product the projections $L_\nu(B_\nu(s))$ annihilate $f_\nu\circ\Phi_{x_\nu}/c_\nu$ itself. This sequence is locally bounded by Lemma~\ref{lem:profile}, so passage to the limit gives $L_0 f=0$ directly. Thus in the direct Bergman proof one can use $m=0$ with no differentiated Taylor terms, and in the adjoint calculation set $k=0$ while keeping $\lambda=d+1+\beta$. The preceding transfer covers the other scalar kernels.
\end{remark}

We have reduced the compactness question away from $F$ to a uniqueness problem on $\Omega$. For one fixed ideal $J\subset\C[y]$, the function $f$ is holomorphic, normalized by $f(0,0)=1$, has polynomial growth on each depth slab with a common exponent, and tends to zero at the deep points in \eqref{eq:deep-decay}. It satisfies local membership $\partial_s^m f\in J\Ocal$ and, for every $p\in J$, the equation $\mathcal D_a(p)f=0$ for some integer $a\ge\deg p$. We must show that any holomorphic function with these growth, decay, membership and differential conditions has $f(0,0)=0$. The membership assertion concerns a normal derivative, not $f$ itself. The next section proves the Gaussian uniqueness statement that will be used in Section~7 to rule out this normalized profile.

\section{Gaussian uniqueness for affine ideals}\label{sec:gaussian}
\subsection{The uniqueness statement and a one-generator guide}\label{sec:gaussian-opening}
The preceding sections give the ideal and differential conditions of a boundary profile. In Section~\ref{sec:fourier}, the positive-frequency case of the Fourier argument will lead to an entire function that belongs locally to an analytic ideal generated by polynomials and satisfies the corresponding Fischer differential equations. We first prove that such a function must vanish under a Gaussian growth bound.

Bruce and Dor-On establish the corresponding entire-function criterion in \cite[Proposition~4.2]{BruceDorOn}. We give a proof using the complete presentations, two-ball division and sampled coefficient norms of Ding, Fang and Tang \cite[Sections~4--8]{DingFangTang}. The growth bound we will obtain allows a polynomial factor in addition to the Gaussian. It need not give a function of finite ordinary Fock norm. We therefore work with a polynomially weighted Gaussian norm.

Write $z\in\C^n$ in this section, $d\gamma=\pi^{-n}e^{-|z|^2}\,dV(z)$, and, for a fixed $K>0$ and $R\geq1$, set
\begin{equation}\label{eq:gaussian-weight}
 W_R(z)=(1+|z|^2/R^2)^{-K},\qquad
 \norm{b}_R^2=\int_{\C^n}|b|^2 W_R\,d\gamma.
\end{equation}
For a polynomial $p=\sum_\nu p_\nu z^\nu$ let
$p^\sharp(\partial)=\sum_\nu\overline{p_\nu}\partial^\nu$.
Membership in $L\Ocal$ for an ideal $L\subset\C[z]$ will mean membership in the analytic ideal on a neighborhood of every point.

\begin{theorem}\label{thm:gaussian-uniqueness}
Let $n\geq1$ and let $g$ be entire, locally in $L\Ocal$. Suppose
$p^\sharp(\partial)g=0$ for all $p\in L$.
If $\norm{g}_1<\infty$ in \eqref{eq:gaussian-weight} for some $K>0$, then $g=0$.
In particular it suffices that $e^{-|z|^2/2}|g(z)|\leq C(1+|z|)^A$.
\end{theorem}

For the growth assertion one can take any $K>A+n$ with $K>0$. For fixed $R\geq1$, we have $W_R\leq R^{2K}W_1$, so $\norm{g}_R$ is finite. This does not imply a bound on $\norm{g}_R$ uniform in $R$. For example, $e^{z^2/2}$ on $\C$ has bounded Gaussian-weighted modulus but infinite ordinary Fock norm.

The main step is to write $g=\Phi h$, where $\Phi$ is a polynomial generating row for $L$, and to bound $h$ in a suitable coefficient norm by $C\norm{g}_R$, with $C$ independent of $R$. To see why the coefficient norm matters, consider the single generator $p(z)=z-a$ on $\C$. Its sampled metric at $z$ is the scalar $|z-a|^2+\rho^2/2$, where $\rho$ is the sampling length. It controls the coefficient even at a zero of $p$. We will use a sampled metric for the complete row of generators.

Gaussian integration by parts then gives a term which vanishes by the Fischer equations, and error terms in which at least one derivative falls on the weight or the cutoff. After removing the cutoff, we will obtain
\[
 \norm{g}_R^2\leq \frac{C_{L,K}}{R}\norm{g}_R^2.
\]
We can take $R$ large after fixing $L$ and $K$. Since $\norm{g}_R$ is finite and $W_R>0$, the estimate forces $g=0$. There is no need to pass to the unweighted norm. The next two subsections establish the lifting bound used in this argument.

\subsection{Complete presentations, sampled metrics, and local lifting}\label{sec:gaussian-local}
For Theorem~\ref{thm:gaussian-uniqueness}, the zero ideal is immediate from local membership, and the unit ideal from the equation for $p=1$. We may therefore take $L$ nonzero and proper. Denote by $\mathcal L$ the ideal sheaf of its scheme-theoretic closure in $\mathbb P^n$, so that the ideal on the affine chart is $L$. Use the complete presentation of Ding, Fang and Tang \cite[Proposition~4.3]{DingFangTang}, restricted to this chart. Write its polynomial matrices as
\[
 E_n\xrightarrow{d_n} E_{n-1}\longrightarrow\cdots
 \longrightarrow E_1\xrightarrow{d_1}E_0\xrightarrow{\Phi}E_{-1}=\Ocal,
 \qquad d_0=\Phi.
\]
On the affine chart each $E_q$ is trivial with coefficient fiber $\C^{r_q}$; its projective bundle is a direct sum of copies of $\Ocal(-D_q)$. The completeness of the presentation means that at each stage the column space is obtained from all global sections of the preceding kernel at the chosen twist. More explicitly, with $\mathcal K_0=\mathcal L$ and $\mathcal K_q=\ker d_{q-1}$ for $q\geq1$, take
\[
 V_q=H^0(\mathbb P^n,\mathcal K_q(D_q)),\qquad
 E_q=V_q\otimes\Ocal(-D_q),\qquad
 d_q=\text{untwisted evaluation}.
\]
Here the degrees $D_q$ are nondecreasing and are chosen uniformly regular over the associated proper Hilbert or Quot family, as in the cited proposition. Each $\mathcal K_q(D_q)$ is generated by its sections, so $\operatorname{im}d_q=\mathcal K_q$ as sheaves. The last source may still have relations. After removing the common target twist, the polynomial degree of the $q$th matrix is at most $D_q-D_{q-1}$, with $D_{-1}=0$. Fix bases in the complete section spaces. The analytic complex is exact at its intermediate terms and $\Phi$ generates $L$ on the affine chart. Zero coefficient stages contribute nothing to the argument below.

We need local division estimates at arbitrary affine centers, including centers that go to infinity. The polynomial coefficients can grow with the center. We measure a coefficient vector instead by the norm of its image under the polynomial matrix on a ball about that center. For a sampling length $\rho>0$ (later fixed with $\rho\geq1$), define smooth Hermitian forms recursively at $a\in\C^n$ by
\begin{equation}\label{eq:sampled-metrics}
 G_{-1}=1,\qquad
 G_q(a)=\int_{B_1} d_q(a+\rho u)^*G_{q-1}(a)d_q(a+\rho u)\,d\mu(u),
\end{equation}
where $\mu$ is probability volume on the unit ball of $\C^n$. In this integral the preceding metric is frozen at $a$. The columns are linearly independent as vector polynomials; inductively, the metrics are positive definite at each nonzero stage. Write $|v|_{G_q(z)}^2=v^*G_q(z)v$ and
\[
 \norm{h}_{q,R}^2=\int_{\C^n}|h(z)|_{G_q(z)}^2W_R(z)\,d\gamma(z),
\]
also for forms, using the Euclidean form norm. The stage $-1$ norm is the scalar norm from \eqref{eq:gaussian-weight}.

\begin{lemma}[Uniform affine lifting]\label{lem:gaussian-lifting}
There is a sampling length $\rho$ for the chosen presentation of $L$ such that, for each $K>0$, there is a constant $C_{L,K}<\infty$ with the following property. For every $R\geq1$ and every entire $b$ locally in $L\Ocal$ with $\norm{b}_R<\infty$, there is an entire vector $h$ with
\begin{equation}\label{eq:gaussian-lift}
 \Phi h=b,\qquad \norm{h}_{0,R}\leq C_{L,K}\norm{b}_R.
\end{equation}
For fixed $K$ and presentation, the same $C_{L,K}$ works for all $R\geq1$.
\end{lemma}

The sampling length $\rho$ fixes the coefficient metrics, whereas $R$ varies the scalar weight. We first prove local division in the sampled metrics and estimate their curvature. The global lifting lemma will then follow by joining the local lifts and correcting their antiholomorphic derivatives.

\begin{proposition}\label{prop:two-ball-affine}
For each prescribed output radius $s>0$ there are $\Lambda(s)>s$ and $C(s)$ such that all normalized matrices of all the nonzero stages admit two-ball $L^2$-division with these constants, for every affine center and positive sampling length.
\end{proposition}
\begin{proof}
For a fixed center $a$ set $B_q=G_q(a)^{1/2}$ and $B_{-1}=1$. The normalized matrices
\[
 A_q(u)=B_{q-1}d_q(a+\rho u)B_q^{-1}
\]
have orthonormal columns in the finite-dimensional space of vector polynomials on $B_1$ with its $L^2(\mu)$ inner product. Their tuples thus have compact coefficient closure. To apply the two-ball division theorem of Ding, Fang and Tang \cite[Theorem~C]{DingFangTang}, we must also verify that the homogeneous image dimensions do not change at limits of these matrices, even when the centers escape to infinity.

Homogenize each matrix to its prescribed degree $D_q-D_{q-1}$. The affine change of coordinates is the restriction of the projective automorphism
\[
 [Z_0:Z']\longmapsto[Z_0:aZ_0+\rho Z'].
\]
The invertible target matrix changes the constant basis of a bundle whose summands have the same twist. The source change only chooses a basis for the complete section space. Thus the column span at degree $D_q$ is a complete section space of a kernel in precisely the Hilbert or Quot family used to choose $D_q$. The map from that proper family to its Grassmannian of complete section spaces has closed image, by base change and properness \cite[Proposition~4.8]{DingFangTang}. Independence of the normalized columns persists at a coefficient limit; hence their limiting span is again such a complete section space. Common regularity implies that the homogeneous polynomial image is zero below its source shift and has the prescribed Hilbert polynomial as its dimension in every degree at or above that shift \cite[Lemma~4.4 and Theorem~4.10]{DingFangTang}. This verification uses no upper bound on the center and works for every $\rho>0$.

Apply the two-ball division theorem \cite[Theorem~C]{DingFangTang} to each compact family of normalized homogenizations after subtracting the common target shift. Its hypotheses are fixed matrix sizes and degrees and constant dimensions of the homogeneous polynomial images at every degree. The preceding argument verifies these hypotheses. For a holomorphic datum in the analytic image on $B_{\Lambda_q(s)}$, the theorem gives a holomorphic preimage on $B_s$ whose $L^2$ norm is at most a constant times the datum's larger-ball $L^2$ norm. Taking the maximum of the finitely many radii and constants gives the result, restricting the datum to the relevant input ball when necessary.
\end{proof}

The normalized matrices give local solutions. To estimate them in the varying metrics, we need to compare the metrics at nearby points. We also need a curvature bound to obtain an entire solution. Both follow from a derivative estimate in a fixed space of polynomials.

\begin{lemma}\label{lem:sampled-curvature}
In the coefficient metrics \eqref{eq:sampled-metrics}, the maps $d_q$ have uniformly bounded pointwise norm, $\|\Theta(G_q)\|_{\mathrm{Nak}}\leq C/\rho^2$, and $G_q(a)$ and $G_q(z)$ are comparable on $|z-a|\leq s\rho$ with a constant depending only on the presentation and $s$. At stage zero the metric controls every jet of the generating row as in \eqref{eq:row-jet} below.
\end{lemma}
\begin{proof}
Write $G_q(a)=F(a)^*F(a)$. By the recursive definition the vector $F(a)v$, for $v\in\C^{r_q}$, is the polynomial
\[
 d_0(a+\rho u_0)d_1(a+\rho u_1)\cdots d_q(a+\rho u_q)v
\]
in independent variables $u_0,\ldots,u_q$, with the product $L^2$ norm. Differentiating at the center gives
\[
 \rho\,\partial_{a_j}F(a)v=\sum_{l=0}^q\partial_{u_{l,j}}F(a)v.
\]
Each derivative in a sample variable is a bounded operator on the fixed finite-dimensional polynomial space. Therefore $\|\partial_{a_j}F(a)v\|\leq C\rho^{-1}\|F(a)v\|$. The identities $\partial G=F^*\partial F$ and $\overline\partial_k\partial_j G=(\partial_kF)^*\partial_j F$ give relative first and mixed second derivative bounds $C/\rho$ and $C/\rho^2$ in the metric's own norm. The formula $\Theta(G)=\overline\partial(G^{-1}\partial G)$ gives the curvature bound. Bounds for its matrix components in a $G_q$-orthonormal fiber basis control the Nakano form after a fixed dimension factor.

Integrating the first derivative bound along the segment from $a$ to $z$ compares $G_q(a)$ and $G_q(z)$ in both directions when $|z-a|\leq s\rho$. Evaluation at zero in the last sample variable gives
\[
 |d_q(z)v|_{G_{q-1}(z)}\leq C|v|_{G_q(z)}.
\]
At stage zero, differentiated evaluation gives
\begin{equation}\label{eq:row-jet}
 |(\partial^\alpha\Phi)(z)v|\leq C_\alpha\rho^{-|\alpha|}|v|_{G_0(z)}
 \qquad(0\leq |\alpha|\leq\deg\Phi).
\end{equation}
Equivalently, orthogonality of the sample monomials on the unit ball gives
\[
 |v|_{G_0(z)}^2=\sum_{|\alpha|\leq D_0}
 \frac{n!\rho^{2|\alpha|}}{\alpha!(n+|\alpha|)!}
 |(\partial^\alpha\Phi)(z)v|^2.
\]
This is the finite-jet identity of \cite[(6.6)]{DingFangTang}. At higher stages the independent sample variables in the product defining $F(a)$ give positive metrics even though consecutive polynomial matrices compose to zero. All constants in the bounds above are independent of $\rho$.
\end{proof}

\subsection{Global lifting on the full affine chart}\label{sec:gaussian-global}
The preceding local estimates do not yet give a single entire coefficient vector. We use the exact presentation to join the local solutions, with a weighted $\overline\partial$ estimate at each stage. The crucial point is that the curvature bound can be made small by increasing $\rho$, and the Gaussian supplies a fixed positive curvature independently of $R$.

\begin{proof}[Proof of Lemma~\ref{lem:gaussian-lifting}]
Choose $\rho\geq1$ so large that the negative part of the Nakano curvature is bounded by one half the Euclidean Gaussian curvature at all stages. The scalar potential
\[
 \phi_R(z)=|z|^2+K\log(1+|z|^2/R^2)
\]
has Levi form at least that of $|z|^2$, since the logarithmic term is plurisubharmonic. Thus the metrics $G_q e^{-\phi_R}$ have a common strictly positive Nakano lower bound. On the complete Euclidean K\"ahler space, the $L^2$ Dolbeault estimate gives a solution of $\overline\partial u=\xi$ with $\norm{u}_{q,R}\leq C\norm{\xi}_{q,R}$ for every closed square-integrable $E_q$-valued form of positive antiholomorphic degree \cite[Theorem~8.4, pp.~33--34]{DemaillyLtwo}. One may apply the $(n,j)$ estimate by wedging a $(0,j)$-form with the unit parallel holomorphic volume form. The estimate is uniform in $R$ and applies to distributionally closed data.

\smallskip\noindent\emph{Local lifts in the weighted norms.}
On the input ball $B(a,\Lambda(s)\rho)$ the constant matrices $B_j=G_j(a)^{1/2}$ compare the varying fiber norms to ordinary ones by Lemma~\ref{lem:sampled-curvature}. In addition, the nonvanishing holomorphic factor
\[
 m_a(z)=\exp\big(-|a|^2/2-\langle z-a,a\rangle\big)
\]
removes the linear part of the Gaussian, since $|m_a(z)|^2e^{-|z-a|^2}=e^{-|z|^2}$. The remaining Gaussian and its reciprocal are bounded on this ball. The ratio $W_R(z)/W_R(a)$ is bounded above and below there uniformly in $a$ and $R$, because $|\nabla\log W_R|\leq K/R$. Apply Proposition~\ref{prop:two-ball-affine} in $u=(z-a)/\rho$ to $m_a B_{q-1}$ times a holomorphic image datum, then undo the gauge and the constant changes of basis. This gives a holomorphic lift on $B(a,s\rho)$ with coefficient norm bounded by a constant times the datum norm on the input ball, in the actual varying metrics and weight. The Jacobians of the coordinate change cancel in the two norms. This constant can depend on $\Lambda(s)$ and the fixed $\rho$, but not on $a$ or $R$.

\smallskip\noindent\emph{Global correction.}
The local lifts need not agree on overlaps. Their differences lie in the relation sheaf, so the exact presentation allows us to correct them in successive stages. Choose a Euclidean lattice and a subordinate smooth partition of unity $\chi_i$ on balls of radius $2\rho$ about centers $a_i$, with $|\nabla\chi_i|\leq C/\rho$. Fixed enlargements have bounded overlap. For each increasing tuple $I=(i_0,\ldots,i_q)$ of distinct indices whose cover balls intersect, anchor the construction at $a_{i_0}$. Choose $s_n>5$ and then $s_{q-1}>\Lambda(s_q)+5$. The input ball of radius $\Lambda(s_q)\rho$ about the anchor of $I$ lies in the output ball of radius $s_{q-1}\rho$ of every codimension-one face: their anchors are at most $4\rho$ apart.

First choose local lifts $c_{0,i}$ with $\Phi c_{0,i}=b$. At each successive stage choose holomorphic $c_{q,I}$ on the output ball such that
\[
 d_q c_{q,I}=(\delta_C c_{q-1})_I,
\]
where $\delta_C$ is the alternating \v{C}ech difference. The face inclusions ensure that the difference is holomorphic on the whole input ball. At the first stage it is killed by $\Phi$; at later stages it is killed by $d_{q-1}$ since $\delta_C^2=0$. Exactness gives membership in the image sheaf, so the local estimate applies. Extend these cochains by alternation and by zero on repeated indices. The sum over the relevant increasing tuples of squared output norms of $c_{q,I}$ is at most $C_q\norm{b}_R^2$. For $q=0$ this follows from bounded overlap of the input balls. For larger $q$, each face belongs to a bounded number of relevant cofaces, so the local division estimate gives the bound inductively.

Put $\alpha_i=\overline\partial\chi_i$ and form
\[
 \eta_q=\sum_{i_0,\ldots,i_q}
 \chi_{i_0}\alpha_{i_1}\wedge\cdots\wedge\alpha_{i_q}
 c_{q,i_0\ldots i_q}.
\]
Each summand extends by zero from its output ball. This locally finite sum satisfies $\norm{\eta_q}_{q,R}\leq C'_q\norm{b}_R$, by the squared-sum bounds, bounded overlap and cutoff derivative bounds. The identities $\sum_i\chi_i=1$ and $\sum_i\alpha_i=0$ give
\[
 \Phi\eta_0=b,\qquad d_q\eta_q=\overline\partial\eta_{q-1}.
\]
In the second identity the face deleting $i_0$ gives $\overline\partial\eta_{q-1}$ and the other faces sum to zero. Since $\eta_n$ is of antiholomorphic degree $n$, it is closed. Put $\xi_n=\eta_n$. For $q=n,\ldots,1$ solve $\overline\partial u_q=\xi_q$ by the complete-space estimate and set $\xi_{q-1}=\eta_{q-1}-d_q u_q$. Then
\[
 \overline\partial\xi_{q-1}=d_q(\eta_q-\xi_q)=0:
\]
the difference in parentheses is zero at the top and otherwise equals $d_{q+1}u_{q+1}$. If $\norm{\xi_q}_{q,R}\leq b_q\norm{b}_R$, the solution estimate and boundedness of $d_q$ give
\[
 \norm{\xi_{q-1}}_{q-1,R}
 \leq (C'_{q-1}+C_{\mathrm{map}}C_{\overline\partial} b_q)\norm{b}_R.
\]
Starting with $b_n=C'_n$ gives a finite bound $b_0=C_{L,K}$. The local division constants may depend on the fixed $\rho$, and the comparisons of the scalar weight on input balls may depend on $K$. They are all uniform in $R$ and enter only this finite recursion. Distributional holomorphy implies that $\xi_0$ is entire, and $\Phi\xi_0=b$. Taking $h=\xi_0$ proves \eqref{eq:gaussian-lift}.
\end{proof}

\subsection{Integration by parts and absorption}\label{sec:gaussian-absorption}
The lifting estimate bounds the coefficient vector in the sampled metric with the same Gaussian weight as the original function. We now show that integration by parts only requires the combinations of coefficients controlled by \eqref{eq:row-jet}. In particular, we will not need to bound the inverse of the sampled metric by a power of the center coordinate.

For a multiindex $\eta$ set
\[
 \mathfrak D^\eta g(z)=\left[(\partial_w-\overline z)^\eta g(w)\right]_{w=z}.
\]
For each $\eta$ there is $C_{\eta,K}$ independent of $R\geq1$ such that
\begin{equation}\label{eq:gaussian-centered-derivative}
 \norm{\mathfrak D^\eta g}_R\leq C_{\eta,K}\norm{g}_R.
\end{equation}
Indeed, apply the interior derivative estimate on the unit ball to the holomorphic function $v\mapsto e^{-|z|^2/2-\langle v,z\rangle}g(z+v)$ at $v=0$. This gives
\[
 e^{-|z|^2}|\mathfrak D^\eta g(z)|^2
 \leq C_\eta\int_{B(z,1)} |g(w)|^2e^{-|w|^2}\,dV(w).
\]
Multiply by $W_R(z)$ and integrate. Comparability of $W_R$ on unit balls, uniformly for $R\geq1$, and Fubini give \eqref{eq:gaussian-centered-derivative}.

\begin{proof}[Proof of Theorem~\ref{thm:gaussian-uniqueness}]
Use $h$ from Lemma~\ref{lem:gaussian-lifting} for $b=g$ and write $\Phi=(p_1,\ldots,p_t)$. For a scalar $\psi\in C_c^\infty(\C^n)$, Gaussian integration by parts gives the exact identity
\begin{equation}\label{eq:gaussian-ibp}
 \int_{\C^n}(\Phi h)\overline g\,\psi\,d\gamma
 =\sum_\alpha\frac{1}{\alpha!}\int_{\C^n}
 (\overline\partial^\alpha\psi)\sum_{j=1}^t h_j
 \overline{(\partial^\alpha p_j)^\sharp(\partial)g}\,d\gamma.
\end{equation}
Here $\overline\partial^\alpha$ denotes repeated derivatives in $\overline z$, and the sum ends at the polynomial degree. For a monomial $z^\nu$, use $z^\nu e^{-|z|^2}=(-1)^{|\nu|}\overline\partial^\nu e^{-|z|^2}$ and integrate the derivatives onto $\overline g\psi$; all derivatives of $h$ vanish by holomorphy. The binomial coefficients from the product rule give the coefficients of $\partial^\alpha p_j$ divided by $\alpha!$. In particular, the term with $\alpha=0$ involves only the Fischer equations $p_j^\sharp(\partial)g=0$.

To estimate the other terms, expand each polynomial $\partial^\alpha p_j$ at the integration point $z$. We must sum over the row before taking absolute values, because the sampled metric controls the sum rather than the individual coefficients. This gives
\begin{equation}\label{eq:gaussian-row-expansion}
 \begin{aligned}
 &\sum_{j=1}^t h_j(z)\overline{(\partial^\alpha p_j)^\sharp(\partial)g(z)}\\
 &\qquad=\sum_\eta\frac{(\partial^{\alpha+\eta}\Phi)(z)h(z)}{\eta!}
 \overline{\mathfrak D^\eta g(z)}.
 \end{aligned}
\end{equation}
Equations \eqref{eq:row-jet} and \eqref{eq:gaussian-centered-derivative}, followed by Cauchy--Schwarz, bound its $L^1(W_R\,d\gamma)$ norm by $C\norm{h}_{0,R}\norm{g}_R$ for every $\alpha$, uniformly in $R$. The sampled row controls exactly the coefficient combinations in \eqref{eq:gaussian-row-expansion}, even when its metric has small eigenvalues.

Choose $\psi=W_R\chi(z/M)$ with $M\geq1$, where $0\leq\chi\leq1$ is smooth, compactly supported and equal to one near the unit ball. For every nonzero $\alpha$,
\[
 |\overline\partial^\alpha\psi|
 \leq C_{\alpha,K,\chi}(R^{-1}+M^{-1})W_R.
\]
Indeed, scaling and differentiating $(1+|z|^2)^{-K}$ gives the stronger estimate $|\overline\partial^\alpha W_R|\leq C_{\alpha,K}R^{-|\alpha|}W_R$, and the corresponding cutoff derivatives have size $O(M^{-|\alpha|})$. The term $\alpha=0$ in \eqref{eq:gaussian-ibp} vanishes since each $p_j\in L$. The remaining terms, \eqref{eq:gaussian-row-expansion} and \eqref{eq:gaussian-lift} give
\begin{align*}
 \int_{\C^n}|g|^2W_R\chi(z/M)\,d\gamma
 &\leq C(R^{-1}+M^{-1})\norm{h}_{0,R}\norm{g}_R\\
 &\leq C'_{L,K}(R^{-1}+M^{-1})\norm{g}_R^2,
\end{align*}
where $C'_{L,K}$ is independent of $R,M$. At fixed $R$, dominated convergence as $M\to\infty$ gives
\begin{equation}\label{eq:gaussian-absorption}
 \norm{g}_R^2\leq (C'_{L,K}/R)\norm{g}_R^2,\qquad R\geq1.
\end{equation}
For fixed $L,K$, choose $R>C'_{L,K}$ with $R\geq1$. Both sides involve the same finite norm. Absorption and positivity of $W_R$ give $g=0$.
\end{proof}

The same proof also measures how far an entire function in the ideal is from satisfying the Fischer equations. We record this consequence with its natural dual coefficient metric.

\begin{corollary}[Coercivity for the Fischer equations]\label{cor:gaussian-coercivity}
Put $r(g)=(p_j^\sharp(\partial)g)_{j=1}^t$ as a column and give it the dual metric $G_0^{-1}$. For fixed $L,K$, every entire $g$ locally in $L\Ocal$ with $\norm{g}_R<\infty$ satisfies, for all sufficiently large $R$,
\begin{equation}\label{eq:gaussian-coercivity}
 \norm{g}_R\leq 2C_{L,K}\left(\int_{\C^n}|r(g)|_{G_0^{-1}}^2 W_R\,d\gamma\right)^{1/2}.
\end{equation}
\end{corollary}
\begin{proof}
The term $\alpha=0$ in \eqref{eq:gaussian-ibp} pairs $h$ and $r(g)$ in dual norms. Its contribution after removing the cutoff is at most $\norm{h}_{0,R}\norm{r(g)}_{G_0^{-1},R}$, where the latter notation denotes the weighted norm in \eqref{eq:gaussian-coercivity}. This norm is finite: use \eqref{eq:gaussian-row-expansion} for $\alpha=0$ pointwise with arbitrary unit fiber vectors and then \eqref{eq:gaussian-centered-derivative}. Absorb the other terms as in \eqref{eq:gaussian-absorption}, choosing $C'_{L,K}/R\leq1/2$, and use \eqref{eq:gaussian-lift}. If $\norm{g}_R\ne0$, divide by that norm; otherwise the conclusion is immediate.
\end{proof}

\begin{example}\label{ex:gaussian-one-generator}
For the single affine generator $p=z-a$ on $\C$, the sampled metric \eqref{eq:sampled-metrics} is $G_0(z)=|z-a|^2+\rho^2/2$ if one uses the single generator for this elementary calculation. Identity \eqref{eq:gaussian-ibp} becomes
\[
 \int (z-a)h\overline g\,\psi\,d\gamma
 =\int h\big(\psi\,\overline{g'-\overline a g}
             +(\partial_{\overline z}\psi)\overline g\big)\,d\gamma.
\]
The metric controls the coefficient in the term containing the derivative of $\psi$, even at $z=a$. Equation \eqref{eq:gaussian-row-expansion} gives the corresponding control for a complete row in any dimension.
\end{example}

Theorem~\ref{thm:gaussian-uniqueness} also applies when $g$ is a compact-open limit of polynomials of $L$. On a privileged polycylinder the row image is closed by Lemma~\ref{lem:privileged-division}, so such a limit belongs to the analytic ideal. Conversely, local membership on $\C^n$ gives a global lift by Cartan's theorem B applied to the coherent relation sheaf \cite{GunningRossi}. Approximating its entire coefficients by Taylor polynomials gives compact-open approximation in $L$. Thus Theorem~\ref{thm:gaussian-uniqueness} recovers the polynomial-growth uniqueness assertion of Bruce and Dor-On \cite[Proposition~4.2]{BruceDorOn} from the division method of Ding, Fang and Tang \cite{DingFangTang}.

\section{Fourier uniqueness on the limiting domain}\label{sec:fourier}
We return to the boundary profile of Section~\ref{sec:profile-conditions}. The Gaussian uniqueness theorem is now available, but the profile lives on the limiting domain rather than on all of affine space. Imaginary translation in the normal variable preserves the depth of that domain. Fourier transformation in that variable allows us to use membership of a normal derivative, rather than membership of the function itself. At frequency zero this step is unavailable; the deep decay of the profile instead rules out that case. At a negative frequency the resulting entire function will have Gaussian decay, while at a positive frequency a dilation in the tangential variables will turn the limiting differential equations into Fischer equations.

\begin{proposition}[Uniqueness on the Siegel domain]\label{prop:fourier-uniqueness}
Suppose $n\geq1$, $J\subset\C[y_1,\ldots,y_n]$ is an ideal, and $f$ is holomorphic on $\Omega$. Assume the slab growth and deep decay \eqref{eq:deep-decay} of Lemma~\ref{lem:profile}, the local membership of $\partial_s^m f$ in $J\Ocal$ as in Proposition~\ref{prop:derivative-membership} for some integer $m\geq0$, and the differential equations $\mathcal D_a(p)f=0$ for every $p\in J$ with some integer $a=a(p)\geq\deg p$. Then $f(0,0)=0$.
\end{proposition}

\subsection{Zero frequency and deep decay}\label{sec:zero-frequency}
\begin{proof}[Proof of Proposition~\ref{prop:fourier-uniqueness}]
For $s=t+iv$ write $\widehat f(y,t,\tau)=\mathcal F_{v\to\tau}(f(y,t+iv))$, using the convention
\[
 \widehat h(\tau)=\int_\mathbb R e^{-iv\tau}h(v)\,dv,
 \qquad h(v)=\frac{1}{2\pi}\int_\mathbb R e^{iv\tau}\widehat h(\tau)\,d\tau
\]
on Schwartz functions and its distributional extension. The domain is $t<(1-|y|^2)/2$. For holomorphic functions, $\partial_s=\partial_{\Re s}=(1/i)\partial_v$ corresponds to multiplication by $\tau$. The slab growth makes the transforms tempered at fixed $y,t$, locally uniformly in the other variables. Derivatives have the same type of bounds by Cauchy's estimate on smaller neighborhoods, or in the distributional sense.

If the Fourier transform of $v\mapsto f(0,iv)$ is supported at zero, the structure theorem for a distribution supported at one point \cite[Chapter~II]{HormanderDistributions} makes this function a polynomial in $v$. By holomorphy $f(0,s)$ is a polynomial in $s$ throughout $\Re s<1/2$. The deep decay \eqref{eq:deep-decay} makes that polynomial identically zero, giving the desired conclusion. In particular the decay is used here on the central fiber, not as a uniform decay assertion on the whole domain.

Suppose henceforth that $f(0,0)\ne0$. There is then some $\tau_0\ne0$ in this Fourier support. We have not assumed its sign, nor that the distribution has an atom at $\tau_0$. We must first localize to small frequency intervals and extract a nonzero limit.

\subsection{Frequency localization and recentering}\label{sec:frequency-localization}
Choose smooth compactly supported cutoffs $\chi_j$ equal to one near $\tau_0$ with supports shrinking to $\{\tau_0\}$ in a fixed compact interval disjoint from zero. Define $g_j=\chi_j((1/i)\partial_v)f$ by convolution in the central variable. If $k_j$ is the inverse Fourier transform of $\chi_j$, this means
\[
 g_j(y,s)=\int_\mathbb R k_j(v')f(y,s-iv')\,dv'.
\]
On a relatively compact product neighborhood the integrals converge uniformly, since $k_j$ is Schwartz and $f$ grows polynomially on the fixed depth slab. A Cauchy estimate on a smaller neighborhood justifies differentiation under the integral and gives holomorphy. Each $g_j$ is nonzero on the line $y=0,\Re s=0$, for otherwise the cutoff times the transform on that line would vanish as a distribution, contrary to $\tau_0$ belonging to its support.

\smallskip\noindent\emph{Recovering membership away from zero frequency.}
Every $s$-slice of $g_j$ is locally in $J\Ocal$. Indeed, $g_j$ is also the convolution of $\partial_s^m f$ with the Schwartz kernel for $\chi_j(\tau)/\tau^m$. Fix $s$ and a small privileged $K$ inside its slice, with a slightly larger Stein neighborhood contained in the slice. Imaginary translation in $s$ does not change the depth condition on this neighborhood. The local membership of each shifted derivative supplies a holomorphic lift there by Cartan's theorem B \cite{GunningRossi}; its restriction to $K$ lies in the closed Banach row image of Lemma~\ref{lem:privileged-division}. The $B(K)$ norm of the derivative is polynomially bounded in the translation parameter by Cauchy's estimate, using a fixed smaller neighborhood independently of the translate. Integration against the Schwartz kernel therefore stays in that closed image. This proves slice membership. It is the division by $\tau^m$ that makes membership of the normal derivative sufficient.

The equations \eqref{eq:cleared-differential} pass through the central convolution. On the common frequency interval away from zero define $\partial_s^{-1}$ by a smooth multiplier equal to $1/\tau$ there. It is a two-sided inverse on functions with that support, commuting with the derivatives under consideration. Thus
\begin{equation}\label{eq:frequency-fischer}
 p^\sharp(\partial_y\partial_s^{-1})g_j=0,\qquad
 p^\sharp(Y)=\sum_\alpha\overline{p_\alpha}Y^\alpha,\qquad p\in J.
\end{equation}
Each $g_j$ has polynomial growth on the depth-one level with a single exponent independent of $j$, since convolution with a Schwartz kernel preserves the exponent of a polynomial bound. The constants may still depend on $j$.

\smallskip\noindent\emph{Recentering on a fixed depth level.}
As the frequency intervals shrink, their localized functions might become arbitrarily small on compact sets. To retain a nonzero limit, we choose a center and normalize using a weighted maximum on depth one. Parametrize this level by
\[
 (a,v)\longmapsto (a,-|a|^2/2+iv)=T_{a,v}(0,0)
\]
with the transformations \eqref{eq:depth-translations}, and put $\rho(a,v)=|a|+\sqrt{|v|}$. Choose a fixed integer $P$ sufficiently large that, for every $j$,
\[
 \frac{|g_j(T_{a,v}(0,0))|}{(1+\rho(a,v))^P}\longrightarrow0
 \qquad\text{as }\rho(a,v)\to\infty.
\]
The common growth exponent permits the same $P$ for all $j$. Let $(a_j,v_j)$ attain its strictly positive maximum and define
\[
 V_j=\frac{g_j\circ T_{a_j,v_j}}{g_j(T_{a_j,v_j}(0,0))},
 \qquad J_j=\{p(y+a_j):p\in J\}.
\]
Then $V_j(0,0)=1$ and, on depth one,
\begin{equation}\label{eq:frequency-recenter-bound}
 |V_j(T_{a,v}(0,0))|\leq C_P(1+\rho(a,v))^P.
\end{equation}
To see this, direct composition gives $T_{a,v}T_{b,w}=T_{a+b,v+w-\Im\langle b,a\rangle}$. The correction to the central parameter has modulus at most $|a||b|$. Thus $1+\rho$ at a product is at most a constant times $(1+\rho_1)(1+\rho_2)$; the weighted maximum gives \eqref{eq:frequency-recenter-bound} after division by the normalizing value.

The new normal argument depends on $y$, so we need joint membership before pullback. On a small product take a privileged $K$ and the fixed row-image projection as in Lemma~\ref{lem:privileged-division}. It annihilates every slice. The bounded inverse on the fixed row complement supplies coefficients holomorphic in $s$ with values in $B(K)$, hence jointly holomorphic on the interior, as in Corollary~\ref{cor:limit-membership}. Pullback of this row gives local membership of $V_j$ in the translated ideal $J_j\Ocal$. Also
\[
 \partial_{y_l}(g\circ T_{a,v})=
 ((\partial_{y_l}-\overline{a_l}\partial_s)g)\circ T_{a,v},
\]
so \eqref{eq:frequency-fischer} holds for $V_j$ and every polynomial in $J_j$. Central frequency support is unchanged under the transformations \eqref{eq:depth-translations}.

\smallskip\noindent\emph{Uniform bounds on depth slabs.}
The normalized bound so far is on one depth level. Compact frequency support propagates it to any fixed slab and allows passage of the spectrum to a local limit. At fixed $y$ set $\sigma=\Re s+|y|^2/2$. The Cauchy--Riemann equation in the Fourier variables reads $\partial_\sigma\widehat V_j=\tau\widehat V_j$. Their spectra lie in a common compact interval. Multiplication there by $e^{-\sigma\tau}$ gives a distribution independent of $\sigma$: one can insert a cutoff equal to one near the interval and test the differential equation against smooth test functions. Existence and differentiability of this distribution family on each interior interval in $\sigma$ follow from holomorphy and the slab bounds for each $j$.

It follows that the value at $\sigma$ is a convolution of the depth-one values at that $y$ with the inverse transform of $e^{\sigma\tau}\chi(\tau)$, where the fixed smooth compactly supported $\chi$ equals one near the common spectral interval. These kernels have uniformly bounded Schwartz seminorms when $\sigma=(1-\ell)/2$ varies over compact intervals. Using \eqref{eq:frequency-recenter-bound}, we obtain a common polynomial bound in $|y|+|\Im s|$ on each depth slab. The same argument with differentiated multipliers bounds central derivatives there. Montel's theorem gives, along a subsequence, $V_j\to V$ locally uniformly, with $V(0,0)=1$. At each fixed $y,\Re s$, local convergence and the common polynomial bound allow passage against Schwartz functions in $v$. Consequently the Fourier transform of $V$ on each such line is supported in $\{\tau_0\}$.

\subsection{The Gaussian contradiction at a nonzero frequency}\label{sec:frequency-contradiction}
We now pass the two algebraic conditions to a single limiting ideal. Take a further subsequence on which the projective closures of the translated ideals $J_j$ converge in their projective Hilbert scheme, and let $L$ be the affine ideal of the limit. This retains the scheme, not just its support. Every $s$-slice of $V$ is locally in $L\Ocal$. Indeed, apply Lemma~\ref{lem:polynomial-rows} to that family in dimension $n$ and use a privileged $K$ for the limit. The projections of Lemma~\ref{lem:privileged-division} converge in operator norm to the projection for $L$. On a slightly larger Stein polycylinder, the $V_j$ slice lifts through the corresponding row by Cartan's theorem B. On $K$ it is annihilated by the corresponding projection. Local uniform convergence gives membership for $V$. The fixed-complement argument of Corollary~\ref{cor:limit-membership} gives joint membership on smaller products.

For any $p\in L$, take coefficientwise approximants $p_j\in J_j$ of a common bounded degree $H$. From \eqref{eq:frequency-fischer}, clearing the inverse derivatives on the common interval gives $\mathcal D_H(p_j)V_j=0$. The original exponents in the cleared equations may depend on $j$. Invertibility of $\partial_s$ on the frequency interval is what allows the fixed $H$. Coefficientwise convergence and local convergence of the derivatives now give
\begin{equation}\label{eq:frequency-limit-equations}
 \mathcal D_H(p)V=0\qquad(p\in L,\ H=H(p)).
\end{equation}

A distribution supported at one frequency may have derivatives of a point mass as well as the point mass itself. Thus the limiting function need not be a single exponential in $s$. By the one-point support theorem and the common polynomial bound in $v$, for each fixed $y,\Re s$ the function $e^{-\tau_0 s}V(y,s)$ is polynomial in $v$ of uniformly bounded degree. Hence $\partial_s^{A+1}(e^{-\tau_0 s}V)=0$ on $\Omega$ for a fixed integer $A$. Each $s$-fiber is a connected half-plane, so $e^{-\tau_0 s}V$ is polynomial in $s$ there. Its coefficients are entire in $y$: locally they are determined by evaluations and derivatives at a common point in the fiber, and the coefficients agree on overlaps. Let $l$ be the highest index with a nonzero coefficient. Then
\[
 (\partial_s-\tau_0)^l V=e^{\tau_0 s}g(y)
\]
for a nonzero entire $g$. Because the row for $L$ is independent of $s$, this derivative still has local membership in $L\Ocal$ and it satisfies \eqref{eq:frequency-limit-equations}. Its values on depth one have a polynomial bound, by the compact-frequency convolution estimate above applied also with the multiplier $(\tau-\tau_0)^l$. Evaluating at $s=-|y|^2/2$ and applying \eqref{eq:frequency-limit-equations} to this pure exponential give, for some $C>0$ and $A'\geq0$,
\begin{equation}\label{eq:frequency-gaussian-bound}
 \begin{gathered}
 e^{-\tau_0 |y|^2/2}|g(y)|\leq C(1+|y|)^{A'},\
 g\in L\Ocal\ \text{locally everywhere},\qquad
 \sum_\alpha\overline{p_\alpha}\tau_0^{-|\alpha|}\partial_y^\alpha g=0
 \quad(p\in L).
 \end{gathered}
\end{equation}
The local membership of $g$ follows by restricting at a fixed nearby $s$ and removing the nonzero exponential. For the last equation one divides by the common nonzero factor $\tau_0^H e^{\tau_0 s}$.

There are two possible signs. If $\tau_0<0$, the first estimate in \eqref{eq:frequency-gaussian-bound} gives Gaussian decay at infinity, and Liouville's theorem forces $g=0$ since $n\geq1$. If $\tau_0>0$, set
\[
 Y=\sqrt{\tau_0}\,y,\qquad
 \widetilde g(Y)=g(Y/\sqrt{\tau_0}),\qquad
 \widetilde L=\{p(Y/\sqrt{\tau_0}):p\in L\}.
\]
This dilation transforms the equations into Fischer equations:
\[
 (p(\,\cdot\,/\sqrt{\tau_0}))^\sharp(\partial_Y)\widetilde g(Y)
 =\sum_\alpha\overline{p_\alpha}\tau_0^{-|\alpha|}
 (\partial_y^\alpha g)(Y/\sqrt{\tau_0})=0.
\]
It also gives local membership in $\widetilde L\Ocal$ and the bound
\[
 e^{-|Y|^2/2}|\widetilde g(Y)|\leq C_{\tau_0}(1+|Y|)^{A'}.
\]
For any $K>A'+n$, the radial integral $\int_1^\infty r^{2A'-2K+2n-1}\,dr$ converges. In particular
\[
 \norm{\widetilde g}_1^2=\int_{\C^n}|\widetilde g(Y)|^2
 (1+|Y|^2)^{-K}\,d\gamma(Y)<\infty.
\]
All the hypotheses of Theorem~\ref{thm:gaussian-uniqueness} are now satisfied, so $\widetilde g=0$ and hence $g=0$. Both signs contradict the choice of $l$. Together with the zero-frequency case this proves $f(0,0)=0$.
\end{proof}

\section{Scalar compactness}\label{sec:scalar-compactness}
\subsection{Vanishing away from the exceptional set}\label{sec:good-centers}
The uniqueness theorem rules out the normalized profile from Section~\ref{sec:profile-conditions}. It therefore rules out a noncompact corner for symbols supported away from the exceptional set $F$ of Theorem~\ref{thm:translation}. We then have to remove the support restriction and transport the conclusion to the original Hilbert space. We use the map $\Gamma$ of \eqref{eq:calkin-corner} throughout.

\begin{proof}[Proof of Proposition~\ref{prop:scalar-compactness}]
The trivial ideals and the case $d=1$ were handled in Section~\ref{sec:operator-reduction}. For the remaining cases, suppose $\Gamma(b)\ne0$ for a symbol compactly supported in $S\setminus F$. Theorem~\ref{thm:profile-conditions}, using Lemma~\ref{lem:profile} and Propositions~\ref{prop:derivative-membership} and \ref{prop:profile-equations}, gives a profile $f$ satisfying all the hypotheses of Proposition~\ref{prop:fourier-uniqueness} and normalized by $f(0,0)=1$. The uniqueness proposition gives $f(0,0)=0$, a contradiction. Hence $\Gamma$ vanishes on all such symbols. By uniform approximation it vanishes on every continuous function on $S$ that is zero on $F$: given such a function, cut it off near $F$ where its modulus is less than $\epsilon$, with uniform error at most $\epsilon$.

If $F$ is empty, we already have $\Gamma=0$. Otherwise restriction $C(S)\to C(F)$ is onto by continuous extension on compact metric spaces, and its quotient norm is the supremum norm on $F$. Thus $\Gamma$ factors continuously through $C(F)$. It suffices to show that the traces of holomorphic polynomials are dense in $C(F)$, since $\Gamma$ already annihilates those polynomials.

\subsection{Removing the exceptional set and returning to the original norm}\label{sec:remove-exceptional}
The remaining question is whether the exceptional set can support a measure that annihilates all holomorphic polynomials. Let $A(\mathbb B_d)$ be the algebra of continuous functions on the closed ball holomorphic in its interior. A compact set $E_0\subset S$ is a peak-interpolation set if every continuous function on $E_0$ extends through this algebra with modulus strictly less off $E_0$ than its supremum norm for nonzero data. In particular constant data one give a peak function. Rudin's peak-interpolation theorem \cite[Theorem~3.1, p.~273]{RudinPeak} gives this property for compact subsets of $C^1$ charts with complex-tangential real tangent spaces. Theorem~\ref{thm:translation} covers $F$ by countably many such compact pieces. We do not need $F$ itself to be a single peak-interpolation set.

Let $\mu_F$ be a finite complex measure on $F$ annihilating the traces of all holomorphic polynomials. It annihilates the ball algebra too: its members can be uniformly approximated by holomorphic polynomials using radial dilation and Taylor polynomials. For a compact horizontal chart piece $E_0$ in the cover, choose a peak function $a$ equal to one on $E_0$ and of modulus strictly less than one on its complement in the sphere. For any prescribed continuous data on $E_0$, let $b_0$ be their ball-algebra extension by the same interpolation theorem. Integrating $a^j b_0$ against $\mu_F$ gives zero for every $j$. Dominated convergence as $j\to\infty$ gives $\int_{E_0}b_0\,d\mu_F=0$. Since the continuous data are arbitrary, $\mu_F|_{E_0}=0$ as a measure. The restriction vanishes on all Borel subsets of $E_0$, so $|\mu_F|(E_0)=0$. Countable subadditivity of total variation and the covering property imply $\mu_F=0$.

The representation of continuous linear functionals by measures and Hahn--Banach now give density of the polynomial traces on $F$. The factorization of $\Gamma$ and the annihilation of holomorphic polynomials imply $\Gamma(b)=0$ for all $b\in C(S)$. By also applying this conclusion to conjugate symbols and taking adjoints, the Calkin projection $e$ commutes with $\pi(C(S))$, in particular with the classes of the Bergman coordinate multipliers.

Finally Lemma~\ref{lem:weighted-integral-model} identifies the original coordinate multipliers, after unitary transport, with the Bergman coordinate multipliers modulo compacts. The projection comparison in Section~\ref{sec:kernels} identifies $UP_EU^{-1}$ with $P$ modulo compacts. Thus $[P_E,Z_j]$ is compact in the original $\Hcal_d(\sigma)$ for every coordinate, for each indicated $\sigma\geq0$. This proves the scalar assertion.
\end{proof}

The scalar result includes the logarithmic kernel as well as the power kernels. To deduce the finite-multiplicity statement we must realize the vector norm exactly in one of these scalar spaces; mere comparison on each homogeneous degree would not suffice for arbitrary polynomial relations. Section~\ref{sec:vector-realization} carries out this realization and prepares the dimension-dependent estimate.

\section{Exact vector realization and support dimension}\label{sec:vector-realization}
The scalar compactness result applies in every finite dimension. We now use extra variables to encode vector-valued polynomial relations as scalar ones. There are two separate requirements. For essential normality we need to preserve the Hilbert norm of the vector module exactly. For the Schatten exponent we must also preserve the dimension of its algebraic quotient. We first address the norm.

\subsection{Auxiliary variables and the degree-one isometry}\label{sec:vector-isometry}
Fix $d,r\geq1$ and a polynomial submodule $M\subset R^r$, where $R=\C[z_1,\ldots,z_d]$. Adjoin $r$ auxiliary variables $w_1,\ldots,w_r$. For $f=(f_1,\ldots,f_r)\in R^r$ put
\begin{equation}\label{eq:auxiliary-ideal}
 \Lambda f=\sum_{j=1}^r w_j f_j(z),\qquad
 J_M=(\Lambda f:f\in M)+(w_1,\ldots,w_r)^2\subset R[w].
\end{equation}
This is the square-zero construction used by Ding, Fang and Tang \cite[Section~9.2]{DingFangTang}; for the auxiliary-variable approach, see also Shalit \cite[Section~5]{ShalitStable}. The relations are homogeneous in $w$ alone, with no restriction on their degrees in $z$. A polynomial multiplying a generator $\Lambda f$ contributes to auxiliary degree one only through its coefficient of auxiliary degree zero. The generators in $(w_1,\ldots,w_r)^2$ contribute nothing there. Hence the polynomial part of $J_M$ of auxiliary degree one is exactly $\Lambda M$.

Modulo $(w_1,\ldots,w_r)^2$, a polynomial has the unique form $a+\Lambda f$ with $a\in R$ and $f\in R^r$. Thus, writing $B_M=R^r/M$, we have the algebra description
\begin{equation}\label{eq:square-zero-qualitative}
 R[w]/J_M\simeq R\oplus B_M,\qquad
 (a,[f])(b,[g])=(ab,a[g]+b[f]).
\end{equation}
The product of two elements from the second summand is zero. This description keeps the vector relations in the linear auxiliary sector without separating their different degrees in the original variables.

In a scalar space on $\mathbb B_{d+r}$ let $\mathcal L_1$ be the closed span of monomials of auxiliary degree one. A norm comparison with an unbounded factor depending on the original total degree would not in general identify the closures of ungraded polynomial submodules. Instead, we choose the scalar kernel so that its norm on $\mathcal L_1$ agrees exactly, up to a single constant, with the vector norm.

\begin{lemma}[Exact realization]\label{lem:vector-isometry}
For $\sigma=1$ use the scalar space $\Hcal_{d+r}(0)$ and put $c=1$. For $\sigma>1$ use the scalar space $\Hcal_{d+r}(\sigma-1)$ and put $c=\sqrt{\sigma-1}$. Denote this scalar ambient space by $\Hcal_{\mathrm{sc}}$ and set $H=\Hcal_d(\sigma)\otimes\C^r$. Then $f\mapsto c\Lambda f$ extends to a unitary
\[
 U_1:H\longrightarrow\mathcal L_1\subset\Hcal_{\mathrm{sc}}.
\]
It intertwines multiplication by each original coordinate $z_i$ and carries $\overline M^H$ onto $\overline{J_M}^{\Hcal_{\mathrm{sc}}}\cap\mathcal L_1$. The sector $\mathcal L_1$ reduces the projection onto $\overline{J_M}^{\Hcal_{\mathrm{sc}}}$ and each original coordinate multiplier.
\end{lemma}

\begin{proof}
Let $\alpha$ be a multiindex in the original variables, $m=|\alpha|$, and let $e_j$ denote the $j$th standard basis vector of $\C^r$. The monomials $z^\alpha w_j$ are mutually orthogonal for distinct pairs $(\alpha,j)$. Since their total degree in the scalar variables is $m+1$, the logarithmic norm in \eqref{eq:monomial-norms} gives
\begin{equation}\label{eq:linear-sector-log-norm}
 \norm{z^\alpha w_j}_{\Hcal_{d+r}(0)}^2
 =\frac{\alpha!}{m!}
 =\norm{z^\alpha e_j}_{H_d^2\otimes\C^r}^2.
\end{equation}
For $\sigma>1$ the same formula for the power kernel gives
\begin{equation}\label{eq:linear-sector-power-norm}
 \norm{z^\alpha w_j}_{\Hcal_{d+r}(\sigma-1)}^2
 =\frac{\alpha!}{(\sigma-1)_{m+1}}
 =\frac{1}{\sigma-1}\frac{\alpha!}{(\sigma)_m}.
\end{equation}
Both equalities hold also at $m=0$. Thus $c\Lambda$ is isometric on vector polynomials for the indicated choices of $c$. Density and the definition of $\mathcal L_1$ give the unitary onto that sector. Since $\Lambda(z_i f)=z_i\Lambda f$ on polynomials and all these multipliers are bounded, the identity holds on the Hilbert spaces. In kernel terms, the derivative of $1+\log(1/(1-t))$ is $(1-t)^{-1}$, which explains the logarithmic kernel in the Drury--Arveson case.

We must also check that the polynomial description survives Hilbert-space closure. The auxiliary rotations
\[
 (\mathcal U_\theta a)(z,w)=a(z,e^{i\theta}w),\qquad\theta\in\mathbb R,
\]
form a strongly continuous unitary group on $\Hcal_{\mathrm{sc}}$, by the monomial norms and density of polynomials. They preserve $J_M$ and its closure in both directions. The orthogonal projection onto that closure therefore commutes with $\mathcal U_\theta$ and with the orthogonal projection onto $\mathcal L_1$, given by the strong integral
\[
 \mathcal P_1 a=\frac{1}{2\pi}\int_0^{2\pi} e^{-i\theta}\mathcal U_\theta a\,d\theta.
\]
On polynomials $\mathcal P_1$ extracts the auxiliary degree-one part. If $a$ belongs to $\overline{J_M}^{\Hcal_{\mathrm{sc}}}\cap\mathcal L_1$, choose $a_\ell\in J_M$ converging to $a$ in $\Hcal_{\mathrm{sc}}$. Then $\mathcal P_1a_\ell\in\Lambda M$ and $\mathcal P_1a_\ell\to a$. The reverse inclusion is immediate, so
\begin{equation}\label{eq:linear-sector-closure}
 \overline{J_M}^{\Hcal_{\mathrm{sc}}}\cap\mathcal L_1
 =\overline{\Lambda M}^{\Hcal_{\mathrm{sc}}}=U_1(\overline M^H).
\end{equation}
Here the factor $c$ has no effect on the closed linear subspace. The original coordinate multipliers commute with the auxiliary rotations, as do their adjoints. Thus they also commute with $\mathcal P_1$, which proves the remaining reducing-sector assertion.
\end{proof}

\subsection{Completion of Theorem 1.1}\label{sec:qualitative-completion}
The unitary in Lemma~\ref{lem:vector-isometry} identifies both the vector norm and the relevant orthogonal projection. We can therefore apply scalar compactness directly to the auxiliary degree-one subspace.

\begin{proof}[Proof of Theorem~\ref{thm:essential-normality}]
Let $H=\Hcal_d(\sigma)\otimes\C^r$ for $\sigma\geq1$ and let $E=\overline M^H$, $Q=E^\perp$, as in Subsection~\ref{sec:corners}. In the scalar space $\Hcal_{\mathrm{sc}}$ of Lemma~\ref{lem:vector-isometry} write $F_J=\overline{J_M}^{\Hcal_{\mathrm{sc}}}$ and let $\widetilde Z_i$ be multiplication by the original coordinate $z_i$. Since $\mathcal L_1$ reduces $P_{F_J}$ and $\widetilde Z_i$, the lemma gives
\[
 U_1P_EU_1^{-1}=P_{F_J}|_{\mathcal L_1},\qquad
 U_1Z_iU_1^{-1}=\widetilde Z_i|_{\mathcal L_1}.
\]
Apply Proposition~\ref{prop:scalar-compactness} in dimension $d+r$ to $J_M$ in $\Hcal_{\mathrm{sc}}$. The required scalar kernel parameter is nonnegative in both cases. Its conclusion $[P_{F_J},\widetilde Z_i]\in\Kcal(\Hcal_{\mathrm{sc}})$ passes to the reducing subspace $\mathcal L_1$. Conjugating the restriction by $U_1$ yields $[P_E,Z_i]\in\Kcal(H)$ for every $i$.

Consequently each $T_j=P_EZ_j|_Q$ is compact. The ambient coordinate commutators are compact by Subsection~\ref{sec:calkin}, including after tensoring with the identity on the finite-dimensional coefficient space. The identities \eqref{eq:quotient-compression} and \eqref{eq:restriction-compression} therefore show that all $[S_i^*,S_j]$ and $[V_i^*,V_j]$ are compact. This argument takes place in the original invariant submodule and quotient. It uses no invariance of the transported subspace from Section~\ref{sec:operator-reduction}.

For the Drury--Arveson space take $\sigma=1$. For the weighted Bergman space $A^2_\beta(\mathbb B_d)$ with $\beta>-1$, use the probability normalization of Subsection~\ref{sec:kernels} and $\sigma=d+1+\beta>1$. Multiplying the ambient integral norm by a positive scalar leaves these projections and commutators unchanged. This proves the qualitative assertion in both cases, and more generally for $\Hcal_d(\sigma)\otimes\C^r$ whenever $\sigma\geq1$. Finite coefficient multiplicity ensures both that $d+r$ is finite in the scalar theorem and that tensoring a compact ambient commutator with the coefficient identity preserves compactness.
\end{proof}

\subsection{Preserving the support of the scalar extension}\label{sec:support}
The ideal $J_M$ suffices for compactness, but its scalar quotient in \eqref{eq:square-zero-qualitative} has a full copy of $R$ in auxiliary degree zero. Its support therefore has dimension $d$, regardless of the dimension of $B_M$. A scalar estimate depending on this dimension would not in general give the desired exponent for the vector quotient. We now modify the degree-zero algebra, keeping the degree-one relations and their norm unchanged.

With $R$ and $B_M$ as above, let
\[
 A=\Ann_R B_M=\{a\in R:aR^r\subset M\}.
\]
For $B_M\ne0$ its algebraic support is $V(A)$ and we put $\kappa=\dim R/A$. Indeed, a prime ideal not containing $A$ has zero localization of $B_M$, since an element of $A$ becomes invertible there. Conversely, if the localization is zero, each of finitely many generators of $B_M$ is killed by some element outside that prime; the product of those elements annihilates $B_M$ and lies outside the prime. This proves the support identity.

Define the scalar ideal
\begin{equation}\label{eq:support-ideal}
 K_M=AR[w]+(\Lambda m:m\in M)+(w_1,\ldots,w_r)^2=AR[w]+J_M.
\end{equation}
The actual annihilator is essential to this construction: $A$ acts as zero on $B_M$, whereas an element of $\sqrt A$ need only act nilpotently. Replacing $A$ by $\sqrt A$ could therefore introduce extra degree-one relations.

\begin{lemma}[Support-preserving realization]\label{lem:support-preserving}
There is an algebra isomorphism
\begin{equation}\label{eq:support-algebra}
 R[w]/K_M\simeq (R/A)\oplus B_M,\qquad
 (a,f)(b,g)=(ab,ag+bf),
\end{equation}
where the first entries are classes in $R/A$ acting on $B_M$. In particular
\[
 \sqrt{K_M}=(\sqrt A,w_1,\ldots,w_r),
\]
and the support has dimension $\kappa$ when $B_M\ne0$. In auxiliary degree one, $K_M$ is exactly $\Lambda M$.

For the filtration by total degree less than $L$, let $h_X(L)$ denote the dimension of the induced filtered piece of the indicated quotient module, using the standard degree-zero generators for $B_M$. Then
\begin{equation}\label{eq:support-filtered-dimension}
 h_{R[w]/K_M}(L)=h_{R/A}(L)+h_{B_M}(L-1),\qquad L\geq1.
\end{equation}
Here $h_{B_M}(0)=0$ and $h_{B_M}(n)\leq r h_{R/A}(n)$.
\end{lemma}

\begin{proof}
Modulo $(w_1,\ldots,w_r)^2$ write a polynomial uniquely as $f_0+\sum_i w_i f_i$. Its image on the right of \eqref{eq:support-algebra} is
\[
 (f_0\bmod A,\,(f_1,\ldots,f_r)\bmod M).
\]
This is an onto algebra map because $A$ acts as zero on $B_M$ and multiplication of two linear auxiliary terms is zero in the quotient. Its kernel is exactly \eqref{eq:support-ideal}: in the normal form the constant term must belong to $A$ and the coefficient vector must belong to $M$. In particular the degree-one terms supplied by $AR[w]$ already belong to $\Lambda M$, since $AR^r\subset M$. The summand $0\oplus B_M$ squares to zero. Taking the radical, or equivalently passing to the reduced algebra, gives the asserted radical and dimension.

For a representative of total degree less than $L$, the same normal form has $\deg f_0<L$ and $\deg f_i<L-1$. Conversely any such pair of filtered classes has a representative of this form. The two summands in \eqref{eq:support-algebra} are independent, so their dimensions add as in \eqref{eq:support-filtered-dimension}. The componentwise quotient map $(R/A)^r\to B_M$ is onto on the filtered pieces by their definition; this gives $h_{B_M}(n)\leq r h_{R/A}(n)$.
\end{proof}

We record how this algebraic refinement interacts with the exact Hilbert norm. The ideal $K_M$ is again homogeneous in the auxiliary degree. With $F_K=\overline{K_M}^{\Hcal_{\mathrm{sc}}}$ in the same scalar space as before, the auxiliary rotations preserve $F_K$, and $\mathcal P_1K_M=\Lambda M$ by Lemma~\ref{lem:support-preserving}. The closure argument in Lemma~\ref{lem:vector-isometry} gives
\[
 U_1 E=F_K\cap\mathcal L_1,\qquad U_1 Q=F_K^\perp\cap\mathcal L_1.
\]
The second equality uses the fact that $\mathcal L_1$ reduces $P_{F_K}$. In particular, the original corner $T_i:Q\to E$ is unitarily equivalent, via $U_1$ on its domain and range, to
\begin{equation}\label{eq:support-corner-transfer}
 \left.P_{F_K}\widetilde Z_i\right|_{F_K^\perp\cap\mathcal L_1}
 :F_K^\perp\cap\mathcal L_1\longrightarrow F_K\cap\mathcal L_1.
\end{equation}
Thus the scalar corner for $K_M$ can be restricted to the auxiliary degree-one sector without any degree-dependent norm loss. When $B_M=0$, $M=R^r$ and the vector quotient is zero; the corresponding support dimension need not be defined. For the nonzero algebraic quotient, the scalar ideal now has the same support dimension $\kappa$ as $B_M$. This is why the count in the next section can use $\kappa$ rather than $d$. The isometry and the support calculation are complete; the rate of decay of singular values is the remaining analytic question.

\section{The general Schatten estimate}\label{sec:quantitative}
The preceding sections prove that the coordinate corners are compact. Compactness tells us that their singular values tend to zero, but it gives no rate of decay. We now ask how many singular values can be at least $t$, for small $t>0$.

The proof uses the scalar compactness result of Section~\ref{sec:scalar-compactness} and returns to the boundary profile argument of Sections~\ref{sec:rescaled-ideals}--\ref{sec:fourier}. If a spectral band has too large a dimension, the filtered Hilbert function allows us to choose vectors in that band for which the required low-degree terms vanish. The change to a weighted Bergman norm must now preserve the singular-value estimate, not just compactness. We also construct a holomorphic approximation to $\overline{z_j}$ so that the centers retained by sampling cannot have a large normal-translation field. Weighted estimates then allow us to obtain a common limiting profile and apply the same uniqueness argument as before.

The contact covering and the required bounds for holomorphic approximation are proved in Appendix~\ref{app:uniform-approximation}. The other estimates needed for the count are given in this section. We begin with the scalar spaces because the exact vector realization of Section~\ref{sec:vector-realization} uses both the logarithmic kernel and the power kernels.

\subsection{From a corner count to commutators}\label{sec:count-preparation}
Write $b$ for the number of scalar variables, $N$ for total degree, and $\Hcal_b(\alpha)$ for the spaces defined in Section~\ref{sec:operator-reduction}, including $\alpha=0$. For a compact operator $T$ write
$n_T(t)=\#\{j:s_j(T)\geq t\}$ for $t>0$.

\begin{proposition}\label{prop:scalar-count}
Let $J\subset\C[z_1,\ldots,z_b]$ be a proper ideal of support dimension $\kappa>0$, $\alpha\geq0$, and $E_J=\overline{J}^{\Hcal_b(\alpha)}$. For every real $a>2$ and each coordinate, the corner $T_j=P_{E_J}Z_j|_{E_J^\perp}$ satisfies
\[
 n_{T_j}(t)\leq C_{J,\alpha,a}\,t^{-a\kappa}\qquad(0<t<1).
\]
The same assertion holds on every fixed ball after rescaling. For $\kappa=0$ the corners have finite rank.
\end{proposition}

For $p>\kappa>0$, choose $2<a<2p/\kappa$. The counting estimate gives $T_j\in\Scal_{2p}$ by integration. The exact, support-preserving realization in Section~\ref{sec:vector-realization} will transfer this bound to the vector corners, and the compression identities then give the asserted quotient commutators in $\Scal_p$. The strict inequality $a>2$ is essential to this argument; the estimate does not give the general weak endpoint.

For a compact operator $A$, the weak Schatten class $\Scal_{q,\infty}$, $q>0$, consists of the operators satisfying $\sup_{n\ge1}n^{1/q}s_n(A)<\infty$. It is contained in every $\Scal_p$ with $p>q$. We will use the singular-value inequalities
\[
 s_{l+m-1}(A+B)\le s_l(A)+s_m(B),\qquad
 s_{l+m-1}(AB)\le s_l(A)s_m(B).
\]
For the product, intersect a subspace of codimension $m-1$ on which $B$ has norm at most $s_m(B)$ with the inverse image under $B$ of a subspace of codimension $l-1$ on which $A$ has norm at most $s_l(A)$. The sum estimate follows by intersecting the corresponding two subspaces in the common domain. In particular, weak Schatten classes are closed under finite sums and bounded left and right multiplication, and the product of two members of $\Scal_{2q,\infty}$ belongs to $\Scal_{q,\infty}$.

\begin{lemma}[Filtered ranks and compressed ambient commutators]\label{lem:filtered-ambient}
For a scalar proper ideal $J\subset R_b=\C[z_1,\ldots,z_b]$ of support dimension $\kappa$, its filtered quotient satisfies
\begin{equation}\label{eq:filtered-Hilbert}
 h_{R_b/J}(L)=\dim F_{<L}R_b/(J\cap F_{<L}R_b)=O((1+L)^\kappa),
\end{equation}
where $F_{<L}$ denotes polynomials of total degree less than $L$. The same bound holds for $h_{B_M}(L)$ with $\kappa=\dim R/\Ann B_M$ for a nonzero finite-coefficient quotient as in Section~9.
In the original scalar or vector power-kernel space $\Hcal_d(\sigma)\otimes\C^r$, $\sigma\ge1$, with $E,Q$ as in Subsection~\ref{sec:corners}, if the nonzero algebraic quotient has dimension $\kappa>0$, then
\begin{equation}\label{eq:compressed-ambient}
 P_Q[Z_i^*,Z_j]|_Q\in\Scal_{\kappa,\infty}.
\end{equation}
For $\kappa=0$ the Hilbert quotient is finite dimensional. The ambient commutators belong to $\Scal_{d,\infty}$.
\end{lemma}
\begin{proof}
Homogenization to degree $L-1$ identifies the scalar filtered quotient in \eqref{eq:filtered-Hilbert} with that degree of the homogeneous coordinate ring of the scheme-theoretic projective closure. The inverse is evaluation at $Z_0=1$. The homogeneous ideal consists precisely of the homogeneous polynomials whose dehomogenizations belong to $J$. The projective closure has dimension $\kappa$, so its Hilbert polynomial has degree $\kappa$ \cite[Ch.~I, Section~7]{HartshorneAG}. This gives the bound. For a vector module, Lemma~\ref{lem:support-preserving} gives $h_{B_M}(L)\le r h_{R/A}(L)$ for the actual annihilator $A=\Ann B_M$, and the same scalar Hilbert bound applies to $R/A$.

Let $C_L$ be the orthogonal Taylor truncation to degrees less than $L$ in the relevant space. The adjoint of $C_L|_Q$ is the projection $P_Q$ restricted to polynomials of degree less than $L$. Its kernel contains the polynomial submodule in these degrees. Hence
\begin{equation}\label{eq:quotient-head-rank}
 \operatorname{rank}(C_L|_Q)\le h_{B_M}(L)=O((1+L)^\kappa)
\end{equation}
(with the scalar quotient interpreted in the same way). This does not require a graded quotient. In the zero-dimensional case the polynomial quotient has finite dimension, and the image of all polynomials is dense in $Q$, so $Q$ is finite dimensional.

The power-kernel monomial norms in \eqref{eq:monomial-norms} give, on degree $n\ge1$,
\[
 Z_i^*=\frac{1}{n+\sigma-1}\partial_i,
 \qquad [Z_i^*,Z_j]_n=\frac{\delta_{ij}\mathbf1-Z_jZ_i^*}{n+\sigma}.
\]
These formulas hold componentwise. The commutator preserves degree, and its norm on degrees at least $L$ is $O((1+L)^{-1})$ by the uniform shift bounds. Approximating its compression to $Q$ by its action on the orthogonal complement of $\ker(C_L|_Q)$ costs rank at most \eqref{eq:quotient-head-rank}, with error $O((1+L)^{-1})$. For $\kappa>0$, taking dyadic $L$ gives \eqref{eq:compressed-ambient}. The same argument in the ambient space uses the degree-$<L$ dimension $O(r(1+L)^d)$ and proves the last assertion.
\end{proof}

\begin{proposition}[Compression estimate in the scalar Drury--Arveson space]\label{prop:scalar-endpoint-compression}
For a proper ideal $I\subset R_d$ with $\kappa=\dim_{\C}V(I)>0$, in $H_d^2$ put $E=\overline I$ and $Q=E^\perp$. Then $P_Q[Z_i^*,Z_j]|_Q\in\Scal_{\kappa,\infty}$ for all $i,j$. All the quotient commutators belong to $\Scal_{\kappa,\infty}$ if and only if each $T_j=P_EZ_j|_Q$ belongs to $\Scal_{2\kappa,\infty}$. For $\kappa=0$ the quotient is finite dimensional.
\end{proposition}
\begin{proof}
The ambient assertion and the zero-dimensional case follow from Lemma~\ref{lem:filtered-ambient} with $r=1$, $\sigma=1$. The product estimate and \eqref{eq:quotient-compression} give the forward deduction from the corner bounds. Conversely, take $i=j$ in that identity and use $s_n(T_j^*T_j)=s_n(T_j)^2$. The claimed equivalence follows.
\end{proof}

For the strict range the main issue is thus the corner count, not the compressed ambient term. The next four subsections prove Proposition~\ref{prop:scalar-count}. All constants in this argument may depend on the fixed ideal and the fixed exponents. They are independent of the small threshold and the selected vectors and centers.

\subsection{Quantitative change of norm}\label{sec:quantitative-norm}
The filtered dimension estimate will also control the errors in the change of norm. We show that these errors have sufficiently fast singular-value decay before estimating the new corner.

Let $J\subset R_b$ be proper and have support dimension $\kappa>0$. The zero ideal has zero corner, and in dimension $b=1$ every nonzero proper ideal has finite codimension. We can therefore take $b\ge2$ and $J\ne0$. Let $E=E_J$ in $\Hcal_b(\alpha)$, $\alpha\ge0$. Choose the integer $k$ of Subsection~\ref{sec:kernels} with $\sigma=\alpha$ and $d=b$, increasing it if necessary so that
\[
 \lambda=\alpha+2k,\qquad \beta=\lambda-b-1>2.
\]
The proof of Lemma~\ref{lem:weighted-integral-model} applies to every such $k$. Set $B=\Hcal_b(\lambda)=A^2_\beta(\mathbb B_b)$, $D=(1+N)^k$, $M=DE$, $Q=B\ominus M$, and $T=P_M M_{z_j}|_Q$. Here $M,Q$ are in the integral model, not in the original space. Norms in the next subsections are in $B$ or $L^2(d\mu)$, where $d\mu=c_{b,\beta}\delta^\beta dV$ is the probability measure of Section~2 and $\delta(z)=1-|z|^2$.

Scalar compactness and the compact comparison in Section~2 ensure that $T$ is compact; no invariance of $M$ under the ordinary shifts is assumed.
Let $C_L$ denote orthogonal Taylor truncation to degree less than $L$ in $B$. The adjoint of $C_L|_Q$ is $P_Q$ restricted to those polynomials. Its kernel contains $D(J\cap F_{<L})$, which has the same dimension as $J\cap F_{<L}$. Therefore
\[
 \operatorname{rank}(C_L|_Q)=O_J((1+L)^\kappa).
\]
Suppose an operator $R$ acts degreewise, with a fixed degree shift of zero or one, with mutually orthogonal output degrees and degree-$n$ norm $O((1+n)^{-1})$. On $\ker(C_L|_Q)$ its norm is $O(L^{-1})$. The preceding rank estimate, applied to the finite-rank approximation on the orthogonal complement of $\ker(C_L|_Q)$, gives
\[
 R|_Q\in\Scal_{\kappa,\infty}.
\]

Let $U:\Hcal_b(\alpha)\to B$ be the monomial unitary of Lemma~\ref{lem:weighted-integral-model}. Its degree multipliers satisfy
\[
 (1+n)^k/u_n=c+O((1+n)^{-1}),\qquad
 u_{n+1}/u_n=1+O((1+n)^{-1}),
\]
also for $\alpha=0$. Put $A=c^{-1}DU^{-1}$. It is positive, bounded and invertible. The first degree estimate bounds $A-I$ on each degree by a constant times the inverse of one plus that degree. Since $M=AUE$ and $A$ is self-adjoint,
\[
 AQ=UE^\perp.
\]
Indeed $x\perp AUE$ is equivalent to $Ax\perp UE$. If $\iota:Q\to B$ is the inclusion and $W=A\iota$, then $W-\iota\in\Scal_{\kappa,\infty}$. The projection formula
\[
 P_{UE^\perp}=W(W^*W)^{-1}W^*
\]
shows that $P_{UE^\perp}-P_Q$ belongs to the same weak Schatten class: $W^*W-\mathbf1$ is in that class, so $(W^*W)^{-1}-\mathbf1=-(W^*W)^{-1}(W^*W-\mathbf1)$ is as well. Subtract $P_Q=\iota\iota^*$ in the displayed formula. The degree-ratio estimate also gives
\[
 (UZ_jU^{-1}-M_{z_j})\iota\in\Scal_{\kappa,\infty}.
\]
Insert these differences in the two corner products. In the shift-error term replace $P_{UE^\perp}$ by $P_Q$ plus its weak Schatten difference. This gives the global-operator identity
\begin{equation}
 U(P_E Z_jP_{E^\perp})U^{-1}-P_M M_{z_j}P_Q
       \in\Scal_{\kappa,\infty}.
 \label{eq:quantitative-transfer}
\end{equation}
Every rank estimate here concerns the quotient; none is required on the ideal space. By the singular-value sum inequality, it will suffice to bound the count in the integral model.

\subsection{Uniform approximation and weighted Schur estimates}\label{sec:approximation}
We may restrict to rational $a>2$ arbitrarily close to two. The ideal rescaling now uses the wider normal scale $\delta^{1-\tau}$, with $\tau>0$ chosen depending on $a$. We will select centers at depth of order at most $t^a$. The following choices make the error terms smaller than the threshold $t$.
Choose rational $\tau,\nu,u$ and fix $\theta$ so that
\begin{equation}\label{eq:quantitative-parameters}
 0<\tau<\tfrac12,\quad \nu>0,\quad
 1<u<a(\tfrac12-\tau)-\nu,\qquad
 0<\theta<\tfrac{a-2}{2}.
\end{equation}
Put
\begin{equation}\label{eq:quantitative-scales}
 L=\lceil t^{-a}\rceil,\qquad H=t^{a/2},\qquad
 \eta=t^{-\nu}H^{1-2\tau},\qquad \epsilon=t^u.
\end{equation}
For example, writing $e=a-2$, take $\tau=e/(8a)$, $\nu=e/16$, $u=1+e/8$, and $\theta=e/8$. Then $\eta=t^{1+5e/16}$ and $L\epsilon^2\asymp t^{-3e/4}$. In general \eqref{eq:quantitative-parameters} ensures $H,\eta,\epsilon=o(t)$, $H/\eta=t^{a\tau+\nu}\to0$, and $L\epsilon^2\to\infty$. No optimization of these choices is needed.

The frame patches are fixed before varying $t$; one can choose smooth semialgebraic frames on smaller patches by Gram--Schmidt applied to a fixed set of vectors and the radial unit vector. The purpose of the approximation is to exclude centers at which the normal-translation field is still too large, while controlling the multiplier error in the integral model. All four estimates below must hold for the same holomorphic function.
\begin{proposition}[Uniform exceptional-center approximation]\label{prop:uniform-approximation}
Assume $b\ge2$. Fix $C_0>0$ and the parameters above. Let $X$ be the scheme-theoretic projective closure of $J$. On each of a fixed finite family of smooth semialgebraic unitary-frame patches, at $x=re\in\mathbb B_b$ put $\delta=1-r^2$, use tangential scale $\sqrt\delta$ and normal scale $\delta^{1-\tau}$, and denote the resulting projective Hilbert point by $\Theta_x$. Let $V$ be the fundamental field of complex translation in the last affine coordinate, with its norm measured in a fixed equivariant projective embedding.

For each coordinate $j$ and all sufficiently small $t>0$, there is $G_t$ holomorphic on a neighborhood of $\overline{\mathbb B_b}$ such that
\begin{align}
\|G_t\|_\infty&\le C,\label{eq:exceptional-Gbound}\\
|G_t(z)-G_t(w)|&\le C|1-\langle z,w\rangle|^{1/2},\label{eq:exceptional-Gmodulus}\\
\|N^\ell G_t\|_\infty&\le C_\ell\epsilon^{1-2\ell},\qquad 1\le\ell\le k,\label{eq:exceptional-Gderivative}\\
\sup_{\substack{\delta(x)\le C_0/L\\\|V(\Theta_x)\|\ge t^\nu}}
|\overline{x_j}-G_t(x)|&\le C(H+\eta+\epsilon)=o(t).\label{eq:exceptional-Gexceptional}
\end{align}
All constants are uniform in $t$ and in the centers under the supremum. They may depend on $J,b,a,\tau,\nu,u,k,C_0$, the fixed frame patches, and fixed geometric tolerances. The supremum is taken over all bad centers in all the chosen patches (a center can appear in more than one patch). The other bounds hold on the closed unit ball. If the exceptional set is empty, take $G_t=0$.
\end{proposition}

Appendix~\ref{app:uniform-approximation} proves Proposition~\ref{prop:uniform-approximation}. The horizontal covering locates the centers, and the integral construction gives one holomorphic function for the whole cover. The last bound excludes the centers with a large translation field. The derivative and modulus bounds will control the multiplier and Hankel errors, respectively. The collar constant $C_0$ will be chosen from a radial estimate independent of the approximant before $G_t$ is chosen.

We will also need two weighted kernel bounds to control the Hankel terms created by moving the spectral vectors to a boundary chart. We prove them here.
\begin{lemma}[Weighted ball integral]
\label{lem:weighted-ball-integral}
For $b\ge1$, $q>-1$ and $c>0$,
\[
 \int_{\mathbb B_b}
 \frac{(1-|w|^2)^q}{|1-\langle z,w\rangle|^{b+1+q+c}}\,dV(w)
 \le C_{b,q,c}(1-|z|^2)^{-c}.
\]
\end{lemma}
\begin{proof}
Rotate $z=re_1$ and set $E=b+1+q+c>0$. Expand the two conjugate factors of $|1-r\overline{w_1}|^{-E}$. Angular orthogonality eliminates unequal powers, and the beta integral gives
\[
 \int_{\mathbb B_b}|w_1|^{2n}(1-|w|^2)^q\,dV(w)
 =\frac{\pi^b\Gamma(n+1)\Gamma(q+1)}{\Gamma(n+b+q+1)}.
\]
Hence the integral in the statement is
\[
 \frac{\pi^b\Gamma(q+1)}{\Gamma(E/2)^2}
 \sum_{n=0}^\infty
 \frac{\Gamma(n+E/2)^2}{\Gamma(n+1)\Gamma(n+b+q+1)}r^{2n}.
\]
The coefficient is bounded by $C(n+1)^{c-1}$, by the elementary gamma-ratio asymptotic (enlarging the constant for finitely many small $n$). Finally
\[
 \sum_{n=0}^\infty(n+1)^{c-1}r^{2n}
 \le C_c(1-r^2)^{-c},
\]
as follows by comparison with the integral of $x^{c-1}e^{-(1-r^2)x}$. This proves the estimate.
\end{proof}

\begin{lemma}[Weighted Schur mapping property]
\label{lem:weighted-schur}
Let $h>0$, $\beta>h-1$, $\delta(z)=1-|z|^2$, and
$d\mu_\beta=c_\beta\delta^\beta dV$ on $\mathbb B_b$. Set $\lambda=b+1+\beta$. The positive kernel
\[
 K_h(z,w)=|1-\langle z,w\rangle|^{-\lambda+h/2}
\]
defines a bounded operator
\[
 L^2(\delta^h\,d\mu_\beta)\longrightarrow L^2(d\mu_\beta),
 \qquad f\longmapsto\int K_h(\cdot,w)f(w)\,d\mu_\beta(w).
\]
\end{lemma}
\begin{proof}
Put $g=\delta^{h/2}f$. On $L^2(d\mu_\beta)$ the transformed kernel is
$\widetilde K_h(z,w)=K_h(z,w)\delta(w)^{-h/2}$. Choose
\[
 \frac h2<v<\beta+1-\frac h2,
 \qquad \omega(z)=\delta(z)^{-v}.
\]
This interval is nonempty precisely under the stated restriction $\beta>h-1$. In the first Schur integral, Lemma~\ref{lem:weighted-ball-integral} applies with
\[
 q=\beta-h/2-v>-1,\qquad c=v>0,
\]
and gives
\[
 \int\widetilde K_h(z,w)\omega(w)\,d\mu_\beta(w)
 \le C\delta(z)^{-v}=C\omega(z).
\]
For the second integral, first apply the lemma with
\[
 q=\beta-v>-1,\qquad c=v-h/2>0.
\]
The outside factor $\delta(w)^{-h/2}$ then gives
\begin{align*}
 \int\widetilde K_h(z,w)\omega(z)\,d\mu_\beta(z)
 &\le C\delta(w)^{-h/2}\delta(w)^{-(v-h/2)}\\
 &=C\omega(w).
\end{align*}
Schur's test proves the claim.
\end{proof}

For the two kernels used in the proof of Proposition~\ref{prop:scalar-count}, $h=1,2$. Our choice $\beta>2$ satisfies both requirements with room to spare. The constants depend only on the fixed ambient dimension, weight and Schur exponent, and therefore introduce no dependence on the spectral threshold.
\subsection{High-degree vectors in a spectral band}\label{sec:spectral-band}
We bound the dimension of the spectral subspace of $TT^*$ corresponding to singular values between $t$ and $2t$. If that dimension is too large, the filtered rank bound lets us make several low-degree Taylor truncations vanish at once.
With $\theta$ fixed in \eqref{eq:quantitative-parameters}, choose an integer $m>2/\theta+2$. Suppose that the rank of $\mathbf1_{[t^2,4t^2]}(TT^*)$ exceeds $C_mL^\kappa$, with a sufficiently large fixed $C_m$. There is a unit vector $f_0$ in this band such that all vectors
\[
 q_i=t^{-1}T^*f_i,\qquad f_{i+1}=t^{-1}Tq_i,
 \qquad 0\leq i\leq m,
\]
and $f_0$ have no degree below $L$.

To count the constraints, $C_L|_Q$ has rank $O(L^\kappa)$, and so does $C_LT$. For the latter, write
\[
 Tq=M_{z_j}q-P_QM_{z_j}q.
\]
The first truncated term factors through $C_L|_Q$; the second has range contained in the range of $C_L|_Q$. The constraints $C_Lq_i=0$ and $C_LTq_i=0$ therefore each have rank $O(L^\kappa)$ when pulled back through the finitely many maps $f_0\mapsto q_i$. For $f_0$ use
\[
 f_0=T\big[T^*(TT^*)^{-1}f_0\big]
\]
on the positive band. The total number of independent linear constraints is at most $C_mL^\kappa$. On the band,
\[
 1\leq\|f_i\|\leq4^i,
 \qquad \|f_i\|\leq\|q_i\|\leq2\|f_i\|.
\]

The radial estimate proved below is uniform in the holomorphic symbol. Choose $C_0$ large enough that the first discarded mass in Subsection~\ref{sec:count-proof} is at most $A_0^2/4$; its constant is independent of $G_t$. We may thus choose $C_0$ before applying Proposition~\ref{prop:uniform-approximation}. Fix the resulting $G_t$ and write $s_t(z)=\overline{z_j}-G_t(z)$.

The holomorphic function $G_t$ approximates the conjugate coordinate near the exceptional centers. To use it with the spectral vectors, we must account for the change of norm. The operator $DM_{G_t}D^{-1}$ preserves $M$. Indeed, Taylor polynomials for $G_t$ and their first $k$ radial derivatives converge uniformly on the closed ball. The formula below and the bounded isomorphism $D$ show that the Taylor multipliers converge in operator norm in the source space, where the ideal closure is invariant. The product rule gives
\[
 DM_GD^{-1}-M_G
 =\sum_{\ell=1}^k\binom{k}{\ell}
       M_{N^\ell G}(1+N)^{-\ell}.
\]
On degree at least $L$, its norm is at most
\[
 C\sum_{\ell=1}^k L^{-\ell}\epsilon^{1-2\ell}
 =C\epsilon\sum_{\ell=1}^k(L\epsilon^2)^{-\ell}=o(t).
\]
Here $2u<a$, so $L\epsilon^2\to\infty$, and $a-u>a/2>1$.

Pair $Tq_i=tf_{i+1}$ with $f_{i+1}$. Since $q_i\perp M$ and $DM_{G_t}D^{-1}f_{i+1}\in M$, we have
\[
 t\|f_{i+1}\|^2
 =\langle q_i,\overline{z_j} f_{i+1}\rangle
 =\langle q_i,s_t f_{i+1}\rangle+o(t).
\]
The error is bounded by the preceding high-degree estimate times $\|q_i\|\|f_{i+1}\|$. The norms of the vectors are bounded above by constants depending only on $m$, and $\|f_{i+1}\|\ge1$. It follows that $\|s_t f_{i+1}\|\ge c_m t$ for small $t$. The norms $\|s_tf_i\|$ are uniformly bounded above by \eqref{eq:exceptional-Gbound} and the spectral-band norm bounds. Thus for some $1\leq i<m$,
\[
 \|s_tf_i\|\leq t^{-\theta}\|s_tf_{i+1}\|.
\]
Otherwise iteration contradicts the lower bound, since $(m-1)\theta>1$. Put $f=f_{i+1}$, $g=f_i$, $q=q_i$, and choose $v=f$ or $v=q$ so that
\[
 A_0=\|s_tv\|=\max(\|s_tf\|,\|s_tq\|)\geq c_m t.
\]
\paragraph{Radial and Hankel estimates.}
The high-degree conditions will keep the relevant mass in a thin collar. The Hankel bound will control the difference between a backward shift and multiplication by the conjugate coordinate.

For every holomorphic $h$ supported in degrees at least $L$, and every holomorphic $G$ extending past the closed ball, write $s=\overline{z_j}-G$. Then
\begin{equation}
 \|\delta h\|\leq CL^{-1}\|h\|,
 \qquad
 \|\delta^{1/2}sh\|\leq CL^{-1/2}\|sh\|.
 \label{eq:quantitative-radial}
\end{equation}
The second bound has a constant independent of $G$. To see this, decompose under scalar circle rotation. At frequency $n\geq L-1$, the radial dependence of $sh$ is
\[
 r^n(a+r^2b_0).
\]
With $x=r^2$, the radial density is proportional to $x^{n+b-1}(1-x)^\beta$. Use the basis $1,(n+1)(1-x)$ for the linear factor. Its Gram matrix converges to the positive definite gamma-moment matrix of shape $\beta+1$, and the matrix with one additional factor $(n+1)(1-x)$ has bounded entries. Indeed, the $j$th scaled moment is $(n+1)^j(\beta+1)_j/(n+b+\beta+1)_j$ for each fixed $j=0,1,2,3$. Hence the ratio of the two quadratic forms is uniformly bounded. Sum over circle frequencies and integrate over directions. This proves the second estimate; the first is the usual beta-moment estimate.

We now specialize to $G=G_t$, so $s=s_t$. Let $K_jh=(1-\Pi)(\overline{z_j}h)$. The kernel formula, the inequality $|z-w|^2\leq2|1-\langle z,w\rangle|$, and the modulus bound on $G_t$ give
\begin{equation}
 \|sK_jg\|\leq CL^{-1/2}\|sg\|+C_mL^{-1},
 \qquad \|K_jg\|\leq C_mL^{-1/2}.
 \label{eq:quantitative-hankel}
\end{equation}
Indeed, the reproducing identity gives
\[
 K_jg(z)=\int_{\mathbb B_b}(\overline{z_j}-\overline{w_j})
 (1-\langle z,w\rangle)^{-\lambda}g(w)\,d\mu(w).
\]
The first Schur bound with $h=1$, and the beta moment $\|\delta^{1/2}g\|\lesssim L^{-1/2}\|g\|$, prove the unweighted bound. For the weighted bound, split $s(z)=s(w)+(s(z)-s(w))$ in the Hankel integral. The first term is controlled by the positive kernel of order $\lambda-1/2$ applied to $sg$, and the second by the kernel of order $\lambda-1$ applied to $g$. The weighted Schur estimates for $h=1,2$ map $L^2(\delta^h d\mu)$ into $L^2(d\mu)$. Apply \eqref{eq:quantitative-radial}. The modulus bound for $G_t$ is exactly what allows the second term to be estimated by the kernel of order one less.
\subsection{A common profile and the scalar count}\label{sec:count-proof}
We have the high-degree vectors and the estimates for comparing their values in a boundary chart. We now choose a single center and normalize both sides of the comparison there. Set $h_0=C_0/L$. Retain centers satisfying
\[
 \delta(x)\leq h_0,\qquad |s_t(x)|\geq c'_m t,\qquad |v(x)|\geq1.
\]
By \eqref{eq:quantitative-radial}, \eqref{eq:exceptional-Gbound}, and the collar volume estimate, the discarded $|s_tv|^2$ masses are bounded respectively by
\[
 CA_0^2/C_0,\qquad (c'_mt)^2\|v\|^2,
 \qquad C h_0^{\beta+1}=o(t^2).
\]
The already fixed $C_0$ makes the first term at most $A_0^2/4$. Choose $c'_m>0$ small using $A_0\ge c_mt$ and the uniform norm bounds; the third term is $o(A_0^2)$ since $\beta>2$. A fixed angular patch retains mass $M_0\geq cA_0^2$ after subselection. Sample with probability density $|s_t(x)v(x)|^2/M_0$ relative to $d\mu(x)$.

Write $G'(e)$ for the tangential columns of the fixed unitary frame and put
\begin{align*}
 \Phi_x(y,s)&=e^{\delta s}\bigl(x+\sqrt\delta G'(e)y\bigr),\\
 \Omega&=\{(y,s)\in\mathbb C^{b-1}\times\mathbb C:
     \ell(y,s)>0\},\qquad
 \ell(y,s)=1-|y|^2-2\operatorname{Re}s.
\end{align*}
This is the exponential chart \eqref{eq:thin-chart}; $s$ is the complex normal coordinate, not the error symbol $s_t$. On each compact set $K\Subset\Omega$ the chart gives $|1-\langle x,\Phi_x(w)\rangle|\le C_K\delta(x)$ and $|x-\Phi_x(w)|\le C_K\sqrt{\delta(x)}$. The modulus bound \eqref{eq:exceptional-Gmodulus} therefore gives
\[
 |s_t(x)-s_t(\Phi_x(w))|\le C_K\sqrt{h_0}.
\]
Multiplying by the sampling density, canceling $|v(x)|^2$, and applying \eqref{eq:chart-integral} yield
\begin{equation}
 \mathbb E\left|\frac{v(\Phi_x(w))}{v(x)}\right|^2
 \leq C\ell(w)^{-\beta-1}
        \frac{A_0^2+C_Kh_0}{M_0}.
 \label{eq:quantitative-sampling}
\end{equation}
If $v=f$, compare it with
\[
 f-t^{-1}(M_{z_j}-x_j)q\in Q.
\]
If $v=q$, compare it with
\[
 q-t^{-1}(M_{z_j}^*-\overline{x_j})g\in M.
\]
These subspace assertions follow exactly from $Tq=tf$ and $T^*g=tq$. We need the two normalized functions in each comparison to have the same limit. Their expected squared differences, after division by the common depth factor, are bounded by
\[
 C_{K,m}\frac{h_0}{t^2}
     \left(1+\frac{h_0}{A_0^2}\right)
 \quad\hbox{and}\quad
 C_{K,m}\left(
 \frac{h_0t^{-2\theta}}{t^2}
 +\frac{h_0^2}{t^2A_0^2}\right),
\]
respectively. Here are the details. On a fixed compact set $K$, $|\Phi_x(w)-x|\le C_K\sqrt{h_0}$. The first comparison difference is $t^{-1}(M_{z_j}-x_j)q$, whose expected square is at most
\[
 C_K\ell(w)^{-\beta-1}\frac{h_0}{t^2M_0}
 (\|s_tq\|^2+C_Kh_0\|q\|^2).
\]
This follows by multiplying by the density and using $|s_t(x)|^2\le 2|s_t(\Phi_x(w))|^2+C_Kh_0$, then applying \eqref{eq:chart-integral}. For the second difference use $M_{z_j}^*g=\overline{z_j}g-K_jg$. The coordinate part has the same estimate with $g$ replacing $q$. The Hankel part contributes at most
\[
 \frac{C_K\ell(w)^{-\beta-1}}{t^2M_0}
 \bigl(\|s_tK_jg\|^2+C_Kh_0\|K_jg\|^2\bigr).
\]
By \eqref{eq:quantitative-hankel}, $L^{-1}\le h_0/C_0$, and $\|s_tg\|\le t^{-\theta}A_0$, the displayed bounds give the two asserted errors. Since $A_0\geq c_mt$ and $h_0=O(t^a)$, these bounds are
\[
 O_{K,m}\big(t^{a-2}(1+t^{a-2})\big),\qquad
 O_{K,m}\big(t^{a-2-2\theta}+t^{2a-4}\big),
\]
and both tend to zero.

Suppose oversized bands occur for arbitrarily small $t$. On the $n$th selection use a finite initial list of the translated boxes and deep evaluation points in Lemma~\ref{lem:profile}. Choose $t=t_n$ so small that all collars for this list are admissible and all terms $C_Kh_0/A_0^2$ in \eqref{eq:quantitative-sampling} are at most one.

To obtain the growth and decay conditions for the same limit, use weights $\omega_{j,a,v}$ from the proof of Lemma~\ref{lem:profile}, with the sum of their depth integrals finite. For each finite list, \eqref{eq:quantitative-sampling} has a common bound $C\ell^{-\beta-1}$ after decreasing $t$. The expected weighted squared norms are uniformly bounded, including the deep terms with weights $2^{j(\beta+1)/2}$ at depth $2^j$. The expected residual terms on this finite list tend to zero. Choose a sequence of thresholds along oversized bands so that the sum of the weighted residual expectations is at most the inverse square of the list index, and penalize it by the list index. Select a center whose total is at most twice the common expectation bound. The smaller translated boxes, interior mean-value estimates, and Montel's theorem give the same polynomial growth bound as in Lemma~\ref{lem:profile}, and the deep evaluation bounds give \eqref{eq:deep-decay}.

The diagonal selection yields one common holomorphic limit $F$ for the ideal and quotient inputs, with
\[
 F(0,0)=1,
\]
polynomial growth on each fixed depth slab, and the deep decay \eqref{eq:deep-decay}.
Precisely, for some finite $q$ independent of $j$, each slab
$1/j\le\ell\le j$ has a bound
$|F(y,s)|\le C_j(1+|y|+|\operatorname{Im}s|)^q$, and
\[
 F\bigl(0,(1-2^j)/2\bigr)\longrightarrow0\quad(j\longrightarrow\infty).
\]
The residuals tend to zero locally in $L^2$, hence locally uniformly because they are holomorphic. There is no requirement to control infinitely many boxes at a fixed $t$; the finite-list diagonal procedure supplies precisely the compact-by-compact bounds needed.

At a retained center $|s_t(x)|\geq c'_mt$. Estimate \eqref{eq:exceptional-Gexceptional} therefore implies
\[
 \|V(\Theta_x)\|<t^\nu
\]
for small $t$. After passing to a subsequence, the Hilbert points at the selected centers converge to a point at which the normal-translation field is zero. Exponentiation and polynomial interpolation give an affine limiting ideal of the form $J_0\mathbb C[y,b_0]$, with its full scheme structure retained.

\paragraph{The changed normal scale.}
The common limit has the required analytic growth and decay. It remains to recover the algebraic conditions from Section~\ref{sec:profile-conditions}. The two changes in the earlier calculation are the wider normal scale and the possible growth of the ideal-side norm as the threshold decreases.

The ideal-side input $h_x$ (either $v=f$ or the comparison vector when $v=q$) satisfies $\|h_x\|_B\leq C_m/t$ by the bounded coordinate and adjoint norms. Write $q_x$ for the quotient-side input; both $h_x\circ\Phi_x/v(x)$ and $q_x\circ\Phi_x/v(x)$ converge to $F$. Form the $k$-fold primitive of the ideal-side normalized profile from $D^{-1}h_x$, as in \eqref{eq:profile-primitive}. Point evaluation in the source and $|v(x)|\geq1$ give, on every fixed small physical product,
\[
 \|\mathcal H_x\|\leq C\delta^{-k-\gamma}t^{-1}
       \leq C\delta^{-k-\gamma-1/a},
 \qquad
 \gamma=\begin{cases}\alpha/2,&\alpha>0,\\1/2,&\alpha=0.
 \end{cases}
\]
The second inequality follows from $\delta\leq C_0/L\leq C_0t^a$.

The wider normal parameter is
\[
 B_x(s)=\frac{r(e^{\delta s}-1)}{\delta^{1-\tau}}.
\]
The corresponding wider tangential coordinate is
$y_{\mathrm{wide}}=(1+\delta^{1-\tau}B_x(s)/r)y=e^{\delta s}y$.
The parameter $B_x(s)$ stays in a fixed small disk when
$|s-s_0|\leq c\delta^{-\tau}$. The holomorphic row-image projections therefore satisfy
\[
 \|\partial_s^\ell L_x(B_x(s))\|\leq C_\ell\delta^{\tau\ell}.
\]
Only the presentations and projections are evaluated on this growing disk; the physical primitive is used on its original small product. Approximate $D^{-1}h_x$ at each fixed center by elements of $J$ in the source norm and use the closed row image to obtain membership there.

The specialization at the last coordinate zero is exact because $\C[y,b_0]/J_0\C[y,b_0]$ is free over $\C[b_0]$, as in Proposition~\ref{prop:derivative-membership}. Thus the fixed-complement projections used here are those of Lemma~\ref{lem:privileged-division}; their limits are the row-image projections for $J_0$. More explicitly, for the chosen ideal-side input $h_x$, $u_x=D^{-1}h_x$ and $c_x=v(x)$, the primitive is $\mathcal H_x=e^{\delta s}u_x(\Phi_x(y,s))/(\delta^kc_x)$. Its $k$th derivative is $e^{\delta s}h_x(\Phi_x(y,s))/c_x$, tending locally uniformly to $F$. The input $h_x$ can depend on $x$ and $t$ but is fixed in the holomorphic chart at that center.

Subtract the Taylor polynomial $P_x$ of $\mathcal H_x$ in $s-s_0$ of degree $k-1$. The Taylor coefficients are $O(\delta^{-k-\gamma-1/a})$ by Cauchy's estimate on a fixed disk. Write $L_x(s)=L_x(B_x(s))$ for the composed projection, temporarily using the same letter. Since the primitive lies in its kernel,
\[
 L_x(s)(\mathcal H_x-P_x)=-L_x(s)P_x.
\]
Differentiate this identity $M_*$ times, with a fixed integer $M_*>k$ chosen so that
\[
 \tau(M_*-k+1)>k+\gamma+1/a.
\]
At most $k-1$ derivatives hit $P_x$; the remaining derivatives hit the projection. Thus the differentiated Taylor contribution is
\[
 O\!\left(\delta^{\tau(M_*-k+1)-k-\gamma-1/a}\right)=o(1).
\]
The $k$th derivatives of the primitives converge to $F$; the Taylor remainders converge to its $k$-fold primitive with zero initial derivatives. Local uniform convergence of the projections and Cauchy estimates now give
\[
 \partial_s^{M_*-k}F\in J_0\Ocal
 \quad\hbox{locally on }\Omega.
\]
This calculation uses no rate for convergence of the Hilbert points.

This gives the first condition in the Fourier uniqueness theorem. For the differential equations, we use the same limiting ideal and the quotient-side inputs. Fix $p\in J_0$ and choose bounded-degree coefficientwise approximants to $p(y)$ in the wide ideals by Lemma~\ref{lem:polynomial-rows}. If their degrees are bounded by $H_p$, substitute $b_0=\delta^\tau s$ to obtain polynomials $p_x(y,s)$ of degree at most $H_p$, converging coefficientwise to $p(y)$. Their expressions in the physical variables belong to $J$. As in Proposition~\ref{prop:profile-equations}, orthogonality of $q_x$ to $DE$ gives $P_{1,x}(M_z)^*Dq_x=0$ for the physical polynomial $P_{1,x}\in J$. Use the thin affine coordinates of that proposition and the locally convergent quotient functions $q_x/v(x)$; the affine and exponential charts have the same limit. In these coordinates $\delta^k Dq_x/v(x)\to\partial_s^k F$ with derivatives on compact sets. Apply $\delta^{H_p}(N+\lambda)_{H_p}$ to the formal adjoint identity. In the successive clearings \eqref{eq:clearing-step}, a tangential factor contributes $\partial_{y_i}$, a centered normal factor contributes $(1-rs)\partial_s-r(N_y+\lambda+j)$ for a bounded index $j$, and each unused factor contributes $\delta(N+\lambda+j)\to\partial_s$. Thus every cleared operator corresponding to a monomial involving $s$ remains bounded on compact sets on the convergent sequence, while its coefficient tends to zero. The surviving monomial $y^\xi$ gives $\partial_y^\xi\partial_s^{H_p-|\xi|+k} F$, with the conjugated polynomial coefficient from the adjoint. It follows that
\[
 \mathcal D_{a(p)}(p)F=0\qquad(p\in J_0)
\]
with $a(p)=H_p+k\ge\deg p$. Here, for
$p(y)=\sum_\xi p_\xi y^\xi$, the operator is exactly that of \eqref{eq:cleared-differential}:
\[
 \mathcal D_A(p)=\sum_\xi\overline{p_\xi}\,
                  \partial_y^\xi\partial_s^{A-|\xi|}.
\]
The approximation for each fixed $p$ is available along the same chosen subsequence, so all equations hold for the same limiting ideal and function. Proposition~\ref{prop:fourier-uniqueness}, which permits the fixed derivative order $M_*-k$, now gives $F(0,0)=0$, a contradiction.
The contradiction rules out spectral bands of larger dimension than the bound from the filtered Hilbert function. Thus
\[
 \operatorname{rank}\mathbf1_{[t^2,4t^2]}(TT^*)
       =O(t^{-a\kappa}).
\]
Sum the dyadic bands from $t$ to a fixed positive threshold. Compactness gives a finite count above that threshold, and therefore
\[
 n_T(t)=O(t^{-a\kappa}).
\]
The error in \eqref{eq:quantitative-transfer} has count $O(t^{-\kappa})$ by weak-$\mathcal S_\kappa$ membership. The sum inequality, applied with threshold $t/2$, therefore transfers the bound to the original corner. This proves Proposition~\ref{prop:scalar-count} on the unit ball for rational $a>2$. Given any real $a>2$, choose a rational exponent in $(2,a)$, which yields the asserted bound since $0<t<1$. For $\kappa=0$, the polynomial quotient has finite length and its image in $E^\perp$ is dense, so the corner has finite rank. A dilation of the variables gives the same count at each fixed radius: it sends $J$ to the rescaled ideal, preserves its dimension and multiplies the coordinate shift by a fixed scalar.

\subsection{Theorem 1.2 for vector modules}\label{sec:strict-completion}
We now use the realization constructed in Section~9. The scalar estimate has the correct support dimension because we use $K_M$ rather than the larger-support extension $J_M$.
\begin{proof}[Proof of Theorem~\ref{thm:strict-schatten}]
Let $H=\Hcal_d(\sigma)\otimes\C^r$, $\sigma\ge1$, and use the original invariant submodule $E=\overline M^H$, $Q=E^\perp$, and the tuples of Subsection~\ref{sec:corners}. Suppose first that $B_M=R^r/M\ne0$ and $\kappa=\dim R/\Ann B_M>0$. In the scalar realization on $d+r$ variables take parameter $\alpha=0$ when $\sigma=1$, and $\alpha=\sigma-1$ when $\sigma>1$. Lemma~\ref{lem:support-preserving} gives the scalar ideal $K_M$ support dimension $\kappa$. The corner identification \eqref{eq:support-corner-transfer} is exact in this norm. Since restriction to the reducing sector cannot increase singular values, Proposition~\ref{prop:scalar-count} gives
\[
 n_{T_j}(t)=O_{M,\sigma,a}(t^{-a\kappa})\qquad(a>2,\ 0<t<1).
\]
For $p>\kappa$, choose $2<a<2p/\kappa$. The identity $\sum_n s_n(T_j)^{2p}=\int_0^\infty 2p\,t^{2p-1} n_{T_j}(t)\,dt$ (endpoint equalities are immaterial in the integral) shows that $T_j\in\Scal_{2p}$. By the block formula of Section~2, $[P_E,Z_j]\in\Scal_{2p}$ and $T_j^*=P_QZ_j^*|_E\in\Scal_{2p}$.

Lemma~\ref{lem:filtered-ambient} gives $P_Q[Z_i^*,Z_j]|_Q\in\Scal_{\kappa,\infty}\subset\Scal_p$ in the same original Hilbert norm. Schatten H\"older and \eqref{eq:quotient-compression} now give $[S_i^*,S_j]\in\Scal_p$. A finite $d$ by $d$ matrix of such operators is a sum of finitely many isometric insertions of its entries, so the self-adjoint commutator matrix $C=([S_i^*,S_j])_{i,j=1}^d$ on $Q^d$ belongs to $\Scal_p$, as does its negative part $C_-$. In particular
\[
 \operatorname{rank}\mathbf1_{(-\infty,-t]}(C)=o(t^{-p})\qquad(t\downarrow0).
\]
Indeed, $t^p$ times the count of any fixed finite head tends to zero and the remaining contribution is bounded by the tail of the convergent $p$-sum of singular values.

For $B_M=0$ the Hilbert quotient is zero. If $B_M\ne0$ but $\kappa=0$, its finite algebraic length gives a finite-dimensional Hilbert quotient by the density of polynomials. Then all corners have finite rank. When $B_M\ne0$ we have $\kappa\le d$. In every case, the ambient estimate in Lemma~\ref{lem:filtered-ambient}, together with \eqref{eq:restriction-compression}, give $[V_i^*,V_j]\in\Scal_p$ for $p>d$ (using finite-rank corrections when the quotient is finite dimensional).

For any fixed radius $R_0>0$, evaluate the kernel at $\langle z,w\rangle/R_0^2$. Composition with $z\mapsto R_0 z$ is unitary to the corresponding unit-ball space and sends the module to its variable-rescaled module. Each coordinate shift is multiplied by $R_0$ under this unitary; the annihilator is carried by the same algebra automorphism, so its support dimension is unchanged. This proves the assertions at every fixed radius, including weighted Bergman spaces with weight exponent $\beta>-1$ by $\sigma=d+1+\beta$. The constants are allowed to depend on the chosen radius.
\end{proof}

\subsection{A coupled vector module and the scope of the constants}\label{sec:vector-example}
The following example shows why the support-preserving construction needs the actual annihilator, even when the support is easy to describe.
\begin{example}[A coupled vector module at a singular radius]\label{ex:coupled-vector}
In $R=\C[z_1,z_2,z_3,z_4]$ put $a=(z_1-1)^2-z_2^3$ and
\[
 M=z_4R^2+R(a,0)+R(z_3,a).
\]
Then $A=\Ann_R(R^2/M)=(z_4,a^2)$. Indeed, modulo $z_4$, the products $a^2 e_i$ belong to $M$: for $i=1$ use $a(a,0)$, and for $i=2$ use $a(z_3,a)-z_3(a,0)=(0,a^2)$. Conversely, in $R/(z_4)$, if $\varphi e_2=s(a,0)+h(z_3,a)$, then $\varphi=ah$ and $as+z_3h=0$. Coprimality of $a$ and $z_3$ gives $a\mid h$ and hence $a^2\mid\varphi$. This proves the annihilator formula. In the algebraic quotient the relation $ae_2=-z_3e_1$ holds. The class of $z_3e_1$ is nonzero: modulo $z_4$, a representation $(z_3,0)=s(a,0)+h(z_3,a)$ would imply $ha=0$, hence $h=0$ and $a\mid z_3$, a contradiction.

This class also survives Hilbert closure. Take a sufficiently small real $v<0$ and choose $c\ne0$ so small that
\[
 |c|^2<-2v^3-v^4-v^6,\qquad \xi=(1+v^3,v^2,c,0).
\]
The right-hand side of the inequality is positive for small negative $v$. Then $a(\xi)=v^6-v^6=0$ and $|\xi|^2=1+2v^3+v^4+v^6+|c|^2<1$. Since $\partial_1a(\xi)=2v^3$, the bounded functional
\[
 \mathcal L(f_1,f_2)=f_1(\xi)-\frac{c}{2v^3}\partial_1f_2(\xi)
\]
annihilates $M$. Evaluation and differentiation in $z_1$ kill the $z_4$ multiples, the first component of every multiple of $(a,0)$ vanishes at $\xi$, and for a polynomial $h$ the value on $h(z_3,a)$ is
\[
 h(\xi)c-\frac{c}{2v^3}\bigl(\partial_1h(\xi)a(\xi)+h(\xi)\partial_1a(\xi)\bigr)=0.
\]
But $\mathcal L(ae_2)=-c\ne0$. Interior point evaluation and the Cauchy estimate for a derivative give boundedness in each of the Hilbert norms in Theorem~\ref{thm:essential-normality}; hence $\mathcal L$ annihilates the norm closure as well. Replacing $A$ by $\sqrt A$ in \eqref{eq:support-ideal} would adjoin the nonzero class $ae_2$ to the relations. The support $V(a,z_4)$ is a surface with cusp in the first two variables; its singular stratum is $z_1=1$, $z_2=z_4=0$, on which squared radius is $1+|z_3|^2$ and is critical at $(1,0,0,0)$. The chosen points approach this point from inside the ball (for instance choose $c=v^2$ for small $v<0$). Theorem~\ref{thm:strict-schatten} gives $[S_i^*,S_j]\in\Scal_p$ for every $p>2$ at this radius.
\end{example}

\begin{remark}[The strict range and the constants]\label{rem:strict-range}
The counting constants can depend on $a$ as $a\downarrow2$. The proof therefore gives the strict range $p>\kappa$ but does not settle the general weak endpoint. Separate weak endpoint estimates require additional structure. The finite multiplicity requirement was explained in Section~9.
\end{remark}

\section{A separate weak endpoint result}\label{sec:endpoints}
The strict Schatten theorem does not settle the weak endpoint. For the following family, we use a separate calculation in a few orthogonal monomial sectors to obtain the endpoint estimate. It also shows why the corresponding strong Schatten class is too small.

\subsection{A three-generator family and sharpness}\label{sec:family-endpoint}
\begin{theorem}[Weak endpoint for a polynomially coupled family]\label{thm:family-endpoint}
For every polynomial $a\in\C[x,y]$, let
\[
 J_a=(u^2,uv,v^2-a(x,y)u)\subset\C[x,y,u,v].
\]
All coordinate commutators of the quotient of $H_4^2$ by $\overline{J_a}$ belong to $\Scal_{2,\infty}$. The self-commutator for the coordinate $x$ does not belong to $\Scal_2$.
\end{theorem}
\begin{proof}
The radical of $J_a$ is $(u,v)$: the ideal contains $u^2$, $uv$ and $v^3=v(v^2-au)+a uv$, and it is contained in $(u,v)$. Its support thus has dimension two. The quotient over $\C[x,y]$ is free with basis $1,u,v$. The displayed relations reduce every polynomial to their span. Conversely, they define an associative multiplication on the free module with this basis, with $u^2=uv=0$ and $v^2=au$; every product of three normal coordinates vanishes. This proves freeness, including when $a$ has zeros or is identically zero.

Write $K'=(u^2,uv,v^3)\subset J_a$. In $(\overline{K'})^\perp$ the available normal monomials are $1,v,u,v^2$, in mutually orthogonal sectors. Multiplication by $v^2-au$, followed by projection onto these sectors, depends only on the normal degree-zero coefficient of its multiplier. Hence inside $(\overline{K'})^\perp$ the additional relation space is the closure of the vectors $v^2 h-uah$, $h\in\C[x,y]$. By polynomial density and the monomial basis for $\overline{K'}$, the ideal closure is the orthogonal sum of $\overline{K'}$ and this relation space. Put $E=\overline{J_a}$ and $Q=E^\perp$.

\smallskip\noindent\textit{Tangential coordinates.}
We estimate the coordinate corners by imposing a lower bound on the degree in $x,y$. Only the two sectors $u,v^2$ are coupled by the relation; all other sectors can be treated using their monomials. Let $H=H^2(\partial\mathbb B_2)$ with probability surface measure, so that
\[
 \norm{z^\alpha}_H^2=\frac{\alpha!}{(l+1)!},\qquad z=(x,y),\quad l=|\alpha|.
\]
This is the sphere integral of Section~2. Let $K$ be the positive diagonal operator on $H$ acting in base degree $l$ by $K_l=\sqrt{2/(l+2)}$. The Drury--Arveson monomial norms in \eqref{eq:monomial-norms} show that
\[
 uF+v^2G\longmapsto (F,KG)\in H\oplus H
\]
is an isometry on polynomials, extending onto the direct sum by density. In these coordinates the dense polynomial relation vectors are $Wh=(-ah,Kh)$. Write $N_0$ for the base degree operator and set $\norm{h}_{[s]}=\norm{(1+N_0)^s h}_H$, with the direct-sum norm for pairs. Since $K_l\ge(l+1)^{-1/2}$,
\begin{equation}\label{eq:family-relation-lower}
 \norm{h}_{[-1/2]}\le\norm{Wh}_{H\oplus H}.
\end{equation}

For $\xi=x,y$, the tangential shift and its adjoint preserve each normal monomial sector and $\overline{K'}$. On the two coupled sectors the adjoints in the displayed coordinates are $B=M_\xi^*$ and $B_2=(KM_\xi K^{-1})^*$; the conjugated operator is initially defined on polynomials and extends boundedly by the isometry. On homogeneous degree $l\ge1$,
\[
 Bh_l=\frac{1}{l+1}\partial_\xi h_l,
 \qquad B_2h_l=\frac{K_l}{K_{l-1}}Bh_l.
\]
Both operators kill constants. We compare the image of a relation vector under the adjoint with another relation vector. Decompose $a=\sum_{j=0}^{\deg a}a_j$ by homogeneous degree, with the empty sum if $a=0$. Differentiating gives
\[
 [B,M_{a_j}]h_l=\frac{(\partial_\xi a_j)h_l-ja_jBh_l}{l+j+1}.
\]
Here $Bh_0=0$, and the term with $l=j=0$ is zero. The numerator maps to degree $l+j-1$ and has norm at most $C_{a_j}\norm{h_l}_H$, since multiplication by a polynomial on $H$ has norm bounded by its supremum on the sphere and $\norm B\le1$. Also, for $l\ge1$,
\[
 (B_2K-KB)h_l=\frac{K_l^2-K_{l-1}^2}{K_{l-1}}Bh_l,
 \qquad
 \frac{K_l^2-K_{l-1}^2}{K_{l-1}}=-\frac{\sqrt2}{(l+2)\sqrt{l+1}}.
\]
The latter coefficient is $O((1+l)^{-3/2})$; the difference kills constants.
For a fixed $j$, the nonzero outputs from distinct degrees $l$ are orthogonal. Multiplying the squared commutator bound by the output weight $1+(l+j-1)$ and summing gives
\[
 \norm{[B,M_{a_j}]h}_{[1/2]}^2
 \le C_{a_j}^2\sum_{l\ge0}(1+l)^{-1}\norm{h_l}_H^2.
\]
The bound for $B_2K-KB$ follows in the same way with output degree $l-1$. Summing over the finitely many $j$ and using \eqref{eq:family-relation-lower}, we obtain
\begin{equation}\label{eq:family-relation-error}
\begin{split}
 (B\oplus B_2)Wh-WBh&=(-[B,M_a]h,(B_2K-KB)h),\\
 \norm{(B\oplus B_2)Wh-WBh}_{[1/2]}&\le C_a\norm{Wh}_{H\oplus H}.
\end{split}
\end{equation}
The error thus gains half a derivative in the base degree, measured relative to the actual norm of a relation vector. This is the estimate needed for the corner.

Let $Q^{\mathrm{base}}_{\ge L}$ consist of those vectors in $Q$ whose four normal sectors have no terms of base degree less than $L$, for integers $L\ge1$. These linear constraints have codimension at most
\[
 4\sum_{l=0}^{L-1}(l+1)=2L(L+1),
\]
without assuming that $a$ is homogeneous. For $q$ in this subspace, let $q_{\mathrm{act}}$ denote the pair of components in the coupled sectors, in the isometric coordinates above. Then
$\norm{q_{\mathrm{act}}}_{[-1/2]}\le (L+1)^{-1/2}\norm q$.
Since $Z_\xi^*$ preserves $\overline{K'}$, the vector $Z_\xi q$ is perpendicular to $\overline{K'}$. Pair it with the relation vector corresponding to $Wh$ for polynomial $h$. As $WBh$ is another relation vector, $q_{\mathrm{act}}$ is orthogonal to it. Thus, interpreting the relation pairing through the isometry,
\[
\begin{split}
 |\langle Z_\xi q,Wh\rangle|
 &=|\langle q_{\mathrm{act}},(B\oplus B_2)Wh-WBh\rangle|\\
 &\le C_a(L+1)^{-1/2}\norm q\norm{Wh}.
\end{split}
\]
The last inequality is Cauchy--Schwarz in opposite Sobolev weights and \eqref{eq:family-relation-error}. Taking the supremum over the dense polynomial relation vectors shows that
$\norm{T_\xi q}\le C_a(L+1)^{-1/2}\norm q$.

\smallskip\noindent\textit{Normal coordinates and the endpoint.}
For $\xi=u,v$, the available input monomials have normal exponents at most two and base degree at least $L$. On normalized monomials the squared coordinate shift weights are $(\alpha_\xi+1)/(|\alpha|+1)\le3/(L+1)$. For each coordinate the images of distinct input monomials are orthogonal. Hence the same tail bound holds for the whole shift on $Q^{\mathrm{base}}_{\ge L}$ and therefore for $T_\xi$.
Approximating each corner by its restriction to the orthogonal complement of this subspace gives
\begin{equation}\label{eq:family-tail}
 s_{2L(L+1)+1}(T_\xi)\le C_a'(L+1)^{-1/2},\qquad \xi=x,y,u,v.
\end{equation}
In particular $s_n(T_\xi)=O_a(n^{-1/4})$. Proposition~\ref{prop:scalar-endpoint-compression} applies with $\kappa=2$ and gives the weak Schatten bound for all quotient commutators.

\smallskip\noindent\textit{Failure of the strong endpoint.}
The normal degree-zero sector lies in $Q$ and reduces the compressed tangential shifts: the shifts and adjoints preserve normal degree zero, and the ideal closure has no part there. Its monomial norms are those of $H_2^2$. On its normalized monomial $x^j y^{l-j}$ with $l\ge1$, the self-commutator for $x$ has eigenvalue
\[
 \frac{j+1}{l+1}-\frac{j}{l}=\frac{l-j}{l(l+1)}.
\]
For $0\le j\le\lfloor l/2\rfloor$ this is at least $1/(2(l+1))$. Summing the squares over these $j$ and over $l$ gives a divergent series. Since this is a reducing sector, the self-commutator on the full quotient cannot be Hilbert--Schmidt.
\end{proof}

Theorem~\ref{thm:essential-normality} applies to every positive power of every $J_a$. The endpoint estimate above concerns $J_a$ itself. For a general affine ideal of positive support dimension $\kappa$, Proposition~\ref{prop:scalar-endpoint-compression} identifies the additional estimate needed for a weak endpoint: $s_n(T_j)=O(n^{-1/(2\kappa)})$ for each corner. The strict theorem does not give this bound.

\section{Examples and dependence of constants}\label{sec:examples}
The endpoint calculation used the special structure of one family. The following examples illustrate different features of the general compactness argument: boundary contacts, algebraic multiplicity, the passage to coefficient windows, and the role of a fixed polynomial ideal in the estimates.
\subsection{Affine schemes, boundary contact, and powers}\label{sec:schemes-example}
Let $V\subset\C^d$ be an affine algebraic variety with radical ideal $I(V)$. Theorem~\ref{thm:essential-normality} gives compact quotient commutators for the Drury--Arveson and weighted Bergman spaces, even when $V$ is a reduced curve with exceptional boundary contacts; the contact set can be infinite. The same conclusion holds for any ideal defining an affine scheme supported on $V$ and for every positive integral power of such an ideal. Theorem~\ref{thm:translation} constructs the exceptional set from the rescaling graph and treats its strata together, without a dimension bound on the singular locus of $V$.

Throughout these examples the submodule is the norm closure of the polynomial ideal. Identifying it with all Hilbert-space functions that vanish on $V\cap\mathbb B_d$ would be a separate assertion about the restriction map. Moreover, for a nonradical ideal the zero set alone discards normal jet conditions. The calculations below use the actual polynomial relations.

\subsection{A cubic cusp and its coefficient windows}\label{sec:cusp}
This surface has a singular point on the unit sphere and a simple algebraic normal form. We use that normal form to describe concrete subspaces on which the coordinate corners tend to zero.

In coordinates $(x,y,u,v)$ on $\C^4$ put
\[
 \xi=\tfrac35,\quad \eta=\tfrac45,\quad p=v-\eta,\quad q=x-\xi,
 \quad h=xp^2,\quad b=v^4p,\quad c=v^6q.
\]
Consider the ideal
\[
 I_{\mathrm{cusp}}=(y^2-hu,\ yu+hby+h^2c,\ u^2+hbu+hcy).
\]
We identify the algebra first, in order to make the singular geometry and the coefficient functionals precise. Over $A=\C[x,v]$, the algebra $B=A[t]/(t^3+pt+q)$ is free on $1,t,t^2$ by division by the monic cubic. Eliminating $x$ identifies $B$ with $\C[t,v]$. Put $w=v^2t$; then $w^3+bw+c=0$. Under the substitution $y=hw$, $u=hw^2$, all three displayed generators vanish in $B$. Indeed the last two vanish by the cubic equation and its product by $w$, respectively. Conversely, the relations reduce each product of two of $y,u$ to lower total degree in those two variables. Every class is therefore represented by $a_0+a_1y+a_2u$ with coefficients in $A$. The images $1,hv^2t,hv^4t^2$ are linearly independent over $A$ because $hv^2,hv^4$ are nonzero and $B$ is free in the stated basis. Thus $I_{\mathrm{cusp}}$ is the prime kernel of the substitution, and its quotient is finite free of rank three over $A$.

The discriminant of the monic cubic is $-4p^3-27q^2$. It has a cusp in the base at $(x,v)=(\xi,\eta)$, where the cubic has a triple root. The point $(\xi,0,0,\eta)$ above it lies on the unit sphere. All three defining differentials vanish there, so the Zariski tangent space has dimension four, whereas the surface has dimension two. Theorem~\ref{thm:essential-normality} applies to $I_{\mathrm{cusp}}$ and every $I_{\mathrm{cusp}}^j$, $j\ge1$. For each fixed power, the limits of Theorem~\ref{thm:translation} preserve the projective Hilbert polynomial. Local multiplicity can leave the chosen affine chart.

\smallskip\noindent\textit{Coefficient windows.}
One concrete consequence of compactness concerns growing windows of the coefficients of the normal form. For any polynomial $P$ write its unique normal form modulo $I_{\mathrm{cusp}}$ as $f_0(x,v)+yf_1(x,v)+uf_2(x,v)$. For $N,k\ge0$ and $r\in\{0,1,2\}$, let $e_{N,k,r}$ be the representing vector of the linear functional $P\mapsto[x^Nv^k]f_r$ in the ambient Hilbert space. We first justify that this functional is bounded for both Drury--Arveson and weighted Bergman norms.

For a monomial $x^i y^j u^e v^l$, put $s=j+e$ and $m=j+2e$. Reduce $t^m=\sum_{r=0}^2 P_{m,r}(x,v)t^r$ in the cubic algebra above. The coefficients $P_{m,r}$ are polynomials, and $P_{m,r}=0$ when $m<r$, since division by the monic cubic does not increase the degree in $t$. For $s\ge1$, the coefficient of the $r$th basis vector in the normal form is
\[
 x^i v^l h^{s-\epsilon_r}v^{2(m-r)}P_{m,r}(x,v),\qquad
 \epsilon_0=0,\quad \epsilon_1=\epsilon_2=1,
\]
whenever $P_{m,r}\ne0$. This follows by substituting the images of $y,u$ and dividing by the coefficient of $t^r$ in the image of the corresponding normal-basis element. The powers in the displayed expression are nonnegative. Since $h=x(v-\eta)^2$, a contribution to $[x^Nv^k]f_r$ requires $i+s-\epsilon_r\le N$ and $l\le k$. Only finitely many input monomials can therefore contribute for any fixed $(N,k,r)$. For $s=0$ we are in the single base sector, where the assertion is immediate. Orthogonality of the ambient monomials proves boundedness. Each representing vector belongs to $Q=(\overline{I_{\mathrm{cusp}}})^\perp$, as its functional annihilates the ideal. On each finite set of indices the vectors are linearly independent, because the corresponding normal-basis monomials distinguish the functionals.

\begin{corollary}[Escaping coefficient windows]\label{cor:cusp-windows}
Let $A_m\subset\mathbb Z_{\ge0}^2\times\{0,1,2\}$ be finite sets that eventually avoid every fixed finite subset. Let $W_m$ be the span of the vectors $e_{N,k,r}$ for $(N,k,r)\in A_m$. In the scalar Drury--Arveson and weighted Bergman spaces,
\[
 \max_{j=x,y,u,v}\norm{P_E Z_j|_{W_m}}\longrightarrow0,
 \qquad E=\overline{I_{\mathrm{cusp}}}.
\]
In particular this holds on every square window $|N-9m|\le R_m$, $|k-16m|\le R_m$ with nonnegative indices and $16m-R_m\to+\infty$. This includes $R_m=m$.
\end{corollary}
\begin{proof}
The three normal-form coefficients of each fixed polynomial have finite support, so the polynomial is orthogonal to $W_m$ for all sufficiently large $m$. By polynomial density, every bounded sequence $w_m\in W_m$ converges weakly to zero. Each $P_E Z_j|_Q$ is compact by Theorem~\ref{thm:essential-normality} and thus sends such a sequence to a norm-null sequence. If a restriction norm did not tend to zero, unit vectors in a subsequence of its windows would contradict this conclusion. There are just four coordinates. The displayed square windows eventually avoid any fixed finite set because their least $k$ tends to infinity.
\end{proof}

\subsection{Two further algebraic families}\label{sec:other-families}
The next two examples use different polynomial relations but admit similarly explicit descriptions of their coordinate algebras. Neither requires a new compactness argument.

\noindent\textit{A coupled cubic.}
Let $\nu\ge2$ be an integer and $\lambda_0\in\C$. Consider the ideal generated by
\[
 f=y\bigl(y-x^\nu(1+x)\bigr),\qquad
 g_{\lambda_0}=uv(u-v)+\lambda_0xu^2,
\]
and all its positive integral powers. The coordinate ring of $(f,g_{\lambda_0})$ is free of rank two over $\C[x,u,v]/(g_{\lambda_0})$: the second polynomial is independent of $y$, and the first is monic of degree two in $y$. The base is a nonempty hypersurface of dimension two since $g_{\lambda_0}$ is nonzero and nonconstant for every parameter, including zero. Thus the support of the pair and of each positive power has dimension two. The term $\lambda_0xu^2$ couples the variable groups appearing in $f$ and $uv(u-v)$. Theorem~\ref{thm:essential-normality} gives compactness for every parameter and all these powers on both spaces. Constants in local division may depend on the ideal and on the power.

\smallskip\noindent\textit{A prime three-generator parametrization.}
For another surface put
\[
 a(v)=v^2(1-v),\qquad (x,y,u,v)=(s^3,s^4a(v),s^5a(v)^2,v).
\]
Its prime ideal is
\[
 (y^2-xu,\ yu-x^3a(v)^3,\ u^2-x^2ya(v)^3).
\]
The three equations vanish in $\C[s,v]$ and reduce products in $y,u$ to the span of $1,y,u$ over $\C[x,v]$. Their images are independent over the base since the powers of $s$ belong to different residue classes modulo three and the polynomial factors in $v$ are nonzero. This proves the kernel assertion. All three generators vanish to order at least two at the origin. Their quadratic initial terms $y^2-xu,\ yu,\ u^2$ are linearly independent. Since the maximal ideal at the origin times the displayed ideal has order at least three, the three classes are independent modulo that product; any generating family must have at least three members. Theorem~\ref{thm:essential-normality} applies to the full quotient and all its powers, including at the zeros of $a$.

\subsection{A nonradical limit and its Gaussian equations}\label{sec:nonradical-example}
The role of the limiting ideal, rather than just its zero set, is particularly transparent in this example. Consider
\[
 I=(u^2,uv,v^2-(x+t-1)u)\subset\C[x,u,v,t].
\]
Use radial centers $(0,0,0,r)$ tending to $(0,0,0,1)$ and $\delta=1-r^2$. In the wider coordinates from Section~3,
\[
 (x,u,v,t)=(\sqrt\delta\,X,\sqrt\delta\,U,\sqrt\delta\,V,r+\delta^{3/4}B),
\]
the ideal is generated by
\[
 U^2,\quad UV,\quad V^2-(X+c_\delta+\delta^{1/4}B)U,
 \qquad c_\delta=\frac{r-1}{\sqrt\delta}=-\frac{\sqrt\delta}{1+r}.
\]
The quotient is free over $\C[X,B]$ with basis $1,U,V$: the relations reduce every polynomial to this span and define an associative multiplication on the indicated free module, with every product of three elements among $U,V$ equal to zero. The same construction works over the coefficient ring in which $c_\delta$ and $\delta^{1/4}$ are independent parameters. Specialization therefore gives the full flat affine limit, the cylinder on
\[
 J=(U^2,UV,V^2-XU).
\]
The multiplicity-three structure persists at $X=0$, where multiplication by $V$ on the normal algebra changes rank.

The positive-frequency entire-function calculation of Section~7 can be checked directly for this ideal. The dilation used in the positive-frequency case preserves the homogeneous ideal $J$, so we may take frequency one. The first two Fischer equations, $\partial_U^2g=\partial_U\partial_V g=0$, give $g=A(X,V)+Ub(X)$ for entire coefficients. The third gives $\partial_V^2 A=b'(X)$. Hence
\[
 g=A_0(X)+VA_1(X)+\tfrac12V^2b'(X)+Ub(X).
\]
Ideal membership forces $A_0=A_1=0$ and $2b+Xb'=0$, by reducing in the free basis. This reduction is valid for analytic coefficients: all terms of order at least three in $U,V$ vanish modulo the ideal, so the truncated Taylor expansion gives the same normal form on neighborhoods of $(X,0,0)$. The equation for $b$ annihilates each Taylor coefficient at $X=0$, and then $g=0$ by holomorphy. Thus the membership and differential conditions are distinct and effective even where the normal multiplication changes rank.

For scalar four-variable Drury--Arveson space we may take $k=4$ in Proposition~\ref{prop:derivative-membership}. The weighted integral model then has $\beta=4$, the central derivative order is $m=24$, and the differentiated Taylor term on a fixed patch is $O(\delta^{7/4})$. This exponent controls the local recovery of membership. Its constant may depend on the ideal and its local presentation; it does not give a uniform constant as the power of the ideal varies.

\subsection{Dependence on the ideal and its power}\label{sec:vanishing-order}
Even for powers of a single linear polynomial, the vanishing order affects the constants. Let $d\ge2$, let $b\ge1$ be an integer, and put $I_b=(z_1^b)$ in $\Hcal_d(\sigma)$, $\sigma\ge1$. Write $Q^{(b)}=(\overline{I_b})^\perp$ and let $Q^{(b)}_{\ge L}$ be its total-degree tail. For every integer $L\ge0$ with $L\ge b-1$,
\begin{equation}\label{eq:power-ideal-tail}
 \norm{P_{\overline{I_b}}Z_1|_{Q^{(b)}_{\ge L}}}^2=\frac{b}{L+\sigma}.
\end{equation}
Indeed the monomial basis of $Q^{(b)}$ has $\alpha_1\le b-1$. Only inputs with $\alpha_1=b-1$ can be mapped into the ideal by $Z_1$. By \eqref{eq:monomial-norms}, their squared shift weights in degree $l$ are $b/(l+\sigma)$, and different input monomials have orthogonal images. Degree $L$ contains such an input, for instance $z_1^{b-1}z_2^{L-b+1}$, giving equality. All other coordinate corners vanish. For real $L\ge b-1$, the tail starts at degree $\lceil L\rceil$, so the squared norm in \eqref{eq:power-ideal-tail} is $b/(\lceil L\rceil+\sigma)$.

For each fixed $b$, this formula gives an explicit decaying bound. In contrast, taking $b=L+1$ for integers $L\to\infty$ makes the squared norm tend to one. Thus there is no tail bound tending to zero uniformly in the vanishing order, even for powers of a single linear generator. This distinction matters when relating a principal-ideal commutator estimate such as \cite{DouglasKaiWang} to estimates for a family of powers.

\appendix
\section{Uniform approximation near exceptional centers}\label{app:uniform-approximation}
The counting proof needs a holomorphic approximation to the conjugate coordinate on a moving set of centers, together with global estimates for the same function. We prove Proposition~\ref{prop:uniform-approximation} in three steps. First we show that the graph of the rescaled ideal is nearly horizontal over those centers. Next we cover its angular projection by neighborhoods of horizontal spheres, with the number of spheres bounded independently of the threshold. Finally we construct one holomorphic function for their union. We use the parameters in \eqref{eq:quantitative-scales}; all geometric tolerances are fixed before $t\downarrow0$.

\subsection{The required output and the contact estimate}\label{app:contact}
Put
\[
 \omega_e(v)=\operatorname{Im}\langle v,e\rangle,\qquad d_K(e,f)=|1-\langle e,f\rangle|^{1/2}\quad(e,f\in S^{2b-1}).
\]
A Lipschitz map into the sphere is called horizontal if its composition with every Lipschitz path has velocity in the kernel of $\omega$ almost everywhere. Since the paths stay on the unit sphere, this is equivalent to complex tangency.
A large normal-translation field forces the angular component of a graph tangent to be nearly horizontal. We make this observation quantitative. Fix the scheme-theoretic projective closure $X$ of the
polynomial ideal and a fixed equivariant projective Hilbert embedding,
as in Section~\ref{sec:rescaled-ideals}. On a smaller closed unitary-frame patch, choose
$G(e)\in U(b)$ with $G(e)e_b=e$ and uniformly bounded first derivatives.
Write
\[
 A(v)=re+G(e)Lv,
 \quad r=\sqrt{1-h^2},\quad
 L=\operatorname{diag}(h,\ldots,h,h^{2-2\tau}),\quad
 \Theta=A^{-1}[X].
\]
Take $0<h\le C_1H$ and $t$ sufficiently small that $r\ge1/2$.
Let $V$ denote the complex last-translation fundamental field in the
fixed projective embedding, and assume $\|V(\Theta)\|\ge t^\nu$.

Put $u(h)=h^{2-2\tau}$. Along a smooth curve the last translation
coefficient of the affine Lie-algebra element $A^{-1}\dot A$ is
\[
 c=\frac{\dot r+r\langle\dot e,e\rangle}{u(h)}.
\]
Because $\operatorname{Re}\langle\dot e,e\rangle=0$,
\[
 |c|\ge\frac{r|\omega_e(\dot e)|}{u(h)}.
\]
After removing this last translation, the remaining affine Lie-algebra
element $B$ has norm at most
\[
 |B|\le Ch^{-1}(|\dot e|+|\dot h|).
\]
For the linear part, use
$L^{-1}G^*\dot GL+L^{-1}\dot L$; its worst off-diagonal scale is
$h/u(h)=h^{-1+2\tau}\le h^{-1}$. The tangential translations and
diagonal dilations obey the same estimate. Fundamental fields of
bounded affine Lie-algebra elements are uniformly bounded on the
compact projective Hilbert parameter space. Complex linearity of the
orbit differential therefore gives
\[
 |c|\,\|V(\Theta)\|
 \le \|\dot\Theta\|+Ch^{-1}(|\dot e|+|\dot h|).
\]
It follows that
\begin{align*}
 |\omega_e(\dot e)|
 &\le Ct^{-\nu}\bigl[
 h^{1-2\tau}(|\dot e|+|\dot h|)
 +h^{2-2\tau}\|\dot\Theta\|\bigr]\\
 &\le C\eta\bigl(|\dot e|+|\dot h|+H\|\dot\Theta\|\bigr),
 \qquad \eta=t^{-\nu}H^{1-2\tau}.
\end{align*}

Embed the projective point in Euclidean space by
$\iota([v])=vv^*/\|v\|^2$. Its induced derivative norm is uniformly
equivalent to the Fubini\textendash{}Study norm. Hence the graph
\[
 W=(e,h,H\iota(\Theta))
\]
satisfies \eqref{eq:contact-smallness}. The entire auxiliary
block consists of $h$ and $H\iota(\Theta)$; it has diameter $O(H)$.
For $H=t^{a/2}$,
\[
 \frac H\eta=t^{a\tau+\nu}\longrightarrow0.
\]
For rational $a,\tau,\nu$ the graph, the cutoff $h\le C_1H$, and the
exceptional inequality are one semialgebraic family. Fiberwise
frontiers at $h=0$ are admitted by the chord argument in the next subsection,
without differentiating the singular formula $A^{-1}$ there.
The contact estimate and the small auxiliary diameter are precisely the hypotheses of the covering proposition in the next subsection.

\subsection{Uniform horizontal covering}\label{app:cover}
We state the covering step in a form that keeps the number of graphs uniform for the fixed semialgebraic family. The approximation of the angular image is in the boundary distance $d_K$, not merely in Euclidean distance.
\begin{proposition}[Uniform horizontal covering]
\label{prop:horizontal-cover}
Fix integers $b\ge2$ and $m\ge0$, and a bounded semialgebraic family
\[
 E\subset (0,t_0)\times(S^{2b-1}\times\mathbb R^m).
\]
Write $E_t$ for its fibers and $\pi$ for angular projection. Let
$H(t),\eta(t)>0$ be semialgebraic functions such that
\[
 \eta(t)\longrightarrow0,
 \qquad H(t)/\eta(t)\longrightarrow0.
\]
Suppose the auxiliary projection of $E_t$ has diameter at most $C_0H(t)$.
Suppose also that, on a finite fiberwise smooth stratification of the
family, every tangent vector $v$ to every positive-dimensional fiber
stratum satisfies
\begin{equation}
 |\omega_{\pi x}(d\pi_xv)|\le C_0\eta(t)|v|.
 \label{eq:contact-smallness}
\end{equation}
Here the tangent norm is the product Euclidean norm.

For every fixed sufficiently small $\delta_0>0$ there exist
$J_{\delta_0}<\infty$, $C_{\delta_0}<\infty$, and
$t_{\delta_0}>0$ such that, whenever $0<t<t_{\delta_0}$, the set
$\pi(E_t)$ is within $C_{\delta_0}\eta(t)$ in $d_K$ of the union of
at most $J_{\delta_0}$ horizontal spheres
\[
 U_{i,t}\Phi_{i,t}(S^{b-1}),\qquad U_{i,t}\in U(b),
\]
where
\[
 \|\Phi_{i,t}-\iota_{\mathbb R}\|_\infty
 +\operatorname{Lip}(\Phi_{i,t}-\iota_{\mathbb R})\le\delta_0.
\]
The map $\iota_{\mathbb R}:S^{b-1}\hookrightarrow S^{2b-1}$ is the
standard real inclusion. The rotations and parametrizations may depend
on $t$; no definability of those choices is needed.
\end{proposition}

For the family decomposition we use Kurdyka--Parusi\'nski \cite[Theorem~1.2 and Propositions~1.4, 1.15]{KurdykaParusinski}: finite decompositions in definable families with a quasiconvexity constant depending only on dimension, and arbitrarily flat pieces. For the interpolation we use the $C^{1,1}$ first-jet extension consequence of Le Gruyer \cite[Proposition~2.2 and Theorem~2.6]{LeGruyer}: first jets on a finite set satisfying the Whitney inequalities with constant $A$ extend to a function with gradient-Lipschitz constant at most $C_b A$, independent of the number of nodes and their separation.

\begin{proof}[Proof of Proposition~\ref{prop:horizontal-cover}]
All constants in this proof may depend on the fixed family, $b,m,C_0$,
and the final tolerance $\delta_0$. They will not depend on $t$.
We work in finitely many angular patches of a fixed small radius and
argue by decreasing fiber dimension. A piece that is thin at the chosen scale can be covered by treating its frontier; a piece that contains a sufficiently large ball will be approximated by a horizontal sphere. The lower-dimensional frontiers
created during the proof form semialgebraic families. At most
$2b-1+m$ dimension reductions can occur.

\paragraph{Small-slope graphs with uniform path constants.}
We first choose coordinates in which paths of controlled length turn the infinitesimal contact bound into a bound between pairs of points. Fix a small tangent-plane tolerance $\theta>0$. Subdivide each smooth
fiber stratum into pieces whose tangent planes belong to one of finitely
many Grassmannian caps of radius $\theta$. Orthogonal projection onto
the center plane $P$ of a cap is a local diffeomorphism on a
$k$-dimensional piece. Its discrete semialgebraic fibers have uniformly
bounded cardinality. Cell decomposition therefore gives finitely many
graphs, together with pieces of smaller dimension. A graph has the form
\[
 W(v)=v+g(v),\qquad v\in U\subset P,
 \qquad g(v)\in P^\perp,
 \qquad \|Dg\|\le2\theta,
\]
where $U$ is open in $P$.
Further subdivide the base domains by the family quasiconvexity theorem.
The full-dimensional base pieces can be taken quasiconvex with a
path-length constant $M_k$ depending only on $k$. Their lower-dimensional
parts are passed to the induction. Orthogonal coordinate changes on $P$
do not change either the small-slope bound or quasiconvexity.

Two points of a retained graph can consequently be joined by a lifted
piecewise smooth path of length at most
\[
 2M_k|v-v'|\le2M_k|W(v)-W(v')|.
\]
In particular $W$ is Lipschitz on $U$ and extends uniquely to
$\overline U$. Integrating
\eqref{eq:contact-smallness} along such a path gives
\begin{equation}
 |\omega_e(e'-e)|
 \le C\eta|W-W'|+C|W-W'|^2,
 \qquad e=\pi W, e'=\pi W'.
 \label{eq:contact-chord}
\end{equation}
Indeed, the integral of the contact form along the path is bounded by
$C\eta$ times its length. Replacing the contact form at a moving point
by its value at the initial point costs at most the square of that
length. The form has uniformly bounded first derivatives on the fixed
ambient neighborhood of the sphere.

\paragraph{Inheritance at frontiers.}
To repeat the argument on a frontier of smaller dimension, we need the contact bound there as well. The chord inequality \eqref{eq:contact-chord} passes to the
Lipschitz closure. On a smooth frontier curve through $W$, divide it by
the curve parameter and pass to the limit. The quadratic term vanishes,
and the same tangent inequality as
\eqref{eq:contact-smallness} holds, with a fixed enlarged constant.
Fiberwise closures and frontiers are definable by quantifiers, so their
smooth pieces form finitely many definable families after subdivision.
Their fiber dimension is smaller. Thus no differentiability of the
original positive-height graph at height zero is required.

\paragraph{Thin cells reduce to the frontier.}
Fix a large number $K$ and put $l=K\eta$. If $U$ contains no ball of
radius $l$, every $v\in U$ is at distance at most $l$ from its
complement. A segment to a nearest point of the complement stays in
$U$ except at its endpoint. Its graph lift has length at most $2l$ and
ends on the Lipschitz frontier. Equation
\eqref{eq:contact-chord} gives
\[
 |\operatorname{Im}\langle e'-e,e\rangle|\le C_K\eta^2,
 \qquad
 1-\operatorname{Re}\langle e',e\rangle
 =\tfrac12|e'-e|^2\le C_K\eta^2.
\]
Hence $d_K(e,e')\le C_K\eta$. It remains to cover the frontier.
In dimension zero, uniform definable finiteness gives uniformly many
points, and each point lies on a unitary rotation of the standard real
sphere. Errors accumulated through the finite induction add in $d_K$:
for three unit vectors,
\[
 |1-\langle e,g\rangle|
 \le |1-\langle e,f\rangle|+|1-\langle f,g\rangle|
       +|e-f|\,|f-g|
 \le \bigl(d_K(e,f)+d_K(f,g)\bigr)^2.
\]

\paragraph{Thick cells have almost isotropic tangent planes.}
In the other case a ball in the base gives enough room to test the contact form by Stokes' theorem. Suppose instead that $U$ contains a ball $B(v_0,l)$ and put
$e_0=\pi W(v_0)$. Difference quotients on segments in this ball of
length comparable to $l$, using the auxiliary diameter bound, give
\begin{equation}
 \|\pi_{\mathrm{aux}}|_P\|
 \le C\left(\theta+\frac H l\right).
 \label{eq:aux-plane}
\end{equation}
For orthonormal $v_1,v_2\in P$, consider the two-dimensional disk of
radius $l/2$ centered at $v_0$ in their span. The ambient extension of
$d\omega$ is constant. The derivative of $W$ differs from inclusion by
at most $2\theta$. Stokes' theorem and the contact bound on the lifted
boundary therefore imply
\begin{equation}
 |d\omega(\pi v_1,\pi v_2)|
 \le C\left(\theta+\frac\eta l\right)
 =C(\theta+K^{-1}).
 \label{eq:plane-isotropy}
\end{equation}
This assertion is empty when $k=1$. Smooth graph cells can be used;
alternatively the calculation follows by approximation for $C^1$
graphs. Tangency to the sphere and the contact inequality at $v_0$
also imply
\begin{equation}
 |\langle\pi v,e_0\rangle|
 \le C(\theta+\eta)|v|\qquad(v\in P).
 \label{eq:plane-tangency}
\end{equation}

Given a desired plane tolerance, choose $\theta$ small and $K$ large,
then take $t$ small. Since $H/\eta\to0$, the three preceding estimates
place $P$ within that tolerance of a real isotropic $k$-plane in
$e_0^\perp$ with zero auxiliary component. To justify this assertion,
otherwise take a violating sequence and use compactness of the
Grassmannian and of the sphere. The limit has zero auxiliary component,
is contained in the limiting complex orthogonal complement, and is
isotropic by \eqref{eq:plane-isotropy}. A unitary map tending to
the identity moves its anchor to the varying anchor, giving the
contradiction. In particular a thick cell cannot have $k>b-1$.

If $k\le b-1$, an orthonormal real basis of this isotropic plane is
Hermitian orthonormal. Extend it together with $e_0$ to a Hermitian
orthonormal basis of $\mathbb C^b$. This gives a unitary rotation of
the standard real sphere through $e_0$ whose tangent contains the
isotropic plane.

\paragraph{Strict contact coordinates.}
We now express the original piece near the real sphere, in coordinates in which a horizontal graph can be described by a function and its first derivatives. Before that unitary rotation, use coordinates near the real sphere
\[
 \Psi(q,v,s)=e^{is}\bigl(cq+iv\bigr),
 \qquad q\in S^{b-1},\quad v\in T_qS^{b-1},
 \quad c=\sqrt{1-|v|^2}.
\]
The map is a local diffeomorphism along the real zero section, with
uniform coordinate neighborhoods by compactness. Differentiating and
using $q\cdot dv=-v\cdot dq$ gives
\[
 \Psi^*\omega=ds-2cv\cdot dq.
\]
In a fixed local chart $X$ on the real sphere, let $p$ be the chart
components of the covector $2cv^\flat$. Then
\begin{equation}
 \omega=ds-p\,dX.
 \label{eq:strict-contact}
\end{equation}
At the anchor, $p=s=0$.

Fix a small $\gamma>0$. Choose the initial angular patch radius and
plane tolerances small enough that on the entire graph piece
$D(X\circ\pi\circ W)$ differs by at most $\gamma$ from a fixed
injective linear map on $P$ with least singular value at least $1/2$,
and
\[
 \|D(p\circ\pi\circ W)\|\le\gamma.
\]
These comparisons use the small-slope bound on $DW$ and the uniform
second-derivative bounds of the fixed contact-coordinate maps. They do
not use, and do not assert, any uniform second-derivative bound for $W$.
Integrating along the quasiconvex paths, with $M_k\gamma<1/4$, yields
\[
 |v-v'|\le4|X-X'|.
\]
Thus the angular graph is injective over its $X$-image, even when this
image has dimension smaller than $b-1$. Along the same paths,
\begin{align}
 |p(X)-p(Y)|&\le C\gamma|X-Y|,\label{eq:jet-first}\\
 |s(X)-s(Y)-p(Y)\cdot(X-Y)|
 &\le C\gamma|X-Y|^2+C\eta|X-Y|.
 \label{eq:jet-second}
\end{align}
For the second estimate integrate $ds-p\,dX$ and the difference
$p-p(Y)$. Path length in $X$ is bounded by a fixed multiple of
$|X-Y|$, by the established inverse bound and quasiconvexity.

\paragraph{Finite first jets and the horizontal sphere.}
The last two inequalities are nearly the Whitney inequalities for the values and gradients of a function. The interpolation points can be spaced so that the remaining linear error is bounded by the quadratic one. Choose a maximal $\eta/\gamma$-separated net in the $X$-image, including
the anchor. It is finite, but its number of nodes is not claimed to be
uniform in $t$. On distinct nodes the last term of
\eqref{eq:jet-second} is bounded by $C\gamma|X-Y|^2$.
Consequently the complete ambient first jets $(s(X_i),p(X_i))$ satisfy
the $C^{1,1}$ Whitney conditions with constant $C\gamma$. The cited
extension theorem gives $F\in C^{1,1}(\mathbb R^{b-1})$ such that
\[
 F(X_i)=s(X_i),\qquad dF(X_i)=p(X_i),\qquad
 \operatorname{Lip}(dF)\le C_b\gamma.
\]
The bound is independent of the node count. Since the anchor $X_0$ is a
node with value and gradient zero, integration along straight segments
gives the more precise bounds
\[
 |F(X)|\le C\gamma|X-X_0|^2,\qquad
 |dF(X)|\le C\gamma|X-X_0|.
\]
Choose a smooth cutoff equal to one on a fixed enlargement of the
whole original $X$-image and supported inside the coordinate chart.
These anchored bounds show that multiplication by the cutoff preserves
an $O(\gamma)$ bound for the Lipschitz constant of the gradient, including
when the fixed chart radius has been chosen small. Extend the resulting
function by zero to the real sphere. This gives
\[
 \|F\|_{C^{1,1}(S^{b-1})}\le C\gamma.
\]
The cutoff is taken to be one on the whole original $X$-image, not just
on the finite set of interpolation nodes.

The graph $p=dF$, $s=F$, transported by $\Psi$, is horizontal along
Lipschitz paths by the chain rule and
\eqref{eq:strict-contact}. Its supremum displacement and Lipschitz
displacement from the standard real sphere are $O(\gamma)$.

Every original point $X$ lies within $\eta/\gamma$ of a net node. The
original jet bounds and the Taylor estimate for $F$ give
\[
 |p(X)-dF(X)|\le C_\gamma\eta,
 \qquad |s(X)-F(X)|\le C_\gamma\eta^2.
\]
Changing $p$ at fixed $X,s$ is a horizontal path of length
$O_\gamma(\eta)$. Integration of horizontality against its initial
endpoint shows that its endpoints satisfy
$|1-\langle e,f\rangle|=O_\gamma(\eta^2)$. The subsequent phase change
of size $O_\gamma(\eta^2)$ has the same bound. The original point is
therefore within $C_\gamma\eta$ in $d_K$ of the constructed horizontal
sphere.

There is one covering sphere per thick graph cell, rather than one per
Whitney node. The cell count is uniform for the fixed tolerances.
Thin cells have already been reduced to finitely many lower-dimensional
families. This proves the required uniform count.

\paragraph{Order of choices.}
Choose the final $\gamma$ in terms of $\delta_0$ and the dimension-only
path constants. Choose fixed angular radii and plane tolerances, then
$\theta$ small and $K$ large enough for the thick-cell argument.
Perform the finite family subdivisions, including those of frontiers,
and finally take $t$ small so that $\eta$ and $H/(K\eta)$ meet the
remaining fixed inequalities. Constants can be enlarged through the
finite downward induction. The fact that $M_k$ is independent of
$\theta$ removes any circularity between flatness and path length.
The constructed parametrizations meet the prescribed $\delta_0$
bound after the initial choice of $\gamma$.
\end{proof}

\subsection{Holomorphic approximation and unions of covers}\label{app:holomorphic}
The preceding covering yields a uniformly bounded number of horizontal Lipschitz spheres, each close to a rotated real sphere. We now construct one holomorphic approximant for their union. Uniformity in the graph parameters is needed because the cover may vary with the spectral threshold.
\begin{proposition}[Holomorphic approximation from a finite horizontal cover]
\label{prop:holomorphic-cover}
Fix $b\ge2$, an integer $J\ge1$, and $1/2<\rho<1$. There is a sufficiently small $\delta_*>0$, depending on $b$ and $\rho$, with the following property. Let
\[
 \Sigma=\bigcup_{i=1}^{J'}\Phi_i(S^{b-1})\subset\partial\mathbb B_b,
 \qquad 1\le J'\le J,
\]
where each $\Phi_i$ is a Lipschitz embedding. Assume that the image under $\Phi_i$ of each Lipschitz curve is horizontal almost everywhere, and that for some unitary $R_i$,
\[
 \|R_i\Phi_i-\mathrm{id}\|_\infty+
 \operatorname{Lip}(R_i\Phi_i-\mathrm{id})\le\delta_*.
\]
Here horizontality means $\langle\dot\gamma,\gamma\rangle=0$ on the unit sphere, and $S^{b-1}$ is the real unit sphere in $\mathbb R^b\subset\mathbb C^b$. Put
\[
 h(z)=\min_{p\in\Sigma}|1-\langle z,p\rangle|.
\]
For every $0<\epsilon<1/2$ and each coordinate $j$, there is a function $G_{\epsilon,j}$ holomorphic on the ball of radius $(1-\epsilon^2)^{-1}$ such that, on the closed unit ball,
\begin{align}
 \|G_{\epsilon,j}\|_\infty&\le C,\label{eq:cover-G-bounded}\\
 |G_{\epsilon,j}(z)-\overline{z_j}|&\le C\bigl(\sqrt{h(z)}+\epsilon\bigr),\label{eq:cover-G-approx}\\
 \|N^\ell G_{\epsilon,j}\|_\infty&\le C_\ell\epsilon^{1-2\ell},
 \qquad \ell\ge1,\label{eq:cover-G-radial}\\
 |G_{\epsilon,j}(z)-G_{\epsilon,j}(w)|&\le
 C|1-\langle z,w\rangle|^{1/2}.
 \label{eq:cover-G-modulus}
\end{align}
Here $N=\sum_{m=1}^b z_m\partial_{z_m}$. The constants are independent of $\epsilon$ and of the graphs satisfying these hypotheses; they may depend on $b,J,\rho$ and the fixed closeness bound.
\end{proposition}

\begin{proof}
We first construct the relevant functions for one graph. A fixed unitary rotation reduces its closeness hypothesis to $\|\Phi-\mathrm{id}\|_\infty+\operatorname{Lip}(\Phi-\mathrm{id})\le\delta_*$. Set
\[
 D(z,t)=1-\langle z,\Phi(t)\rangle,
 \qquad h(z)=\min_t|D(z,t)|.
\]
Fix $z\in\mathbb B_b$ and a minimizing point $t_0$. Choose a unitary $U$ satisfying $U\Phi(t_0)=t_0$ and $\|U-I\|\le C\delta_*$. With $v_t=|t-t_0|$, the Lipschitz closeness and the anchoring give
\[
 |U\Phi(t)-t|\le C\delta_*v_t.
\]
In addition,
\begin{equation}
 |\langle t_0,U\Phi(t)-t\rangle|\le C\delta_*v_t^2.
 \label{eq:quadratic-anchor}
\end{equation}
Indeed, join $t_0$ to $t$ by a shortest great-circle arc, whose length is bounded by $Cv_t$. Both that arc and its image under $U\Phi$ are horizontal. After subtracting their two identities $\langle\dot\gamma,\gamma\rangle=0$, the integrand in the $t_0$ direction is bounded by $C\delta_*$ times the distance already traveled. Integration proves \eqref{eq:quadratic-anchor}. Lipschitz regularity suffices, because these curves are absolutely continuous.

Since $|z-\Phi(t_0)|\le\sqrt{2h}$, these estimates imply
\begin{equation}
 |D(z,t)-(1-\langle Uz,t\rangle)|\le C\delta_*(h+v_t^2),
 \qquad |D(z,t)|\asymp h+v_t^2.
 \label{eq:cover-denominator}
\end{equation}
For the lower comparison, combine minimality $|D|\ge h$ with
$2\operatorname{Re}D\ge|z-\Phi(t)|^2$ and the lower Lipschitz bound for $\Phi$. For the upper comparison, expand around $t_0$; the mixed term is $O(\sqrt h\,v_t)$ and the horizontal increment is $O(v_t^2)$. The reference denominator has the same comparison when $\delta_*$ is small. For $0\le r\le1$,
\[
 D(rz,t)=1-r+rD(z,t)
\]
and $\operatorname{Re}D\ge0$ imply that the radial denominators are comparable to $1-r+h+v_t^2$, with uniform constants.

We use the same integral for a horizontal sphere as for a real sphere. The latter can be computed explicitly and will give a nonvanishing denominator for the former. Write $\mu=(b+1)/2>1$ and use normalized surface measure on the real sphere. Define
\begin{align*}
 H(z)&=(\mu-1)\int_0^1(1-v)^{\mu-2}
       \int_{S^{b-1}}D(\sqrt v\,z,t)^{-b}\,dt\,dv,\\
 H_j(z)&=(\mu-1)\int_0^1(1-v)^{\mu-2}
       \int_{S^{b-1}}\overline{\Phi_j(t)}D(\sqrt v\,z,t)^{-b}\,dt\,dv.
\end{align*}
These are holomorphic on the unit ball. The conjugation in the numerator is essential. The unitary $U$, which can depend on the point of estimation, is used only to estimate these fixed holomorphic functions.

For the real reference sphere and $Z=Uz$, the corresponding integral is
\begin{equation}
 H^{\mathrm{ref}}(Z)=(1-Z\cdot Z)^{-1},
 \label{eq:reference-sphere-integral}
\end{equation}
where the dot is bilinear. To verify this, the even moments on $S^{b-1}$ give
\[
 \int_{S^{b-1}}(1-\sqrt v\,Z\cdot t)^{-b}\,dt
   =(1-vZ\cdot Z)^{-\mu}.
\]
In its power series, the beta average contributes
\[
 (\mu-1)\int_0^1(1-v)^{\mu-2}v^n\,dv
   =\frac{n!}{(\mu)_n},
\]
which cancels the coefficient $(\mu)_n/n!$.

The quantity $h_1=\min_t|1-\langle Z,t\rangle|$ is comparable to $|1-Z\cdot Z|$. For one direction, expand $1-Z\cdot Z$ around a minimizing real unit vector and use $|Z-t|^2\le2h_1$. For the other, write $Z=X+iY$. If $|X|\ge1/2$, choose $t=X/|X|$ and use
\[
 1-|X|\le\operatorname{Re}(1-Z\cdot Z),
 \qquad |Y\cdot t|\le|\operatorname{Im}(1-Z\cdot Z)|.
\]
If $|X|<1/2$, the real part is bounded below. Equation \eqref{eq:cover-denominator} also gives $h_1\asymp h$.

The absolute integral defining $H$ is $O(h^{-1})$. In local polar coordinates about $t_0$, the surface density is bounded by $Cv_t^{b-2}\,dv_t$; the part outside a fixed cap is bounded. Integration in $t$ and then in $v$ reduces to
\[
 \int_0^1 s^{\mu-2}(s+h)^{-\mu}\,ds\le C h^{-1}.
\]
The relative denominator perturbation in \eqref{eq:cover-denominator} is $O(\delta_*)$, also after radial dilation. The difference from the reference integral is therefore $O(\delta_*h^{-1})$. Together with \eqref{eq:reference-sphere-integral}, this yields
\[
 H(z)=\frac{1+O(\delta_*)}{1-Z\cdot Z},
 \quad |H(z)|\asymp h^{-1},
 \quad |\arg H(z)|\le\frac\pi2+C\delta_*.
\]
The last assertion uses $\operatorname{Re}(1-Z\cdot Z)>0$ in the unit ball. Choose $\delta_*$ sufficiently small that
\[
 \rho\left(\frac\pi2+C\delta_*\right)<\frac\pi2.
\]
Then $s=H^{-\rho}$ is a well-defined principal holomorphic power whose values lie in a fixed closed sector strictly inside the right half-plane. Put $A_j=H_j/H$.

At a fixed point of estimation, subtract the constant $\overline{\Phi_j(t_0)}H$ from $H_j$. The remaining numerator has a factor $O(v_t)$. Each ordinary derivative increases the power of the denominator by one, so the same integrations give
\[
 |\partial^\ell H|\le C_\ell h^{-1-\ell},
 \qquad
 |\partial^\ell(H_j-\overline{\Phi_j(t_0)}H)|
   \le C_\ell h^{-1/2-\ell},\qquad \ell\ge0.
\]
Here and below $\partial^\ell$ denotes any complex derivative of total order $\ell$. Quotient and chain rules imply
\begin{align}
 |s|&\asymp h^\rho,
 &|\partial^\ell s|&\le C_\ell h^{\rho-\ell},\nonumber\\
 |A_j-\overline{z_j}|&\le C\sqrt h,
 &|\partial^\ell A_j|&\le C_\ell h^{1/2-\ell},\qquad\ell\ge1.
 \label{eq:cover-ordinary}
\end{align}
For a unit complex-tangential direction $e\perp z$, with $|z|\ge1/2$, kernel differentiation supplies
\[
 |\langle e,\Phi(t)\rangle|\le C(\sqrt h+v_t).
\]
This improves the two differentiated integral bounds to
\[
 |\partial_eH|\le C h^{-3/2},
 \qquad
 |\partial_e(H_j-\overline{\Phi_j(t_0)}H)|\le C h^{-1}.
\]
Consequently,
\begin{equation}
 |\partial_e A_j|\le C,
 \qquad |\partial_e s|\le C h^{\rho-1/2}.
 \label{eq:cover-horizontal}
\end{equation}
All estimates are uniform under the fixed closeness hypothesis. Rotating back transforms the approximated coordinate vector by the conjugate unitary and preserves the bounds and the scalar sector.

The estimates so far concern one sphere. To obtain a single function on the union, we use the common right-half-plane sector to form a weighted sum without cancellation. Let $s_i,A_{i,j},h_i$ be the resulting data, and put
\[
 s=\left(\sum_i s_i^{-1}\right)^{-1},
 \qquad A_j=s\sum_i A_{i,j}/s_i,
 \qquad h=\min_i h_i.
\]
The common sector prevents cancellation and gives $|s|\asymp h^\rho$. At a fixed point $z$, subtract $\overline{z_j}$ as a fixed constant in every numerator. The single-graph bounds yield
\begin{align*}
 |(A_{i,j}-\overline{z_j})/s_i|&\le C h_i^{1/2-\rho},\\
 |\partial^\ell((A_{i,j}-\overline{z_j})/s_i)|&\le C_\ell h_i^{1/2-\rho-\ell},\\
 |\partial_e((A_{i,j}-\overline{z_j})/s_i)|&\le C h_i^{-\rho}.
\end{align*}
Because $\rho>1/2$, the powers in these estimates are nonpositive. Summation over at most $J$ graphs and $h_i\ge h$ therefore give the same bounds with $h$. Inverting $\sum_i s_i^{-1}$ gives $|\partial^\ell s|\le C_\ell h^{\rho-\ell}$ and $|\partial_e s|\le C h^{\rho-1/2}$. The product rule proves \eqref{eq:cover-ordinary} and \eqref{eq:cover-horizontal} for the combined $A_j$. This step explicitly uses the uniform upper bound on the number of graphs.

The combined function is holomorphic in the open ball. A small radial dilation gives holomorphy past the sphere and bounds its higher derivatives in terms of the dilation parameter. Define
\[
 G_{\epsilon,j}(z)=A_j((1-\epsilon^2)z).
\]
Positive real part of each denominator implies
\[
 h((1-\epsilon^2)z)\asymp h(z)+\epsilon^2.
\]
The combined approximation bound gives \eqref{eq:cover-G-approx}, including the harmless difference between $(1-\epsilon^2)\overline{z_j}$ and $\overline{z_j}$. It also gives \eqref{eq:cover-G-bounded}. The ordinary derivative estimates give \eqref{eq:cover-G-radial}.

It remains to prove the global modulus needed in the Hankel estimate. The horizontal derivative bound and a radial integration give the two parts of that estimate. The horizontal derivatives of $G_{\epsilon,j}$ are uniformly bounded outside a fixed interior ball; inside that ball the same conclusion follows by Cauchy estimates. Its radial derivative at $re$ is bounded by
\[
 C(1-r+\epsilon^2)^{-1/2},
\]
because $h(re)\ge1-r$. Integrating between $r$ and $r'$ bounds the radial increment by $C|r-r'|^{1/2}$.

For nearby unit vectors $e,f$, a horizontal path between them has length at most $C|1-\langle e,f\rangle|^{1/2}$. One can verify this directly in uniform contact coordinates. Write locally
\[
 \Psi(q,v,s)=e^{is}\bigl(\sqrt{1-|v|^2}\,q+iv\bigr),
 \qquad q\in S^{b-1},\quad v\in T_qS^{b-1}.
\]
In base coordinates $X$, setting $p=2\sqrt{1-|v|^2}\,v^\flat$ gives the contact form $ds-p\,dX$. Join the endpoint $(X,p)$ coordinates by a straight segment and lift it horizontally. Taylor's formula and $|e-f|^2\le2|1-\langle e,f\rangle|$ show that its remaining phase discrepancy is $O(|1-\langle e,f\rangle|)$. A rectangle in one $(X_m,p_m)$ plane, of side length comparable to the square root of this discrepancy, changes the phase by its signed area and returns to the same base point. Such a coordinate pair exists because $b\ge2$. The total path length has the asserted bound.

For $z=re,w=r'f$ with $r,r'\ge1/2$, both $|r-r'|$ and $|1-\langle e,f\rangle|$ are bounded by a constant times $|1-\langle z,w\rangle|$. Combine the radial and horizontal increments. If either radius is below $1/2$, or the unit directions are separated by a fixed amount, boundedness of $G_{\epsilon,j}$ gives the result. This proves \eqref{eq:cover-G-modulus}.
\end{proof}

\begin{corollary}[The analytic part of the exceptional-center estimate]
\label{cor:approximation-on-bad-centers}
Suppose that the bad centers $x=re$ have $1-r^2\le C H^2$, and that their angular projections are within $C\eta$ in
$d_K(e,f)=|1-\langle e,f\rangle|^{1/2}$ of a union $\Sigma$ satisfying Proposition~\ref{prop:holomorphic-cover}, uniformly in the spectral parameter. Then the corresponding approximant satisfies
\[
 \sup_{x\ \mathrm{bad}}|G_{\epsilon,j}(x)-\overline{x_j}|
 \le C(H+\eta+\epsilon),
\]
as well as the uniform boundedness, modulus and radial derivative estimates above.
\end{corollary}
\begin{proof}
For a nearby $f\in\Sigma$, $|1-\langle re,f\rangle|\le(1-r)+|1-\langle e,f\rangle|\le C(H^2+\eta^2)$. Apply \eqref{eq:cover-G-approx}. If the cover is empty, there are no bad centers to estimate and $G=0$ suffices.
\end{proof}

\paragraph{Order of choices.}
The covering and the integral estimates must use the same fixed tolerance as the spectral parameter tends to zero. Fix $b$ and $\rho\in(1/2,1)$, and then choose the closeness tolerance $\delta_*$ required by the single-graph sector estimate. The geometric covering must supply a number $J_{\delta_*}$ independent of the spectral parameter. Keep this number and the tolerance fixed while $t\downarrow0$ and $\epsilon=\epsilon(t)\downarrow0$. Under these hypotheses, the analytic construction does not introduce a new loss in powers of $t$.

\begin{proof}[Completion of the proof of Proposition~\ref{prop:uniform-approximation}]
Fix $\rho\in(1/2,1)$ and the small closeness tolerance required by Proposition~\ref{prop:holomorphic-cover}. For each frame patch use the graph of Subsection~\ref{app:contact}, with $h\le \sqrt{C_0}H$, and apply Proposition~\ref{prop:horizontal-cover}. There are finitely many patches. Taking the union of their covers gives a uniformly bounded number of spheres, with angular distance $O(\eta)$ from every bad center's unit direction. Proposition~\ref{prop:holomorphic-cover}, applied to this entire union and $\epsilon=t^u$, gives the single function $G_t=G_{\epsilon,j}$, holomorphic on the ball of radius $(1-\epsilon^2)^{-1}$. Its first, third and fourth estimates give respectively \eqref{eq:exceptional-Gbound}, \eqref{eq:exceptional-Gderivative}, and \eqref{eq:exceptional-Gmodulus}. Corollary~\ref{cor:approximation-on-bad-centers} gives \eqref{eq:exceptional-Gexceptional}, with uniform bound $C(H+\eta+\epsilon)=o(t)$ by \eqref{eq:quantitative-parameters}--\eqref{eq:quantitative-scales}. If all covers are empty the last condition is vacuous and $G_t=0$ satisfies the others. Thus all four bounds hold simultaneously, with constants independent of $t$ and of the eligible centers, as asserted.
\end{proof}

\medskip
\noindent\textbf{Acknowledgments.} We thank Ronald G. Douglas, Kunyu Guo, Kai Wang, Yi Wang, and Guoliang Yu for inspiring discussions. Ding and Tang would like to thank the organizers of the Potsdam workshop, ``Around the Arveson-Douglas conjecture'', held in July 2026 for providing a stimulating environment and for the inspiring discussions that contributed to the development of this work. Ding's research was supported in part by the National Natural Science Foundation of China (No. 12471127) and the Natural Science Foundation of Henan Province (No. 252300421208). Fang's research was supported in part by the National Science and Technology Council (NSTC),
Taiwan, grant no.~114-2115-M-A49-003-MY3. Tang's research was supported in part by DMS-2350181 and Simons Foundation Collaboration Grant MPS-TSM-00007714.

\medskip
\noindent\textbf{AI Declaration.} We used AI to assist with the discovery and development of the main proofs, the exploration and checking of arguments, and the preparation and revision of the exposition. We reviewed and rewrote the resulting material and take full responsibility for the mathematical claims, references, and final manuscript. Fang and Tang used ChatGPT-5.6, 6.0-6.2 (OpenAI), and Ding used DeepSeek V4 and DeepSeek V4.1.

\end{document}